\documentclass[11pt,a4paper]{article}
\usepackage[utf8]{inputenc}
\usepackage[T1]{fontenc}
\usepackage{lmodern}
\usepackage[english]{babel}
\usepackage[margin=2.5cm]{geometry}
\usepackage{graphicx}
\usepackage{booktabs}
\usepackage{natbib}
\usepackage{etoolbox}
\usepackage{mathtools}
\usepackage{amssymb}
\usepackage{caption}
\usepackage{amsthm,array,microtype}
\usepackage[colorlinks=true, citecolor=blue, linkcolor=blue, urlcolor=blue]{hyperref}
\usepackage{xurl}

\setcitestyle{round}
\let\oldfootnote\footnote
\renewcommand{\footnote}{\fontsize{9}{11}\selectfont\oldfootnote}
\newcommand{\PaperTitle}{Ridge Canonical Correlation Analysis in High Dimensions: Optimality and Tuning}
\title{\PaperTitle}
\hypersetup{pdftitle={\PaperTitle},pdfauthor={Pratik Patil},bookmarksnumbered=true}
\author{Pratik Patil\thanks{Corresponding email: \href{mailto:pratikpatil@utexas.edu}{pratikpatil@utexas.edu}}\\
     \normalsize Department of Statistics and Data Science\\
     \normalsize University of Texas, Austin, TX 78705, USA}
\date{\vspace{-20pt}}
\newcommand{\tr}{\operatorname{tr}}
\newcommand{\toP}{\xrightarrow{P}}
\theoremstyle{plain}
\newtheorem{theorem}{Theorem}[section]
\newtheorem{proposition}[theorem]{Proposition}
\newtheorem{lemma}[theorem]{Lemma}
\newtheorem{corollary}[theorem]{Corollary}
\theoremstyle{definition}
\newtheorem{assumption}{Assumption}

\begin{document}
\maketitle
\addtocontents{toc}{\protect\setcounter{tocdepth}{-1}}
\begin{abstract}
Canonical correlation analysis (CCA) seeks linear combinations of two sets of variables with maximum population correlation.
When both dimensions grow in proportion to the sample size, the fitted combinations can have high training correlation but much lower correlation on new observations.
We study how to tune ridge CCA to maximize the squared population correlation of the fitted combinations.
We consider a Gaussian model with identity marginal covariances and one nonzero population canonical correlation strictly below one.
For each fixed pair of positive penalties, we derive the limiting squared correlation.
This limit is positive precisely when the largest generalized eigenvalue of ridge CCA separates from the upper edge of the noise spectrum.
We identify oracle penalties that attain sharp asymptotic Bayes and minimax bounds on expected squared population correlation.
We estimate the squared population correlation by correcting the covariance matrix of the fitted scores without sample splitting or refitting.
For Gaussian data with general covariance, the estimate is uniformly consistent on compact sets of positive penalties under eigenvalue separation.
In the one-pair model, the smoothed estimate remains uniformly consistent at the noise edge if the bandwidth tends to zero sufficiently slowly.
Maximizing the smoothed estimate attains the oracle limit on increasingly dense grids in a compact set containing the limiting oracle penalties in its interior.
Simulations and an analysis of handwritten digits illustrate how the correction can improve estimation even when different tuning rules yield similar performance.

\smallskip

\noindent Lean~4 proofs of all theoretical results are available at \href{https://pratikpatil.io/lean/ridge-cca/}{pratikpatil.io/lean/ridge-cca/}.

\end{abstract}



\section{Introduction}\label{sec:introduction}

Many studies measure two sets of variables on the same individuals, such as two molecular assays or brain measurements and behavioral assessments. Canonical correlation analysis (CCA) seeks a linear combination from each set with maximum population correlation \citep{hotelling1936relations}. These combinations are called ``canonical variates'', and their coefficient vectors are called ``canonical directions''. The largest attainable correlation is the leading population canonical correlation. We refer to the two sets of variables as ``views''.

In practice, the directions must be learned from data. In this paper, we study the population correlation of the fitted variates. We hold the estimated directions fixed and evaluate the correlation on new observations from the same population \citep[Section 5.1]{wells2025regularised}. When the number of variables in each view is comparable to the sample size, the fitted variates can be highly correlated in the training sample but much less so on new observations. In this regime, theory for ordinary CCA describes sample canonical correlations and errors in estimated variates and directions \citep{bao2019canonical,bykhovskaya2025high,pu2026asymptotic}.

Ridge CCA stabilizes the estimated directions by adding a positive multiple of the identity to the sample covariance matrix of each view \citep{vinod1976canonical}. Once maximized over the directions, the ridge CCA objective is nonincreasing in each penalty. On a rectangular grid, it therefore favors the smallest penalties. Other choices may yield higher correlation on new observations. We seek penalties that maximize the squared population correlation of the fitted variates. Equivalently, we maximize the fraction of the population variance in one fitted variate explained by linear regression on the other. How large can this squared correlation be when we must learn both directions from data? Can we attain this performance by choosing the two ridge penalties from the same data?

We first consider a Gaussian model with identity marginal covariance matrices and one nonzero population canonical correlation strictly less than one. Both dimensions grow proportionally with the sample size. Even if we knew the population canonical correlation, we would still have to estimate the directions that attain it. We derive explicit penalties for which ridge CCA attains sharp asymptotic Bayes and minimax bounds on expected squared population correlation among all estimators of the two directions. The penalty for each view is proportional to its dimension divided by the sample size and decreases as the population canonical correlation increases. We call these penalties oracle choices because they depend on this unknown correlation. Even at the oracle penalties, the limiting squared correlation falls strictly below the squared population optimum. This loss arises from learning the directions.

Choosing the penalties from data may incur an additional loss. To limit this loss, we estimate the squared population correlation of the fitted variates for each candidate penalty pair and maximize the estimate. Our procedure requires one fit to the full sample per penalty pair, without splitting the data or estimating the leading population canonical correlation.

The construction is motivated by leave-one-out evaluation, which has been used to select regularization parameters in CCA \citep{leurgans1993canonical,gonzalez2008cca}. Withholding a paired observation allows us to evaluate the two fitted variates, or scores, on data independent of the estimated directions. Correlation depends on a covariance and two variances, so we correct these three quantities together. For known means, we derive an exact identity relating the scores of each observation under the full fit and the fit that omits it. We approximate the quantities in this identity using the full fit and replace the individual matrices entering the correction by a common trace average. This averaging step is analogous to generalized cross-validation (GCV) \citep{golub1979generalized}. In ridge regression, \citet{patil2021uniform} justify penalty selection by proving uniform consistency of GCV for population prediction risk. Here the criterion is the squared population correlation of two learned variates.

A leading generalized eigenvector of the sample ridge CCA problem gives the fitted directions. When the two largest eigenvalues are close, omitting one observation can change these directions substantially. Suppose the gap stays bounded away from zero throughout a compact search set of positive penalties. For Gaussian data satisfying the stated dimension and covariance bounds, we prove uniform consistency of the estimated score covariance matrix and squared correlation. We allow multiple nonzero population canonical correlations. Uniformity ensures accuracy after selection. When we maximize the estimate, the loss in squared population correlation relative to the best ridge fit in the search set converges to zero in probability. Attaining the oracle benchmark requires additional conditions.

In the one-pair Gaussian model with identity marginal covariances, smoothing the covariance correction removes the need for separation. Even when the population canonical correlation is positive, the leading generalized eigenvalue may approach the upper edge of the noise spectrum. This edge is the limit of the largest eigenvalue under independence. At fixed positive penalties, the limiting squared population correlation is positive when the leading eigenvalue separates from this edge and zero otherwise. Smoothing limits the effect of small gaps on the correction without changing the fitted directions. Under suitable bandwidth conditions, the smoothed estimator remains uniformly consistent in both cases. If the limiting oracle penalties lie in the interior of the search set and the grid becomes dense in that set, maximizing the smoothed estimate attains the same asymptotic Bayes and minimax performance as oracle ridge CCA.

\begin{figure}[t]
\centering
\includegraphics[width=.99\textwidth]{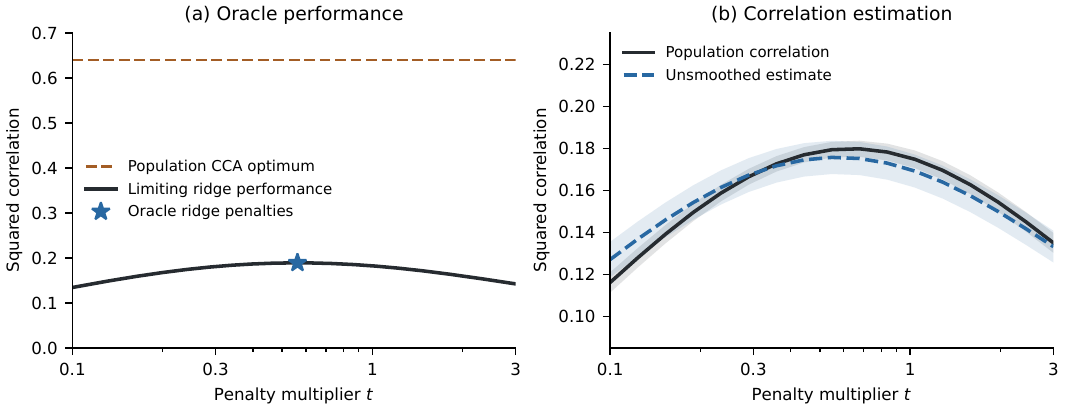}
\caption{Population correlation and ridge tuning. Both panels use a Gaussian model with identity marginal covariances and one nonzero population canonical correlation $\rho=.8$. Let $n$ be the sample size and $p,q$ the dimensions of the two views. The dimension ratios are $(p/n,q/n)=(.2,.6)$; the ridge penalties vary as $(\lambda_x,\lambda_y)=(.2t,.6t)$ for a positive scale $t$. Panel (a) compares the squared population optimum $\rho^2=.64$ with the limiting squared population correlation of ridge fits. The star marks the oracle penalties. Panel (b) compares the squared population correlation of fitted variates with the unsmoothed estimate from Section~\ref{sec:estimator} at $n=1280$. Curves in (b) average 32 independent datasets from the study in Section~\ref{sec:numerics}; shading gives one Monte Carlo standard error of these averages. The panels use different vertical scales.}
\label{fig:correlation-objective}
\end{figure}

Figure~\ref{fig:correlation-objective}(a) illustrates the loss from learning the directions. The squared population optimum is $.64$, yet even oracle ridge CCA attains a limiting squared correlation of only about $.19$. In panel~(b), the estimated and actual squared population correlations of the fitted variates agree closely on average as the penalties vary. Our simulations also examine estimation accuracy after penalty selection and the loss in squared population correlation relative to the best fit on the grid. In an application to handwritten digit data, the corrected estimates are closer on average to the squared correlations measured on held-out observations than are the squared training correlations. The selected fits perform similarly to those obtained by five-fold cross-validation. Accurate estimation can thus be useful even when several penalties yield similar population correlations.

The remainder of the paper is organized as follows. Section~\ref{sec:related-work} reviews related work. Section~\ref{sec:setup} introduces the population objective, ridge CCA, and the tuning problem. Section~\ref{sec:oracle} establishes oracle optimality in the Gaussian model. Section~\ref{sec:estimator} constructs the correlation estimator, and Section~\ref{sec:tuning} proves consistency and tuning guarantees under eigenvalue separation. Section~\ref{sec:stabilization} extends the analysis to vanishing eigenvalue gaps. Section~\ref{sec:numerics} presents the simulation results, and Section~\ref{sec:real-data} analyzes handwritten digit data. Section~\ref{sec:discussion} discusses limitations and further directions.

The supplementary material spans Appendices A through E. Appendix~\ref{app:section4} gives proofs and additional results for oracle optimality and population performance. Appendix~\ref{app:section6} proves consistency under eigenvalue separation and verifies this condition in two examples. Appendix~\ref{app:section7} treats vanishing eigenvalue gaps and gives additional results on bandwidth choice and the evaluation of a spectral estimator. Appendix~\ref{app:section8} contains further simulations, and Appendix~\ref{app:section9} gives details of the analysis in Section~\ref{sec:real-data}.

\section{Related work}\label{sec:related-work}

Ridge regularization for CCA was introduced by \citet{vinod1976canonical} to stabilize estimated canonical directions. \citet{leurgans1993canonical} extended regularized CCA to functional data. \citet{debie2003regularization} relate regularization in CCA to ridge regression, and \citet{bach2005probabilistic} give a latent variable formulation of CCA. We study how well ridge CCA performs and how to choose its two penalties when the dimensions of both views are comparable to the sample size.

Several approaches to regularizing CCA exploit structure in the variables or the population covariance matrix. \citet{tuzhilina2023canonical} use known groups of variables, while \citet{wells2025regularised} regularize the joint precision matrix, the inverse of the joint covariance matrix. For sparse canonical directions, \citet{gao2015minimax} establish minimax estimation rates, and \citet{gao2017sparse} develop efficient estimators and study computational limits. We use a separate ridge penalty for each view without assuming sparsity or known group structure.

The choice of penalties depends on the statistical objective. \citet{cruzcano2014fast} derive explicit penalties by minimizing the mean squared error of correlation matrix estimates. Another criterion is the correlation of the fitted variates on new observations. \citet[Section 5.1]{wells2025regularised} call the population correlation of any given fitted pair its \emph{oracle correlation} and discuss how to estimate it by cross-validation. This correlation is defined for every penalty pair. We seek the penalties that maximize its square. \citet[Section 2.5]{gonzalez2008cca} describe a leave-one-out correlation criterion for choosing the two penalties and attribute it to \citet{leurgans1993canonical}. \citet{tuzhilina2023canonical} also select penalties using validation correlations. These procedures evaluate directions fitted to subsets of the data. We estimate the squared population correlation of the full-sample fit without splitting the data or refitting.

For ordinary CCA in high dimensions, \citet{bao2019canonical} derive limits for the leading sample canonical correlations. \citet{bykhovskaya2025high} study the angles between estimated and population variates evaluated on the observed data. \citet{pu2026asymptotic} study the alignment of estimated and population directions. These last two studies measure recovery within each view. We ask how strongly the two fitted variates are correlated with each other on new observations. We estimate their squared correlation without first estimating the population canonical correlations. \citet{yang2015independence} use regularized canonical correlations to test independence between two high-dimensional random vectors. \citet{li2026adaptable} proposes a way to choose the regularization parameter from the data for this test.

In the Gaussian model with identity marginal covariances and one canonical pair, \citet{du2026optimal} determine how large the population correlation must be for weak recovery. Their criterion requires the sum of the squared inner products between estimated and population directions to stay bounded away from zero. Their spectral estimator attains the sharp recovery threshold without knowing the population correlation. Above the threshold, they derive limits for both squared inner products using the two blocks of a single unit eigenvector. We ask how much squared population correlation any estimator of the two directions can attain. In this model, the squared population correlation is proportional to the product of the squared cosines between estimated and population directions, with each fitted direction normalized separately. A positive limit therefore requires alignment in both views. We derive sharp asymptotic Bayes and minimax bounds on expected squared population correlation and show that ridge CCA with explicit oracle penalties attains them. The optimal limit is positive above the same threshold and zero at and below it. Appendix~\ref{app:oracle} relates our oracle penalties to the construction in Section~2 of \citet{du2026optimal} for known population correlation. Appendix~\ref{app:spectral-assessment} shows when their parameter-free estimator admits a ridge representation and how to estimate its squared population correlation.

In ridge regression, generalized cross-validation (GCV) replaces the individual diagonal entries of the smoothing matrix in the leave-one-out formula by their mean, the trace divided by the sample size \citep{golub1979generalized}. \citet{breiman1997predicting} use GCV to derive shrinkage estimators in canonical coordinates for multivariate regression, and \citet{reinsel1999multivariate} gives an alternative derivation of a closely related procedure. For high-dimensional ridge regression, \citet{patil2021uniform} prove uniform consistency of GCV and leave-one-out cross-validation for prediction risk. Subsequent work extends these results to functionals of the prediction error distribution \citep{patil2022estimating}, subsample ridge ensembles \citep{du2023subsample}, and sketched ridge ensembles \citep{patil2024asymptotically}.

The validity of GCV depends on the fitting procedure. For gradient descent with early stopping, GCV can be inconsistent even when leave-one-out cross-validation is consistent \citep{patil2024failures}. For finite ensembles of penalized estimators fitted to subsamples, \citet{bellec2025corrected} derive an additional correction that requires neither sample splitting nor refitting. In ridge self-distillation, \citet{dang2026optimal} jointly estimate two prediction risks and a residual cross moment to select tuning parameters. In ridge CCA, we learn both variates from the same observations. Each observation contributes two scores, so the analogue of the scalar leverage in ridge regression is a $2\times2$ matrix. We average these matrices and use the result to correct both score variances and their covariance. Under the conditions in Sections~\ref{sec:tuning} and~\ref{sec:stabilization}, uniform consistency of the resulting squared correlation estimate justifies using it to choose the penalties.

\section{Problem formulation}\label{sec:setup}

We distinguish four quantities in CCA. The first is the leading population canonical correlation. The other three are the penalized sample objective, the training correlation of the fitted variates, and their population correlation. We seek penalties that maximize the square of this last quantity.

Let $(x_i,y_i)$, $i=1,\ldots,n$, be independent copies of a random pair $(x,y)\in\mathbb R^p\times\mathbb R^q$ with arbitrary means, finite second moments, and covariance
\[
\Sigma=\begin{pmatrix}\Sigma_{xx}&\Sigma_{xy}\\\Sigma_{yx}&\Sigma_{yy}\end{pmatrix}.
\]
Write $\mathcal D_n=\{(x_i,y_i):1\le i\le n\}$ for the training data. Let $X\in\mathbb R^{n\times p}$ and $Y\in\mathbb R^{n\times q}$ be the data matrices after subtracting the known or sample means. Under either convention we use divisor $n$, so $S_{xx}=X^\top X/n$, $S_{xy}=X^\top Y/n$, $S_{yy}=Y^\top Y/n$, and $S_{yx}=S_{xy}^\top$.

We write $\tr$ for the unnormalized trace and $\|\cdot\|$ for the Euclidean norm of a vector or the operator norm of a matrix. For symmetric matrices, $A\succeq B$ and $A\succ B$ mean that $A-B$ is positive semidefinite and positive definite, respectively. We use $\mathbf1\{\cdot\}$ for an indicator, $\mathbf1_d$ for the vector of $d$ ones, and $\toP$ for convergence in probability. Dimensions, covariance matrices, and fitted directions may depend on $n$.

\subsection{Population canonical correlation}

For $a\in\mathbb R^p$ and $b\in\mathbb R^q$, suppose that $a^\top x$ and $b^\top y$ have positive variances. Their population correlation is
\begin{equation}\label{eq:population-cca}
\frac{a^\top\Sigma_{xy}b}{\sqrt{a^\top\Sigma_{xx}a}\,\sqrt{b^\top\Sigma_{yy}b}}.
\end{equation}
The maximum over such $a,b$ is the leading population canonical correlation $\rho_1\in[0,1]$ \citep{hotelling1936relations}. The maximizing vectors are \emph{canonical directions}, and the corresponding variables $a^\top x,b^\top y$ are \emph{canonical variates} or scores \citep[Sections 1.1 and 2]{wells2025regularised}.

\subsection{Ridge canonical correlation analysis}\label{sec:ridge-definition}

Ordinary sample CCA maximizes \eqref{eq:population-cca} with sample covariances in place of population covariances. In high dimensions, $S_{xx}$ and $S_{yy}$ can be ill-conditioned or singular. Ridge CCA adds a positive multiple of the identity to each \citep{vinod1976canonical,wells2025regularised}. Given $X,Y$ and penalties $\lambda=(\lambda_x,\lambda_y)\in(0,\infty)^2$, it returns directions $(\widehat a_\lambda,\widehat b_\lambda)$ attaining the maximum
\begin{equation}\label{eq:ridge-root}
s_n(\lambda)=\max_{a\ne0,b\ne0}
\frac{a^\top S_{xy}b}
{\sqrt{a^\top(S_{xx}+\lambda_x I_p)a}\,\sqrt{b^\top(S_{yy}+\lambda_y I_q)b}}.
\end{equation}
Here $I_p,I_q$ are identity matrices. We break ties by a fixed measurable rule.

When both scores have positive sample variances, their \emph{training correlation}, denoted by $r_{\mathrm{train}}(\lambda)$, is the ratio in \eqref{eq:ridge-root} with the penalties removed and the fitted directions and centering held fixed. With sample centering it is the Pearson correlation. It generally differs from $s_n(\lambda)$ \citep[Sections 2.2 and 2.5]{tuzhilina2023canonical}.

The numerator in \eqref{eq:ridge-root} can be taken nonnegative, and the denominator increases with either penalty. Thus $s_n$ is nonincreasing in each penalty. The smallest penalties on a rectangular grid maximize $s_n$, even when others give higher population correlation.

Fix $\lambda$ and omit its subscript on the fitted directions. Write $B_x=S_{xx}+\lambda_x I_p$ and $B_y=S_{yy}+\lambda_y I_q$. Both are positive definite. Changing variables to $B_x^{1/2}a$ and $B_y^{1/2}b$ in \eqref{eq:ridge-root} gives $s_n$ as the largest singular value of $T_\lambda=B_x^{-1/2}S_{xy}B_y^{-1/2}$. For a corresponding pair of unit singular vectors $u,v$, take $\widehat a=B_x^{-1/2}u/\sqrt{2}$ and $\widehat b=B_y^{-1/2}v/\sqrt{2}$. The common scale factor preserves the correlation and gives
\begin{equation}\label{eq:normalization}
\widehat a^\top B_x\widehat a=\widehat b^\top B_y\widehat b=\frac12.
\end{equation}

To study how deleting an observation changes the fitted pair, we use a symmetric generalized eigenvalue problem. With the following choice of $B_\lambda$ and $C$, block multiplication gives
\begin{equation}\label{eq:pencil}
B_\lambda=\operatorname{diag}(B_x,B_y),\qquad
C=\begin{pmatrix}0&S_{xy}\\S_{yx}&0\end{pmatrix},\qquad
B_\lambda^{-1/2}CB_\lambda^{-1/2}
=\begin{pmatrix}0&T_\lambda\\T_\lambda^\top&0\end{pmatrix}.
\end{equation}
We identify a pair of column vectors $(a,b)$ with the column obtained by stacking $a$ above $b$. Since $T_\lambda v=s_n u$ and $T_\lambda^\top u=s_n v$, the matrix on the right has unit eigenvectors $(u,\pm v)/\sqrt{2}$ with eigenvalues $\pm s_n$. Each positive singular value yields such a pair of eigenvalues, and any remaining eigenvalues are zero. Multiplying $(u,v)/\sqrt{2}$ by $B_\lambda^{-1/2}$ gives $w_1=(\widehat a,\widehat b)$ with $Cw_1=s_n B_\lambda w_1$. The factor $1/2$ in \eqref{eq:normalization} ensures that $w_1^\top B_\lambda w_1=1$.

Complete $w_1$ to a basis satisfying $Cw_k=d_kB_\lambda w_k$ and $w_k^\top B_\lambda w_l=\mathbf1\{k=l\}$, with $s_n=d_1\ge\cdots\ge d_{p+q}$. The \emph{regularized roots} $d_k$ are the values of $t$ for which the matrix pencil $C-tB_\lambda$ is singular. We call $s_n$ the leading root. Section~\ref{sec:estimator} uses the remaining eigenvectors, including those with negative or zero eigenvalues, to correct the fitted scores.

\subsection{Population correlation of fitted variates}

Let $(x_0,y_0)$ be a new observation from the same population, independent of $\mathcal D_n$. For a fixed penalty pair $\lambda$, the fitted scores on this observation are $Z_x=\widehat a^\top x_0$ and $Z_y=\widehat b^\top y_0$. When both scores have positive population variances, define
\begin{equation}\label{eq:target}
Q_n(\lambda)=\operatorname{Corr}^2(Z_x,Z_y\mid\mathcal D_n)
=\frac{(\widehat a^\top\Sigma_{xy}\widehat b)^2}
{(\widehat a^\top\Sigma_{xx}\widehat a)
(\widehat b^\top\Sigma_{yy}\widehat b)}.
\end{equation}
Thus $Q_n$ is the \emph{squared population correlation of the fitted variates}. Conditioning on $\mathcal D_n$ fixes the fitted directions, which can vary across samples. The penalties enter \eqref{eq:target} only through these directions. The new observation serves to define $Q_n$. We estimate it using only the training data.

By definition, $0\le Q_n(\lambda)\le\rho_1^2$. The target is the square of the oracle correlation in \citet[Section 5.1.1, Equation (16)]{wells2025regularised} and is invariant to reversing the sign of either score. Table~\ref{tab:targets} compares the four quantities.

The best affine predictor of either score from the other explains a fraction $Q_n(\lambda)$ of its population variance. For example, predicting $Z_y$ from $Z_x$ gives
\[
1-Q_n(\lambda)=
\frac{\inf_{\alpha,\beta}\mathbb E[(Z_y-\alpha-\beta Z_x)^2\mid\mathcal D_n]}
{\operatorname{Var}(Z_y\mid\mathcal D_n)}.
\]
\begin{table}[t]
\caption{Four measures of association. Our target is $Q_n(\lambda)$.}
\centering
\begin{tabular}{@{}>{\raggedright\arraybackslash}p{.15\textwidth}>{\raggedright\arraybackslash}p{.57\textwidth}c@{}}
\toprule
Quantity & Meaning & \shortstack{Computable from\\training data?}\\
\midrule
$\rho_1^2$ & Maximum squared population correlation over all pairs of directions. & No\\\addlinespace
$s_n(\lambda)^2$ & Squared penalized sample objective in \eqref{eq:ridge-root}. & Yes\\\addlinespace
$r_{\mathrm{train}}(\lambda)^2$ & Squared sample correlation of the fitted scores. & Yes\\\addlinespace
$Q_n(\lambda)$ & Squared population correlation of the fitted scores, conditional on the training data. & No\\
\bottomrule
\end{tabular}
\label{tab:targets}
\end{table}

\subsection{Regularization parameter selection}\label{sec:tuning-objective}

We measure the loss in squared population correlation relative to the population optimum by
\begin{equation}\label{eq:correlation-loss}
\mathcal L_n(\lambda)=\rho_1^2-Q_n(\lambda)\ge0.
\end{equation}
Since $\rho_1$ is constant across penalties, we can minimize this loss by maximizing $Q_n$ without estimating $\rho_1$. We cannot evaluate $Q_n$ directly because $\Sigma$ is unknown. We therefore construct an estimate $\widehat Q_n(\lambda)$ from the training data and choose penalties that approximately maximize it.

Let $K\subset(0,\infty)^2$ be a fixed nonempty compact search set, possibly a finite grid. We assume positive population variances for both fitted scores throughout $K$, as guaranteed by the assumptions of our main theorems. For penalties $\widehat\lambda_n\in K$ chosen from the data,
\begin{equation}\label{eq:loss-decomposition}
\mathcal L_n(\widehat\lambda_n)
=\Bigl\{\rho_1^2-\sup_{\lambda\in K}Q_n(\lambda)\Bigr\}
+\Bigl\{\sup_{\lambda\in K}Q_n(\lambda)-Q_n(\widehat\lambda_n)\Bigr\}.
\end{equation}
The first term in \eqref{eq:loss-decomposition} is the infimum of the loss over $K$ for this training sample. It reflects the difficulty of learning the directions and the restriction to $K$. The second term, the \emph{tuning regret}, is the additional loss from choosing $\widehat\lambda_n$. For example, if $K$ contains a single penalty pair, the tuning regret is zero regardless of how accurately we estimate its squared population correlation.

Section~\ref{sec:oracle} gives a benchmark for the first term. In the Gaussian model with identity marginal covariances and one canonical pair, we determine the optimal asymptotic expected squared population correlation among all estimators of the two directions under the Bayes and minimax criteria. Ridge CCA attains this benchmark at the oracle penalties. These depend on the unknown population canonical correlation and need not belong to $K$ or maximize $Q_n$ for a particular sample.

Section~\ref{sec:estimator} constructs $\widehat Q_n$. Under the assumptions in Sections~\ref{sec:tuning} and~\ref{sec:stabilization}, the reported value $\widehat Q_n(\widehat\lambda_n)$ consistently estimates $Q_n(\widehat\lambda_n)$ after selection, and the tuning regret converges to zero in probability. Neither conclusion requires $\widehat\lambda_n$ itself to converge. On a fixed grid, regret is relative to the best grid point. Section~\ref{sec:stabilization} shows when increasingly fine grids attain the oracle limit.

\section{Oracle optimality}\label{sec:oracle}

Can ridge CCA, with a suitable choice of penalties, attain the best possible expected squared population correlation among all estimators of the two directions? In a Gaussian model with one canonical pair, the answer is yes in an asymptotic Bayes and minimax sense. The penalties depend on the unknown population canonical correlation, so the result provides an oracle benchmark for tuning.

\subsection{Gaussian model}

We consider the Gaussian model studied by \citet{du2026optimal}. We call it \emph{spherical} because both marginal covariance matrices are identities. The cross-covariance has rank at most one, so there is at most one nonzero population canonical correlation.
\begin{assumption}[Spherical one-pair model]\label{ass:spherical}
The observation pairs are independent and have a common Gaussian distribution
with arbitrary means and covariance
\begin{equation}\label{eq:spherical}
\Sigma=\begin{pmatrix}I_p&\rho u_\star v_\star^\top\\
\rho v_\star u_\star^\top&I_q\end{pmatrix},
\qquad \|u_\star\|=\|v_\star\|=1,
\end{equation}
where $0\le\rho<1$ is fixed. As $n\to\infty$, $p/n\to\gamma_x\in(0,\infty)$ and $q/n\to\gamma_y\in(0,\infty)$. The directions may depend deterministically on $n$.
\end{assumption}
Here $\rho_1=\rho$, and $(u_\star,v_\star)$ is a leading population canonical pair when $\rho>0$. When $\rho=0$, the views are independent and every pair has zero population correlation.

Since the marginal covariances are known to be identities, a natural way to estimate $u_\star$ and $v_\star$ is to take the leading left and right singular vectors of $S_{xy}$. Ridge CCA also uses the sample marginal covariances $S_{xx}$ and $S_{yy}$, even though their population counterparts are known.

For the ridge fit $(\widehat a,\widehat b)$ at fixed penalties $\lambda$, the target in \eqref{eq:target} becomes
\begin{equation}\label{eq:overlap-target}
Q_n(\lambda)=\rho^2
\frac{(\widehat a^\top u_\star)^2}{\|\widehat a\|^2}
\,\frac{(\widehat b^\top v_\star)^2}{\|\widehat b\|^2}.
\end{equation}
Each fraction is the squared cosine between an estimated direction and its population counterpart, also called a squared overlap in spectral estimation. Capturing population correlation therefore requires recovering both directions. We call a fit \emph{informative} when its limiting $Q_n$ is positive. This factorization is specific to the spherical model. Our correlation estimator uses the general target \eqref{eq:target}.

\subsection{Optimal regularization}

Write $r=\rho^2$. Since rescaling either direction leaves the squared correlation unchanged, we may restrict attention to estimators $\delta=(\widehat a,\widehat b)$ taking values on the two unit spheres. By \eqref{eq:overlap-target}, the squared population correlation of their fitted variates is $rU(\delta)$, where
\[
U(\delta)=(\widehat a^\top u_\star)^2(\widehat b^\top v_\star)^2.
\]
For $\rho>0$, maximizing expected squared population correlation is therefore equivalent to maximizing the expected utility $\mathbb E U(\delta)$.

We compare ridge CCA with all estimators based on the observations, including randomized estimators. The competitors may know $\rho$, the means, and the identity marginal covariances, but must estimate $u_\star$ and $v_\star$. For the Bayes comparison, we maximize expected utility when the population directions are drawn independently and uniformly from their unit spheres. For the minimax comparison, we minimize the worst expected loss $\mathbb E[1-U]$ over the same spheres. The same ridge estimator is asymptotically optimal under both criteria.

\begin{theorem}[Oracle optimality]\label{thm:oracle}
Under Assumption~\ref{ass:spherical} with $0<\rho<1$, write $r=\rho^2$ and use the penalty pair $\lambda_n^\star=(\lambda_{x,n}^\star,\lambda_{y,n}^\star)$, where
\begin{equation}\label{eq:oracle-penalty}
\lambda_{x,n}^\star=\frac pn\,\frac{1-r}{r},\qquad
\lambda_{y,n}^\star=\frac qn\,\frac{1-r}{r}.
\end{equation}
If $\rho^4\le\gamma_x\gamma_y$, set $\theta_x=\theta_y=0$. Otherwise, let $(\theta_x,\theta_y)\in(0,1)^2$ be the unique solution of
\begin{equation}\label{eq:oracle-overlaps}
\frac{\gamma_x\theta_x}{1-\theta_x}
=\frac{r\theta_y}{1-r\theta_x\theta_y},\qquad
\frac{\gamma_y\theta_y}{1-\theta_y}
=\frac{r\theta_x}{1-r\theta_x\theta_y}.
\end{equation}
Then $Q_n(\lambda_n^\star)\to Q_\star\coloneqq r\theta_x\theta_y$ in probability and in mean for every deterministic sequence $(u_\star,v_\star)$. When $\rho^4>\gamma_x\gamma_y$, the two squared cosines in \eqref{eq:overlap-target} converge in probability and in mean to $\theta_x$ and $\theta_y$, respectively.

The Bayes and minimax limits are
\begin{equation}\label{eq:bayes-minimax}
\sup_\delta\mathbb E U(\delta)\to \theta_x\theta_y,
\qquad
\inf_\delta\sup_{u_\star,v_\star}\mathbb E_{u_\star,v_\star}[1-U(\delta)]
\to 1-\theta_x\theta_y.
\end{equation}
The first expectation averages over the prior, the observations, and any randomization. The second holds the population directions fixed. Ridge CCA at \eqref{eq:oracle-penalty}, with its directions normalized to unit length, attains both limits. The limits are the same whether we use the known means or center each view by its sample mean.
\end{theorem}

The loss in \eqref{eq:correlation-loss} equals $r(1-U)$ in this model. Thus oracle ridge attains the optimal asymptotic expected loss $r-Q_\star$ under both criteria. The theorem does not assert finite-sample optimality or uniqueness of the optimal penalties. For fixed $0<\rho<1$ and positive aspect ratios, $Q_\star<r$, so even the optimal estimated directions fall short of the population CCA optimum. Section~\ref{sec:estimator} addresses how to tune when $\rho$ is unknown.

In each view, the oracle penalty is proportional to the dimension divided by the sample size. For the population variates $u_\star^\top x$ and $v_\star^\top y$, each with variance one, the conditional variance of one given the other is $1-r$. The factor $(1-r)/r$ compares this residual variance with their squared correlation. Thus the oracle rule applies more regularization to the view with more variables and less regularization to both views as $\rho$ increases. The penalties in \eqref{eq:oracle-penalty} coincide exactly when $p=q$. Their limits $\lambda_j^\star=\gamma_j(1-r)/r$, $j\in\{x,y\}$, coincide exactly when $\gamma_x=\gamma_y$.

For example, in Figure~\ref{fig:correlation-objective}(a), $(\gamma_x,\gamma_y)=(.2,.6)$ and $\rho=.8$. The limiting oracle penalties are $(.1125,.3375)$. Solving \eqref{eq:oracle-overlaps} gives $\theta_x\approx .644$ and $\theta_y\approx .459$. The optimal limiting squared correlation of the fitted variates is then $Q_\star\approx .19$, compared with $\rho^2=.64$.

The optimal limiting squared population correlation $Q_\star$ is positive precisely when
\begin{equation}\label{eq:threshold}
\rho^4>\gamma_x\gamma_y.
\end{equation}
The threshold coincides with the weak recovery threshold of \citet[Theorem~1.2]{du2026optimal}. At~equality, Theorem~\ref{thm:oracle} gives $Q_\star=0$. One view may have more variables than observations if the other is sufficiently small. If $\gamma_x\gamma_y\ge1$, then $Q_\star=0$ for every fixed $\rho<1$. Even when \eqref{eq:threshold} holds, a particular choice of penalties can yield zero limiting squared population correlation, as we show in Section~\ref{sec:performance}.

Above the threshold, multiplying the equations in \eqref{eq:oracle-overlaps} by $\theta_x$ and $\theta_y$, respectively, gives
\[
\frac{\gamma_x\theta_x^2}{1-\theta_x}
=\frac{\gamma_y\theta_y^2}{1-\theta_y}
=\frac{Q_\star}{1-Q_\star}.
\]
Since $t^2/(1-t)$ is strictly increasing on $(0,1)$, the view with the larger aspect ratio receives the larger oracle penalty and has the smaller limiting squared overlap.

For equal aspect ratios $\gamma_x=\gamma_y=\gamma$, the positive solution has the simple form
\begin{equation}\label{eq:balanced}
\theta_x=\theta_y=
\frac{1-\sqrt{1-4\gamma+4\gamma^2/r}}{2\gamma},
\qquad r>\gamma.
\end{equation}
The oracle value $Q_\star$ is nondecreasing in signal strength and nonincreasing in either aspect ratio, with strict inequalities in the informative region. For fixed aspect ratios with $\gamma_x\gamma_y<1$, as $r$ decreases to $\sqrt{\gamma_x\gamma_y}$ from above,
\begin{equation}\label{eq:onset}
Q_\star\sim
\frac{4(r-\sqrt{\gamma_x\gamma_y})^2}
{(\sqrt{\gamma_x}+\sqrt{\gamma_y})^2}.
\end{equation}
Thus the attainable squared correlation grows quadratically with the distance from the recovery threshold and can be small even above it.

\subsection{Proof outline}

To derive the oracle penalties, we first consider the Bayes problem under independent uniform priors on the two unit spheres. Given the data, we seek directions that maximize posterior expected utility. Both squared overlaps lie in $[0,1]$, so the posterior expectation of their product is at most the posterior expectation of either one. This leads us to study the posterior second moments of the two directions.

Assume known zero means and let $w=(u,v)$ be the stacked vector of candidate directions. Up to an additive constant, the Gaussian log likelihood is $nw^\top\mathcal B_n w/2$. Integration by parts on the two spheres introduces a second matrix $K_n$. The two matrices are
\begin{equation}\label{eq:oracle-likelihood-main}
\mathcal B_n=\frac1{1-r}
\begin{pmatrix}-rS_{xx}&\rho S_{xy}\\\rho S_{yx}&-rS_{yy}\end{pmatrix},
\qquad
K_n=\operatorname{diag}\bigl((p/n)I_p,(q/n)I_q\bigr)-\mathcal B_n.
\end{equation}
Even with known marginal covariances, the likelihood depends on the sample variances $u^\top S_{xx}u$ and $v^\top S_{yy}v$ as well as the sample covariance $u^\top S_{xy}v$.

Let $\mathcal C=\mathbb E[ww^\top\mid X,Y]$ be the second moment matrix of $w$ under the posterior. Equation~\eqref{eq:oracle-posterior-residual} in Appendix~\ref{app:oracle} gives $\|K_n\mathcal C\|\toP 0$. For any unit eigenvector $z$ of $K_n$ with eigenvalue $\mu$, we have
$|\mu|z^\top\mathcal C z\le\|K_n\mathcal C\|$.
Thus the posterior second moment along $z$ vanishes in probability if $|\mu|$ stays bounded away from zero. We therefore look for eigenvalues of $K_n$ near zero. Appendix~\ref{app:oracle} also relates $K_n$ to the spectral construction of \citet[Section 2]{du2026optimal}.

Recall the block matrices $B_\lambda$ and $C$ in the generalized eigenvalue representation \eqref{eq:pencil}. At the oracle penalties,
\begin{equation}\label{eq:oracle-ridge-main}
K_n=\frac r{1-r}\biggl(B_{\lambda_n^\star}-\frac C\rho\biggr).
\end{equation}
The terms $p/n$ and $q/n$ in \eqref{eq:oracle-likelihood-main} come from the two sphere constraints. Factoring out $r/(1-r)$ turns these terms into the penalties in \eqref{eq:oracle-penalty}.

Let $\mu_{0,n}=\lambda_{\min}(K_n)$ and choose a corresponding unit eigenvector $z_{0,n}$. Subtract $(1-r)\mu_{0,n}/r$ from both oracle penalties and denote the resulting ridge matrix by $B'$. By \eqref{eq:oracle-ridge-main},
\[
 K_n-\mu_{0,n} I=\frac{r}{1-r}\biggl(B'-\frac{C}{\rho}\biggr)\succeq0.
\]
Thus $\rho B'\succeq C$ and $Cz_{0,n}=\rho B'z_{0,n}$. When $B'$ is positive definite, the quotient $z^\top Cz/(z^\top B'z)$ is at most $\rho$ for every $z\ne0$, with equality at $z_{0,n}$. Hence $\rho$ is the leading root.

Above the threshold, $\mu_{0,n}\toP0$. With probability tending to one, the adjusted penalties are positive and all other eigenvalues of $K_n$ stay bounded away from zero. Let $a_0,b_0$ be the two blocks of $z_{0,n}$, each normalized to unit length.

To see why $(a_0,b_0)$ nearly maximizes posterior expected utility, decompose any competing unit directions as $a=\alpha a_0+a_\perp$ and $b=\beta b_0+b_\perp$, where $a_\perp\perp a_0$ and $b_\perp\perp b_0$. Both $(a_\perp,0)$ and $(0,b_\perp)$ are orthogonal to $z_{0,n}$. The spectral gap and the bound on $\|K_n\mathcal C\|$ imply that the posterior second moments of $a_\perp^\top u$ and $b_\perp^\top v$ vanish in probability, uniformly over $a,b$. Since the projections are bounded in absolute value by one, the proof of Lemma~\ref{lem:oracle-conditional} gives
\[
 \mathbb E[U(a,b)\mid X,Y]
 =\alpha^2\beta^2\,\mathbb E[U(a_0,b_0)\mid X,Y]+o_P(1)
\]
uniformly over $a,b$. The largest possible factor $\alpha^2\beta^2$ is one, attained by $(a_0,b_0)$.

An eigenvector perturbation bound \citep{yu2015useful} shows that removing the penalty adjustment changes the two unit directions by $o_P(1)$ up to a common sign. Oracle ridge therefore attains the same limiting expected utility. Further posterior identities give \eqref{eq:oracle-overlaps}.

At any fixed pair of positive penalties, the leading root is simple almost surely. Rotating the two views separately rotates the fitted directions accordingly, up to a common sign that leaves the loss unchanged. This equivariance makes the risk of oracle ridge constant over the population directions. Since the Bayes risk is a lower bound on the minimax risk, attaining the Bayes limit with constant risk also gives minimax attainment \citep{lehmann1998theory}.

Below the threshold, all eigenvalues of $K_n$ stay bounded away from zero with probability tending to one, and the optimal posterior expected utility tends to zero. At equality, we compare experiments. Rescaling one view and adding independent Gaussian noise reduces $\rho$ while preserving the marginal covariances and directions. The optimal Bayes utility is therefore nondecreasing in $\rho$, and its limit from above gives the zero value at the threshold. Appendix~\ref{app:oracle} proves these claims and handles sample centering.

\begin{figure}[t]
\centering
\includegraphics[width=.98\textwidth]{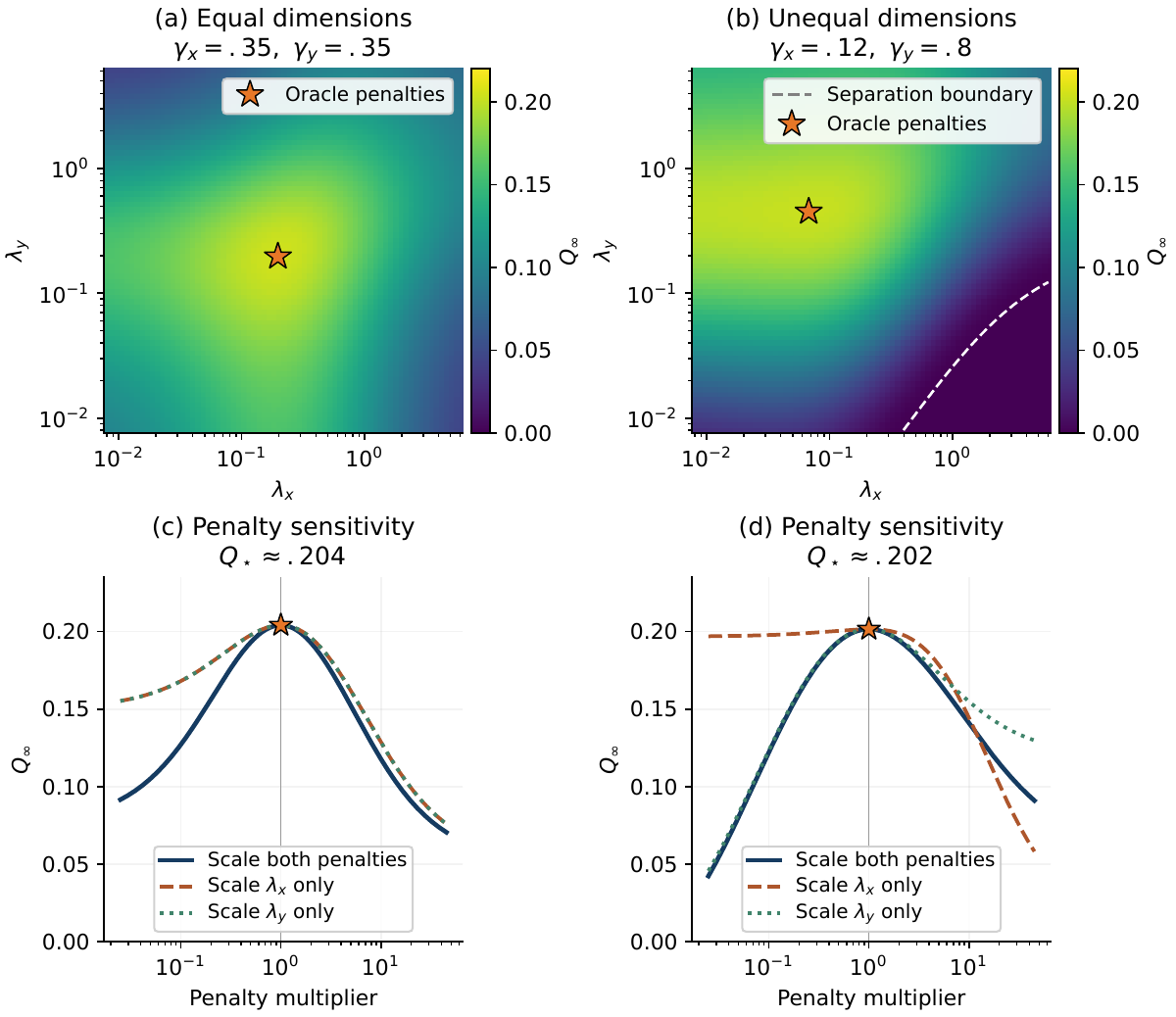}
\caption{Limiting squared population correlation of ridge CCA at $\rho=.8$. The left column uses $(\gamma_x,\gamma_y)=(.35,.35)$ and the right column uses $(.12,.8)$. Panels (a) and (b) show $Q_\infty(\lambda_x,\lambda_y)$, with stars marking the limiting oracle penalties. The dashed curve in (b) separates penalties for which the limiting leading root exceeds the noise edge from those for which it equals the edge. Below and to the right of the curve, $Q_\infty=0$. Panels (c) and (d) show how the limiting squared population correlation changes when we multiply one or both oracle penalties by a common factor. The two curves obtained by varying a single penalty coincide in (c). The squared population optimum is $.64$, and the oracle values are approximately $.204$ and $.202$, respectively.}
\label{fig:performance}
\end{figure}

\subsection{Population correlation at arbitrary penalties}\label{sec:performance}

Figure~\ref{fig:performance} shows how performance changes as we vary the penalties around their oracle values. Proposition~\ref{prop:performance} in Appendix~\ref{app:performance} gives a scalar formula for the limit $Q_\infty(\lambda)$ of $Q_n(\lambda)$ at arbitrary positive penalties. The limit is continuous, and convergence is uniform in probability on every fixed compact search set $K\subset(0,\infty)^2$.

We can therefore replace $Q_n$ by $Q_\infty$ in both terms of \eqref{eq:loss-decomposition} with an error that vanishes in probability, even when the selected penalties depend on the data. This lets us study how restricting the search to $K$ affects the best attainable squared correlation and how much we lose by choosing a suboptimal pair within $K$. The formula requires $\rho,\gamma_x,\gamma_y$. Section~\ref{sec:estimator} estimates $Q_n$ directly from the data.

The formula also identifies when a fit is informative. For the theoretical calculation, rotate the population directions to the first coordinates and remove those two signal columns. The remaining views are independent. Their limiting generalized eigenvalue spectrum is called the \emph{noise spectrum}, or \emph{bulk}, and its upper endpoint is the \emph{noise edge}. This terminology follows the distinction between the bulk and separated eigenvalues in ordinary CCA \citep{bao2019canonical,bykhovskaya2025high}. In the spherical model, $Q_\infty(\lambda)>0$ when the leading regularized root converges to a value strictly above this edge, and $Q_\infty(\lambda)=0$ when it converges to the edge. Both the root and the edge depend on the penalties.

Figure~\ref{fig:performance}(d) illustrates how sensitive performance can be to each penalty when the views have unequal dimensions. We vary one penalty at a time and hold the other at its oracle value. Reducing the smaller view's oracle penalty by a factor of ten lowers the limiting squared population correlation from $.202$ to $.198$. The same reduction in the larger view lowers it to $.124$, even though the limiting regularized root increases from $.800$ to $.924$. Thus maximizing the sample objective in \eqref{eq:ridge-root} can lead to poor penalty choices.

In Figure~\ref{fig:performance}(b), the signal is above the recovery threshold \eqref{eq:threshold} throughout the panel. Yet only penalties on one side of the dashed curve give $Q_\infty(\lambda)>0$. Appendix~\ref{app:performance} gives the formula and its proof. Simulations in Appendix~\ref{sec:performance-check} compare the limit with the population performance of fitted directions, including an example with zero limiting performance.
\section{Estimating the population correlation of fitted variates}\label{sec:estimator}

The oracle penalties in Section~\ref{sec:oracle} depend on the unknown population canonical correlation. We now develop an estimator of $Q_n(\lambda)$ that uses only the training data and does not require the spherical model. We choose the penalties by maximizing this estimate.

Fix a penalty pair $\lambda$ and suppress it from the notation. Use the normalization and generalized eigenbasis in Section~\ref{sec:ridge-definition}. The training and population score covariance matrices are
\begin{align}
V_n&=\begin{pmatrix}
\widehat a^\top S_{xx}\widehat a&\widehat a^\top S_{xy}\widehat b\\
\widehat b^\top S_{yx}\widehat a&\widehat b^\top S_{yy}\widehat b
\end{pmatrix}
=\begin{pmatrix}\frac12-\lambda_x\|\widehat a\|^2&s_n/2\\s_n/2&\frac12-\lambda_y\|\widehat b\|^2\end{pmatrix},\label{eq:training-matrix}\\
M_n&=\begin{pmatrix}
\widehat a^\top\Sigma_{xx}\widehat a&\widehat a^\top\Sigma_{xy}\widehat b\\
\widehat b^\top\Sigma_{yx}\widehat a&\widehat b^\top\Sigma_{yy}\widehat b
\end{pmatrix}.\label{eq:population-matrix}
\end{align}
The second expression for $V_n$ follows from the ridge eigenvalue equation and normalization when $s_n>0$. The matrix $M_n$ is the covariance of the fitted scores on a new observation, conditional on the training data, and $Q_n=(M_n)_{12}^2/\{(M_n)_{11}(M_n)_{22}\}$. Replacing $M_n$ by $V_n$ would give the squared training correlation.

To correct for using the same observations to learn and evaluate the directions, we seek a $2\times2$ matrix $A$ such that $AV_nA^\top$ estimates $M_n$. We derive $A$ from an exact identity for the scores of an omitted observation and two approximations that allow us to compute the correction from a single fit.

\subsection{Motivation from leave-one-out cross-validation}\label{sec:loo-motivation}

Suppose initially that the population means are known and let $x_i,y_i$ denote the observations after subtracting these means. Fit ridge CCA after omitting observation $i$, keeping the covariance divisor equal to $n$. Using only the retained observations, normalize the two fitted directions $\widehat a_{-i},\widehat b_{-i}$ separately to unit Euclidean length.

Define the omitted scores and the leave-one-out estimate of their covariance matrix by
\[
 z_i^{(-i)}=
 \begin{pmatrix}\widehat a_{-i}^{\top}x_i\\ \widehat b_{-i}^{\top}y_i\end{pmatrix},
 \qquad
 \widehat M_{\mathrm{LOO}}=\frac1n\sum_{i=1}^n z_i^{(-i)}(z_i^{(-i)})^\top.
\]
Conditional on the retained observations, the directions are fixed and the omitted pair has its original distribution. Each outer product is therefore unbiased for the population score covariance matrix of the corresponding deleted fit. For earlier uses of cross-validation in CCA, see \citet{leurgans1993canonical} and \citet[Section 2.5]{gonzalez2008cca}.

Our target $M_n$ uses the full fit and the normalization in \eqref{eq:normalization}. To relate $\widehat M_{\mathrm{LOO}}$ to $M_n$, we need to account for the change of scale and show that deleting one observation has little effect on the directions. We also want to avoid fitting ridge CCA $n$ additional times. We first derive an identity that relates the omitted scores to the full fit.

\subsection{Leave-one-out identity}\label{sec:loo-identity}

Recall the block matrices $C$ and $B_\lambda$ in \eqref{eq:pencil}. With known means and covariance divisor $n$, define
\[
U_i=n^{-1/2}\begin{pmatrix}x_i&0\\0&y_i\end{pmatrix},\qquad
J=\begin{pmatrix}0&1\\1&0\end{pmatrix},\qquad
E_t=\begin{pmatrix}t&-1\\-1&t\end{pmatrix}.
\]
Deleting observation $i$ gives the pair $(C-U_iJU_i^\top,B_\lambda-U_iU_i^\top)$. Each change has rank at most two because $U_i$ has one column per view.

Let $t_i$ be the leading root after deletion. Scale its eigenvector $k_i$ so that $w_1^\top B_\lambda k_i=1$. This fixes the coefficient of $w_1$ in the full generalized eigenbasis and is possible with high probability under the assumptions of Theorem~\ref{thm:general}.

The full and deleted fits give scores $h_i=U_i^\top w_1$ and $q_i=U_i^\top k_i$ for observation $i$, both scaled by $1/\sqrt n$.

Since $E_t=tI_2-J$, the deleted eigenvalue equation is $(C-t_iB_\lambda)k_i=-U_iE_{t_i}q_i$. Multiplying by $w_k^\top$ and using $Cw_k=d_kB_\lambda w_k$ gives
\[
(d_k-t_i)w_k^\top B_\lambda k_i=-w_k^\top U_iE_{t_i}q_i,\qquad k\ge2.
\]
To collect the contributions from the nonleading eigenvectors, write
\[
R(t)=\sum_{k\ge2}\frac{w_kw_k^\top}{d_k-t},
\qquad G_i(t)=U_i^\top R(t)U_i.
\]
Here $G_i(t)$ is a $2\times2$ matrix for observation $i$. Expanding $k_i$ in the full basis and multiplying by $U_i^\top$ gives
\begin{equation}\label{eq:loo-correction}
\begin{aligned}
k_i&=w_1-R(t_i)U_iE_{t_i}q_i,\\
q_i&=\{I_2+G_i(t_i)E_{t_i}\}^{-1}h_i.
\end{aligned}
\end{equation}
These identities are exact whenever the normalization is possible, $t_i\ne d_k$ for $k\ge2$, and the indicated inverse exists. The inverse corrects both scores jointly.

The scale of $k_i$ depends on the full fit, including observation $i$. Thus the conditional unbiasedness argument for $z_i^{(-i)}$ does not apply directly to $q_i$. To compare the two, write $k_{i,x}$ and $k_{i,y}$ for the two blocks of $k_i$. Up to a common sign,
\[
 \sqrt n\,q_i=\operatorname{diag}(\|k_{i,x}\|,\|k_{i,y}\|)\,z_i^{(-i)}.
\]
Appendix~\ref{app:separated} uses stability under deletion to show that these two lengths are uniformly close to $\|\widehat a\|$ and $\|\widehat b\|$ under the assumptions of Theorem~\ref{thm:general}.

\subsection{Covariance correction}\label{sec:covariance-correction}

Under the assumptions of Theorem~\ref{thm:general}, separation of the leading root ensures that deleting one observation changes the root and the fitted directions by vanishing amounts. Why, then, do we need to correct the scores? In proportional dimensions, the norms of $x_i$ and $y_i$ can grow with $n$. Even a small change in a direction can appreciably change its inner product with the omitted observation. The $2\times2$ inverse in \eqref{eq:loo-correction} need not approach the identity.

We approximate this inverse in two steps. First, replace $t_i$ by $s_n$ in $G_i(t_i)$ and $E_{t_i}$. Since $R(t)$ omits the leading term in the spectral expansion of $(C-tB_\lambda)^{-1}$, we can evaluate it at a simple leading root to obtain the reduced inverse
\begin{equation}\label{eq:reduced-inverse}
R_0=R(s_n)=\sum_{k\ge2}\frac{w_kw_k^\top}{d_k-s_n}.
\end{equation}
The sum includes all eigenvectors with negative or zero eigenvalues. The subscript $0$ denotes the unsmoothed correction. Section~\ref{sec:stabilization} introduces smoothing of the eigenvalue differences.

The second approximation parallels generalized cross-validation (GCV). In ridge regression, GCV replaces the individual diagonal entries of the smoothing matrix by their average, the normalized trace \citep{golub1979generalized}. Each observation in ridge CCA contributes two scores. We replace the $2\times2$ matrices $G_i(s_n)$ by their average before taking the inverse in \eqref{eq:loo-correction}.

For Gaussian data with known means, the conditional distribution of $[X\ Y]$ given its Gram matrix $[X\ Y]^\top[X\ Y]$ is invariant under orthogonal rotations of the rows. Together with the bounds from eigenvalue separation, this invariance makes the matrices $G_i(s_n)$ concentrate around their average.

Partition $R_0$ by view. The upper left entry of the average is
\[
 \frac1n\sum_{i=1}^n\frac{x_i^\top R_{0,xx}x_i}{n}
 =\frac1n\tr\biggl(R_{0,xx}\frac1n\sum_{i=1}^n x_ix_i^\top\biggr)
 =\frac1n\tr(R_{0,xx}S_{xx}).
\]
The other entries follow in the same way. Set $\nu=n$ for known means and $\nu=n-1$ for sample centering, as explained below. Define
\begin{equation}\label{eq:trace-matrix}
G_0=\frac1\nu\begin{pmatrix}
\tr(R_{0,xx}S_{xx})&\tr(R_{0,xy}S_{yx})\\
\tr(R_{0,yx}S_{xy})&\tr(R_{0,yy}S_{yy})
\end{pmatrix},\qquad
A_0=(I_2+G_0E_{s_n})^{-1}.
\end{equation}
For known means, $G_0=n^{-1}\sum_{i=1}^n G_i(s_n)$. The two approximations to \eqref{eq:loo-correction} give
\[
\begin{aligned}
 q_i&=\{I_2+G_i(t_i)E_{t_i}\}^{-1}h_i\\
    &\approx\{I_2+G_i(s_n)E_{s_n}\}^{-1}h_i\\
    &\approx(I_2+G_0E_{s_n})^{-1}h_i=A_0h_i.
\end{aligned}
\]

Since $q_i$ includes the factor $1/\sqrt n$, the pooled covariance is $\sum_{i=1}^n q_iq_i^\top$. Appendix~\ref{app:separated} proves its consistency for $M_n$ under the assumptions of Theorem~\ref{thm:general}. Substituting $A_0h_i$ for $q_i$ gives
\[
\sum_{i=1}^n(A_0h_i)(A_0h_i)^\top
=A_0\biggl(\sum_{i=1}^n h_ih_i^\top\biggr)A_0^\top
=A_0V_nA_0^\top.
\]
We thus estimate the population covariance matrix and squared correlation by
\begin{equation}\label{eq:estimator}
\widehat M_0=A_0V_nA_0^\top,\qquad
\widehat Q_{0,n}=\frac{(\widehat M_0)_{12}^{\,2}}
{(\widehat M_0)_{11}(\widehat M_0)_{22}}.
\end{equation}
We call \eqref{eq:estimator} the \emph{covariance correction}. Since the correction preserves positive semidefiniteness, $\widehat Q_{0,n}\in[0,1]$ whenever both estimated variances are positive. Section~\ref{sec:mechanism} evaluates the two approximations separately and shows why retaining the full $2\times2$ inverse matters.

Subtracting sample means makes the centered observations dependent. For Gaussian data, the centered scatter matrix is a sum of outer products of $n-1$ independent contrasts. These are linear combinations of the observations whose coefficient vectors form an orthonormal basis for the subspace perpendicular to $\mathbf1_n$. Averaging over the contrasts gives the trace divisor $\nu=n-1$ in \eqref{eq:trace-matrix}. The sample covariances still use divisor $n$. See \eqref{eq:centering-exact} and \eqref{eq:centering-correction} in Appendix~\ref{app:separated}.

At a tied leading root, $d_2-s_n=0$ in \eqref{eq:reduced-inverse}. The smoothed inverse in Section~\ref{sec:stabilization} remains defined at ties. The exceptional cases in Step~3 below have vanishing probability under the assumptions of Theorem~\ref{thm:general}.

\subsection{Estimation and tuning procedure}\label{sec:estimation-procedure}

For a prespecified finite set of positive penalty pairs, the procedure is as follows.
\begin{enumerate}
\item Center the paired data using the known or sample means. Form $S_{xx}$, $S_{xy}$, and $S_{yy}$ with divisor $n$, and set $\nu=n$ or $n-1$, respectively.
\item At each penalty pair, solve $Cw_k=d_kB_\lambda w_k$ with $B_\lambda$ and $C$ from \eqref{eq:pencil}. Normalize the maximizing directions in \eqref{eq:ridge-root} as in \eqref{eq:normalization} and compute $V_n$ from \eqref{eq:training-matrix}. For a simple leading root, compute $R_0$ and $G_0$ from \eqref{eq:reduced-inverse} and \eqref{eq:trace-matrix}.
\item If the leading root is tied or $I_2+G_0E_{s_n}$ is singular, set $\widehat M_0=0$. Otherwise compute $A_0$ and $\widehat M_0$ from \eqref{eq:trace-matrix} and \eqref{eq:estimator}. Set $\widehat Q_{0,n}=0$ if the leading root or either estimated variance is zero, and use \eqref{eq:estimator} otherwise.
\item Maximize $\widehat Q_{0,n}$ over the candidates, breaking ties by a fixed rule. Return the selected pair $\widehat\lambda_n$, its fitted directions, and the estimated squared population correlation.
\end{enumerate}
One fit to the full sample suffices for each candidate penalty pair. The procedure requires no refitting after deletion and introduces no smoothing parameter. Theorem~\ref{thm:general} establishes consistency of the estimate under separation, and Corollary~\ref{cor:tuning} justifies maximizing it to select penalties.

Choose variable scales and candidate penalties before fitting. Ridge depends on the units of measurement. If a view is multiplied by $c\ne0$, multiply its penalty by $c^2$ to preserve the fitted scores up to scale. Use the training means and scales when evaluating new observations. Standardizing features using estimated variances is useful in applications, but the resulting random transformation is not covered by the theorems below.
\section{Consistency and tuning}\label{sec:tuning}

Suppose we can consistently estimate the squared population correlation at each fixed penalty pair. Does the estimate remain accurate when we choose the penalties by maximizing it? Maximization can favor fits whose performance we overestimate. On a fixed finite grid, pointwise consistency suffices by a union bound. We establish uniform consistency over a compact search set $K$, which also allows us to search over a continuum of penalties or increasingly fine grids within $K$.

\subsection{Uniform consistency under eigenvalue separation}

We return to the general covariance model of Section~\ref{sec:setup}. We allow correlated features within each view, multiple nonzero population canonical correlations, and either dimension to exceed $n$. We assume that $p/n$ and $q/n$ remain bounded but do not require them to converge.

Recall that $M_n(\lambda)$ in \eqref{eq:population-matrix} is the population covariance matrix of the fitted scores and $Q_n(\lambda)$ is their squared population correlation. Equation~\eqref{eq:estimator} gives their estimates $\widehat M_0(\lambda)$ and $\widehat Q_{0,n}(\lambda)$. The two largest generalized eigenvalues of $(C,B_\lambda)$ in \eqref{eq:pencil} are $d_1(\lambda)=s_n(\lambda)$ and $d_2(\lambda)$.

\begin{theorem}[Uniform consistency under a spectral gap]\label{thm:general}
Suppose the observation pairs are independent with a common Gaussian distribution, $p+q\le Dn$, $\|\Sigma\|\le M$, and $\Sigma_{xx},\Sigma_{yy}\succeq mI$, where $D,M,m>0$ are fixed. Let $K\subset[\ell,L]^2$ be fixed, deterministic, nonempty and compact, where $0<\ell<L<\infty$. If, for some fixed $g>0$,
\begin{equation}\label{eq:uniform-gap}
\Pr\Bigl\{\inf_{\lambda\in K}[d_1(\lambda)-d_2(\lambda)]\ge g\Bigr\}\to 1,
\end{equation}
then, with either known means or sample centering used consistently,
\begin{equation}\label{eq:uniform-consistency}
\sup_{\lambda\in K}\|\widehat M_0(\lambda)-M_n(\lambda)\|\toP0,
\qquad
\sup_{\lambda\in K}|\widehat Q_{0,n}(\lambda)-Q_n(\lambda)|\toP0.
\end{equation}
The smoothed version defined in Section~\ref{sec:stabilization} satisfies the same limits as in \eqref{eq:uniform-consistency} for any deterministic sequence of positive smoothing parameters $\eta_n\to0$.
\end{theorem}

The targets $M_n$ and $Q_n$ are random because the fitted directions depend on the training data. The estimates track these targets uniformly over $K$ without requiring either target to have a deterministic limit.

The bound on $\|\Sigma\|$ controls the sample covariance norms and, together with the penalty bounds, keeps the regularized covariance matrices well conditioned. The lower marginal covariance bounds keep the population variances of the fitted scores away from zero.

Condition~\eqref{eq:uniform-gap} requires a fixed positive gap between the two leading \emph{sample} roots throughout $K$ with probability tending to one. The roots are symmetric about zero by Section~\ref{sec:ridge-definition}, so $d_2\ge-d_1$. On the event in \eqref{eq:uniform-gap}, we therefore have $2s_n=2d_1\ge d_1-d_2\ge g$ throughout $K$. The gap stabilizes the fitted directions under deletion of an observation. It also controls the reduced inverse in \eqref{eq:reduced-inverse}, since $|d_k-s_n|\ge g$ for every $k\ge2$.

Even when the leading population canonical pair is unique, the signal may be too weak to produce a separated sample root in high dimensions. This can happen even in ordinary CCA \citep{bao2019canonical,bykhovskaya2025high}. A singleton $K$ gives a guarantee at one penalty pair. For tuning, Theorem~\ref{thm:general} assumes separation over the whole search set. A positive observed gap at the selected pair alone does not verify \eqref{eq:uniform-gap}. Section~\ref{sec:separation-examples} gives two examples where the condition holds.

\subsection{Proof outline}

The proof in Appendix~\ref{app:separated} follows the construction of the estimator in four steps. We assume known means until the final step, where we also treat sample centering.

First, deleting observation $i$ can change $C$ and $B_\lambda$ by a nonvanishing amount in operator norm. We bound the effect along the two leading generalized eigenvectors of each fit. For the full fit, we choose the eigenvectors as functions of the joint Gram matrix $[X\ Y]^\top[X\ Y]$. Conditional on this matrix, the eigenvectors are fixed and the distribution of the data is invariant under orthogonal rotations of the rows. This symmetry lets us bound the scores of observation $i$ even though it enters the fit. For the deleted fit, independence of the omitted observation gives Gaussian tail bounds directly. The variational characterization of the roots then shows that deleting one or two observations changes the leading roots by a vanishing amount. The gap gives stability of the directions through an eigenvector perturbation argument of Davis--Kahan type \citep{yu2015useful}.

Second, we bound the $2\times2$ inverses in \eqref{eq:loo-correction} using the gap and the Woodbury identity \citep[Section 1]{hager1989updating}. The same conditional rotation invariance gives concentration of $G_i(s_n)=U_i^\top R_0U_i$ around the trace average $G_0$ in \eqref{eq:trace-matrix}. Together with root stability, these bounds justify both approximations in Section~\ref{sec:covariance-correction}. For each fixed penalty pair, the deleted scores $q_i$ on the scale of \eqref{eq:loo-correction} satisfy
\[
 \biggl\|\sum_{i=1}^n q_iq_i^\top-A_0V_nA_0^\top\biggr\|\toP0.
\]

Third, we identify the target of $\sum_i q_iq_i^\top$. We start with the scores $z_i^{(-i)}$ from Section~\ref{sec:loo-motivation}, computed using unit directions fitted without observation $i$. To handle dependence due to overlapping training sets, we compare the fits omitting $i$ and $j$ separately with a common fit omitting both. Conditional on the remaining data, the two score pairs computed with this common fit are independent. Stability under deletion and bounds on Gaussian fourth moments control the errors in this replacement. This leave-two-out argument shows that $\widehat M_{\mathrm{LOO}}$ estimates the population score covariance of the full fit with unit directions. The block lengths of $k_i$ are uniformly close to $\|\widehat a\|$ and $\|\widehat b\|$, so the rescaling in Section~\ref{sec:loo-identity} recovers $M_n$.

Finally, the gap controls variation of the target and estimated covariance matrices with respect to the penalties. A finite covering of $K$, together with these continuity bounds, extends pointwise consistency to uniform consistency. Population score variances bounded away from zero permit taking the squared correlation ratio. With sample centering, the same rotation invariance holds for the matrix of $n-1$ independent Gaussian contrasts described in Section~\ref{sec:estimator}. Applying the argument to these contrasts gives the trace divisor $\nu=n-1$.

\subsection{Estimation after selection and tuning regret}

The following comparison bounds both the estimation error after selection and the tuning regret in \eqref{eq:loss-decomposition} for any uniformly consistent criterion $\widehat Q_n$. The same principle underlies the uniform GCV guarantees for ridge regression in \citet{patil2021uniform}.

\begin{corollary}[Correlation estimation after selection and tuning regret]\label{cor:tuning}
Let $\widehat Q_n$ be a data-dependent criterion satisfying
$\sup_{\lambda\in K}|\widehat Q_n(\lambda)-Q_n(\lambda)|\toP0$.
Then every measurable penalty choice $\widehat\lambda_n\in K$ satisfies
$\widehat Q_n(\widehat\lambda_n)-Q_n(\widehat\lambda_n)\toP0$.
If, for a nonnegative optimization tolerance $\epsilon_n$,
\[
\widehat Q_n(\widehat\lambda_n)
\ge\sup_{\lambda\in K}\widehat Q_n(\lambda)-\epsilon_n,
\qquad\epsilon_n=o_P(1),
\]
then
\begin{equation}\label{eq:regret}
0\le\sup_{\lambda\in K}Q_n(\lambda)-Q_n(\widehat\lambda_n)
\le2\sup_{\lambda\in K}|\widehat Q_n(\lambda)-Q_n(\lambda)|+\epsilon_n\toP0.
\end{equation}
For a finite grid, the same bound holds relative to that grid.
\end{corollary}
\begin{proof}
Let $\Delta_n=\sup_{\lambda\in K}|\widehat Q_n(\lambda)-Q_n(\lambda)|$. The absolute estimation error at any selected pair is at most $\Delta_n$, which proves the first assertion. For an approximate maximizer $\widehat\lambda_n$ and any $\lambda\in K$,
\[
\begin{aligned}
Q_n(\lambda)
&\le \widehat Q_n(\lambda)+\Delta_n\\
&\le \widehat Q_n(\widehat\lambda_n)+\epsilon_n+\Delta_n\\
&\le Q_n(\widehat\lambda_n)+\epsilon_n+2\Delta_n.
\end{aligned}
\]
Taking the supremum over $\lambda\in K$ gives \eqref{eq:regret}.
\end{proof}

The factor of two in \eqref{eq:regret} accounts for two possible errors. We may underestimate the squared correlation of the best candidate and overestimate that of the selected candidate. For example, if every estimate on a grid is within $.01$ of its population value, maximizing the estimate exactly incurs a tuning regret of at most $.02$ on that grid.

Uniform consistency gives accurate estimates at any selected pair and vanishing tuning regret for approximate maximizers. Neither conclusion requires a unique maximizer or convergence of the selected penalties. By Theorem~\ref{thm:general}, both guarantees apply to the procedure in Section~\ref{sec:estimation-procedure} with $\widehat Q_n=\widehat Q_{0,n}$.

The benchmark in Corollary~\ref{cor:tuning} is the best population performance among the candidate fits. In the spherical model, Corollary~\ref{cor:adaptive} gives sufficient conditions under which tuning with the smoothed estimator also attains the oracle value $Q_\star$ from Theorem~\ref{thm:oracle}.

\subsection{Examples satisfying the separation condition}\label{sec:separation-examples}

Appendix~\ref{app:separated-path} verifies separation in two Gaussian models used in Section~\ref{sec:numerics}. The first lets us compare the selected fit with the oracle benchmark from Section~\ref{sec:oracle}. The second shows how to establish consistency with correlated features in each view, even without an explicit limit for the fitted squared population correlation.

In the spherical model of Assumption~\ref{ass:spherical}, take aspect ratios $(.2,.6)$ and population canonical correlation $.8$. Proposition~\ref{prop:separated-path} uses the limiting spectral equations to verify \eqref{eq:uniform-gap} along the entire path $\lambda=(.2t,.6t)$, $.1\le t\le3$. The path contains the limiting oracle penalties at $t=9/16$.

In the model of Appendix~\ref{app:nonspherical-path}, variables within each view occur in pairs with correlation $.6$ and common variance $5/2$. The marginal covariance eigenvalues are $1$ and $4$. The aspect ratios are $(.1,.3)$ and the only nonzero population canonical correlation is $.9$. We consider the path $\lambda=(.1t,.3t)$, $.02\le t\le1$.

Scale the population canonical directions $a_\star,b_\star$ so that each score has population variance one. In this model, $\|a_\star\|^2=\|b_\star\|^2=5/8$. Evaluating \eqref{eq:ridge-root} at these directions and the largest penalties on the path gives a lower bound for $d_1$ throughout the path. This bound converges in probability to
\[
 \frac{.9}{\sqrt{(1+.1\cdot5/8)(1+.3\cdot5/8)}}\approx .8012.
\]

The matrix $T_\lambda$ in Section~\ref{sec:ridge-definition} is obtained by multiplying its ordinary CCA counterpart $T_0$ on the left and right by matrices of operator norm at most one. Hence $d_2(\lambda)$ is at most the second ordinary CCA root $d_2(0)$. Ordinary CCA is invariant under invertible changes of coordinates within each view. We can therefore choose coordinates so that only the $(1,1)$ entry of the population cross-covariance matrix is nonzero. Removing the first column of the transformed $X$ leaves two independent Gaussian views. Eigenvalue interlacing bounds $d_2(0)$ from above by their largest ordinary sample canonical correlation. For independent views, \citet[Theorem~1.5]{bao2019canonical} give the limit of the largest squared canonical correlation. Taking the square root, we find that our upper bound converges in probability to
\[
 \sqrt{.1(1-.3)}+\sqrt{.3(1-.1)}\approx .7842.
\]
Thus $d_1>.8$ and $d_2<.79$ uniformly along the path with probability tending to one. Proposition~\ref{prop:nonspherical-path} verifies \eqref{eq:uniform-gap} with the conservative choice $g=1/200$.

Both examples use population information to verify separation along a prespecified path. In practice, a wider search may include nearly tied leading roots. We next ask whether the covariance correction remains consistent as the gap vanishes.

\section{Extension to vanishing eigenvalue gaps}\label{sec:stabilization}

The two leading sample roots need not be separated when the association between the views is weak or absent. Deleting one observation can then change the fitted directions substantially. Can we still estimate the squared population correlation of the fitted variates? In the spherical model of Section~\ref{sec:oracle}, regularizing the covariance correction gives consistency without the separation condition in Theorem~\ref{thm:general}.

\subsection{Spectral regularization}

The reduced inverse $R_0$ in \eqref{eq:reduced-inverse} weights each nonleading eigenvector by $1/(d_k-s_n)$. As $d_2$ approaches $s_n$, the weight on the second eigenvector can become large even if $B_\lambda$ is well conditioned.

We use a bandwidth $\eta_n>0$ to limit these weights. At fixed ridge penalties $\lambda_x,\lambda_y$, changing $\eta_n$ affects the covariance and correlation estimates but leaves the fitted directions and $Q_n$ unchanged. Different bandwidths may lead us to select different penalties.

For a nonzero eigenvalue difference $\delta$, computing $1/\delta$ amounts to solving $\delta z=1$. Tikhonov regularization gives the penalized least squares solution \citep[Sections 2.4 and 2.7.1]{hansen2008regularization}
\[
\underset{z\in\mathbb R}{\arg\min}\{(\delta z-1)^2+\eta_n^2z^2\}
=\frac{\delta}{\delta^2+\eta_n^2}.
\]
Applying this formula with $\delta=d_k-s_n$ to the generalized eigenvalues of $(C,B_\lambda)$ in \eqref{eq:pencil} gives
\begin{equation}\label{eq:smooth-resolvent}
R_\eta=\sum_{k=1}^{p+q}
\frac{d_k-s_n}{(d_k-s_n)^2+\eta_n^2}\,w_kw_k^\top
=\operatorname{Re}\bigl[\{C-(s_n+\mathrm{i}\eta_n)B_\lambda\}^{-1}\bigr].
\end{equation}
For a nonzero difference $\delta=d_k-s_n$, smoothing multiplies the original weight by $\delta^2/(\delta^2+\eta_n^2)$. This reduces its magnitude by at least half when $|\delta|\le\eta_n$ and has little effect when $|\delta|$ is much larger than $\eta_n$. All eigenvectors at $s_n$ receive weight zero, and all weights are bounded in absolute value by $1/(2\eta_n)$.

Replacing $R_0$ by $R_\eta$ in \eqref{eq:trace-matrix} gives $G_\eta$ and $A_\eta$. Our estimates are
\begin{equation}\label{eq:smoothed-estimator}
\widehat M_\eta=A_\eta V_nA_\eta^\top,
\qquad
\widehat Q_{\eta,n}=\frac{(\widehat M_\eta)_{12}^{\,2}}
{(\widehat M_\eta)_{11}(\widehat M_\eta)_{22}}.
\end{equation}
Use the centering and divisors in Section~\ref{sec:estimation-procedure}. If the leading root is tied, \eqref{eq:smooth-resolvent} remains well defined. Compute $V_n$ using the pair selected as in Section~\ref{sec:ridge-definition}. Set $\widehat M_\eta=0$ if $I_2+G_\eta E_{s_n}$ is singular, and set $\widehat Q_{\eta,n}=0$ if the leading root or either estimated variance is zero.

The subscripts $0$ and $\eta$ distinguish the unsmoothed and smoothed corrections. We omit the index $n$ on $R_\eta,G_\eta,A_\eta$, and $\widehat M_\eta$ unless comparing sample sizes.

\subsection{Uniform consistency in the one-pair model}

Under Assumption~\ref{ass:spherical}, the views are jointly Gaussian with identity marginal covariances and at most one nonzero population canonical correlation. We still estimate the population score covariance $M_n$ and squared correlation $Q_n$.

\begin{theorem}[Uniform consistency in the one-pair model]\label{thm:uniform}
Suppose Assumption~\ref{ass:spherical} holds. Let $K$ be a fixed nonempty compact subset of $(0,\infty)^2$. Let $(\eta_n)$ be a deterministic sequence of positive bandwidths satisfying
\begin{equation}\label{eq:bandwidth}
\eta_n\to0,\qquad
\frac{n\eta_n^4}{\log n}\to\infty.
\end{equation}
Using either known means or sample centering consistently, the estimator satisfies
\begin{equation}\label{eq:smoothed-uniform-consistency}
\sup_{\lambda\in K}\|\widehat M_\eta(\lambda)-M_n(\lambda)\|\toP0,
\qquad
\sup_{\lambda\in K}|\widehat Q_{\eta,n}(\lambda)-Q_n(\lambda)|\toP0.
\end{equation}
No separation of the leading eigenvalue is required. At a tie, the conclusions hold for every maximizing pair normalized as in \eqref{eq:normalization}.
\end{theorem}

Uniformity is over $K$ for each fixed $\rho$. This includes independence ($\rho=0$) and the recovery threshold $\rho^4=\gamma_x\gamma_y$. The search may include both informative and uninformative fits.

To see why we let the bandwidth vanish, fix the penalties. Proposition~\ref{prop:smoothing-bias} in Appendix~\ref{app:smoothing-bias} first takes $n\to\infty$ at a sufficiently small fixed $\eta>0$, then lets $\eta\downarrow0$. When the limiting leading root exceeds the noise edge (the upper endpoint of the spectrum without a signal), the limiting squared correlation estimate differs from $Q_\infty$ by $O(\eta^2)$. At the edge, $Q_\infty=0$, yet the leading term of the limiting estimate is positive and proportional to $\eta$, even under independence.

The bound on fluctuations of the smoothed traces increases as $\eta_n$ decreases. At fixed penalties it is of order $1/(\sqrt n\eta_n^2)$. Uniform control over $K$ introduces the logarithmic factor in \eqref{eq:bandwidth}. Any $\eta_n=cn^{-\alpha}$ with $c>0$ and $0<\alpha<1/4$ satisfies these sufficient conditions, which do not identify an optimal bandwidth. We use $\eta_n=.01n^{-1/5}$ in the main experiments. Appendix~\ref{app:bandwidth-diagnostics} reports the preliminary bandwidth comparisons and independent evaluation study.

It is useful to compare Theorems~\ref{thm:general} and~\ref{thm:uniform}. Under the separation condition~\eqref{eq:uniform-gap}, Theorem~\ref{thm:general} allows general Gaussian covariance matrices subject to the stated bounds. Both the unsmoothed and smoothed estimates are uniformly consistent, and any deterministic sequence of positive bandwidths tending to zero suffices for smoothing. Theorem~\ref{thm:uniform} removes the separation condition for the smoothed estimate in the spherical one-pair model, provided the bandwidth satisfies~\eqref{eq:bandwidth}.

\subsection{Proof outline}

In the spherical model, the leading sample root $d_1(\lambda)$ converges to $s(\lambda)$ and the second root $d_2(\lambda)$ to the noise edge $e(\lambda)$, uniformly in probability over $K$ (Appendix~\ref{app:uniform}). On any compact region where $s(\lambda)-e(\lambda)$ is bounded away from zero, the sample gap therefore satisfies \eqref{eq:uniform-gap}, and Theorem~\ref{thm:general} applies.

When $s(\lambda)=e(\lambda)$, Proposition~\ref{prop:performance} shows that the population covariance between the fitted scores tends to zero, even when $\rho>0$, while their variances tend to positive limits $\alpha_x$ and $\alpha_y$. Yet the training covariance $(V_n)_{12}=s_n/2$ tends to $e(\lambda)/2$ by \eqref{eq:training-matrix}. The correction must remove this nonzero covariance while recovering both population variances.

To study the smoothed traces in $G_\eta$, rotate the population directions onto the first coordinate of each view. Removing these two coordinates leaves independent Gaussian noise and changes the traces by $O_P((n\eta_n)^{-1})$ when evaluated at the same full-sample root $s_n$. Appendix~\ref{app:smoothed-edge} uses \citet{fan2022tracy} to bound the number of eigenvalues near the edge and control the traces without assuming separation.

Gaussian concentration and a finite covering of $K$ control the fluctuations of the traces about their expectations uniformly over $K$. To show that the expectations also converge uniformly, we use compactness and identify their limits along every deterministic sequence $\lambda_n\to\lambda$ in $K$.

Appendix~\ref{app:uniform} shows that the correction matrix $A_\eta$ and the training score covariance matrix $V_n$ converge uniformly in probability to continuous deterministic limits $A_*$ and $V_*$. At the edge, substituting these limits into \eqref{eq:smoothed-estimator} gives
\[
 \widehat M_\eta\toP A_*V_*A_*^\top
 =\begin{pmatrix}\alpha_x&0\\0&\alpha_y\end{pmatrix}.
\]
Thus $\widehat M_\eta$ and $M_n$ have the same limit at the edge. By continuity, their limits are uniformly close near the edge. Combining this comparison with the separated case gives uniform covariance consistency. Since both population variances stay uniformly bounded away from zero with probability tending to one, squared correlation consistency follows.

The argument relies on the population covariance between the fitted scores vanishing at the edge. It does not address models with multiple nonzero population canonical correlations in which two leading sample roots approach one another above the noise edge.

\subsection{Asymptotic optimality}

Our goal is to attain the oracle value $Q_\star$ using only the training data, even though the penalties in Theorem~\ref{thm:oracle} depend on the unknown $\rho$. On a finite grid, maximizing the smoothed estimate gives vanishing regret relative to the best fit on that grid (Theorem~\ref{thm:uniform} and Corollary~\ref{cor:tuning}). To control the loss from restricting the search, we take increasingly dense grids in a compact set $K$ containing the limiting oracle penalties in its interior.

\begin{corollary}[Asymptotic optimality of data-dependent tuning]\label{cor:adaptive}
Suppose the assumptions of Theorem~\ref{thm:uniform} hold, including \eqref{eq:bandwidth}, and $0<\rho<1$. Write $r=\rho^2$. Assume that $\lambda^\star=(\gamma_x,\gamma_y)(1-r)/r$, the limit of the oracle penalties $\lambda_n^\star$ in \eqref{eq:oracle-penalty}, lies in the interior of $K$. Let $\widehat\lambda_n$ maximize $\widehat Q_{\eta,n}$ over a deterministic finite grid $\mathcal G_n\subset K$, with penalty ties resolved by a fixed ordering of the grid. Assume that the largest distance from a point in $K$ to the grid, $\sup_{\lambda\in K}\inf_{\mu\in\mathcal G_n}\|\lambda-\mu\|$, tends to zero. Then
\begin{equation}\label{eq:adaptive-limit}
Q_n(\widehat\lambda_n)\toP Q_\star,
\qquad \widehat Q_{\eta,n}(\widehat\lambda_n)\toP Q_\star.
\end{equation}
The selected estimator attains the Bayes and minimax limits in \eqref{eq:bayes-minimax} of Theorem~\ref{thm:oracle}. The same conclusions hold for an approximate maximizer $\widehat\lambda_n\in\mathcal G_n$ if $\widehat Q_{\eta,n}(\widehat\lambda_n)$ is within $o_P(1)$ of the maximum over $\mathcal G_n$ and the rule is rotation equivariant. That is, separate orthogonal rotations of the two views leave the selected penalties unchanged and rotate the fitted directions accordingly, up to a common sign.
\end{corollary}
\begin{proof}
Write $Z_n=Q_n(\widehat\lambda_n)$. By Proposition~\ref{prop:performance}, $Q_n$ converges uniformly in probability on $K$ to $Q_\infty$. Since $Q_\infty$ is uniformly continuous on $K$ and the grids become dense,
\[
 \sup_{\lambda\in K}Q_n(\lambda)
 -\max_{\lambda\in\mathcal G_n}Q_n(\lambda)\toP0.
\]
By Corollary~\ref{cor:tuning}, the grid regret $\max_{\lambda\in\mathcal G_n}Q_n(\lambda)-Z_n$ is at most twice the uniform error in \eqref{eq:smoothed-uniform-consistency} plus the optimization error. Both are $o_P(1)$. Thus the tuning regret over $K$ vanishes without any rate condition relating grid spacing to bandwidth.

Since $\lambda_n^\star$ converges to an interior point of $K$, we have $\lambda_n^\star\in K$ for all large $n$. Thus $Z_n\ge Q_n(\lambda_n^\star)-o_P(1)=Q_\star+o_P(1)$ by Theorem~\ref{thm:oracle}.

For the upper bound, consider separate orthogonal rotations of the two views. At each point of the finite deterministic grid, the leading root is simple almost surely. The fitted directions therefore rotate with the data up to a common sign. The root, $V_n,G_\eta,A_\eta$, and the fixed grid ordering are unchanged, so the selected penalties are unchanged under either centering convention. Thus $Z_n$ has the same distribution for every pair of population directions. Its expectation equals its average under the sphere prior, and the Bayes bound in Theorem~\ref{thm:oracle} gives $\limsup_n\mathbb E Z_n\le Q_\star$.

Write $a_+=\max(a,0)$ for the positive part of $a$. The lower bound above and $0\le Z_n\le r$ imply
$\mathbb E[(Q_\star-Z_n)_+]\to0$. Hence
\[
 \mathbb E|Z_n-Q_\star|
 =\mathbb E Z_n-Q_\star+2\mathbb E[(Q_\star-Z_n)_+]
 \to 0.
\]
This proves convergence in probability and in mean, including when $Q_\star=0$. Uniform consistency gives the second conclusion in \eqref{eq:adaptive-limit}.

By rotation equivariance, the risk $\mathbb E[1-Z_n/r]$ is constant over direction pairs. Convergence in mean gives the limit $1-Q_\star/r$, the limiting Bayes and minimax risk in Theorem~\ref{thm:oracle} and Appendix~\ref{app:oracle}. The argument also applies to an approximately maximizing, rotation-equivariant rule.
\end{proof}

Combining Theorem~\ref{thm:oracle} and Corollary~\ref{cor:adaptive} gives
\[
 \mathcal L_n(\widehat\lambda_n)\toP r-Q_\star.
\]
In \eqref{eq:loss-decomposition}, the additional loss from tuning vanishes. The remaining loss is the same as for oracle ridge CCA and reflects the difficulty of estimating the directions in high dimensions.

The search set still matters. The limiting oracle penalties approach zero as $\rho\to1$ and infinity as $\rho\to0$, so no fixed compact set can contain them for every $\rho\in(0,1)$.

\section{Simulation studies}\label{sec:numerics}

We evaluate how accurately the proposed estimator tracks the squared population correlation of a fitted ridge CCA pair. We also measure tuning regret by comparing the selected fit with the best fit on the same grid for the same dataset.

We begin with a model in which the leading sample root is separated throughout the penalty search. We then consider correlated features within each view, examine the two approximations underlying the covariance correction, and study the effect of smoothing under independence.

The generating covariance lets us evaluate $Q_n$ exactly and verify separation on the first two paths. Given the candidate penalties, estimation and tuning use only the training data. We use the squared training correlation $r_{\mathrm{train}}^2$ as the training criterion throughout. It generally differs from the squared penalized root $s_n^2$ (Table~\ref{tab:targets}). Appendices~\ref{app:bandwidth-diagnostics} and~\ref{app:additional-numerics} give further results on bandwidth choice, estimation after selection, and comparisons with validation and other fitted pairs.

\subsection{Estimation of the population correlation curve}\label{sec:separated-curve}

We use the spherical Gaussian model of Assumption~\ref{ass:spherical} with $(\gamma_x,\gamma_y)=(.2,.6)$ and $\rho=.8$. Theorem~\ref{thm:oracle} suggests scaling the penalties in proportion to the aspect ratios. We therefore vary a common multiplier $t$ along the path
\begin{equation}\label{eq:numerical-path}
\lambda_x=.2t,\qquad \lambda_y=.6t,\qquad .1\le t\le3.
\end{equation}
This lets us plot the squared correlations against a single parameter. The path contains the limiting oracle penalties at $t^\star=(1-\rho^2)/\rho^2=.5625$. Proposition~\ref{prop:separated-path} verifies separation throughout the interval, so Theorem~\ref{thm:general} applies.

We evaluate 17 geometrically spaced values of $t$ from $.1$ to $3$. The oracle multiplier $t^\star$ lies between the grid points $t\approx.548$ and $t\approx.677$. At each $n\in\{160,320,640,1280\}$, we generate and retain 32 independent datasets. We subtract the sample means without standardizing features. We compare the unsmoothed correction with the smoothed correction using $\eta_n=.01n^{-1/5}$.

\begin{figure}[!htb]
\centering
\includegraphics[width=.99\textwidth]{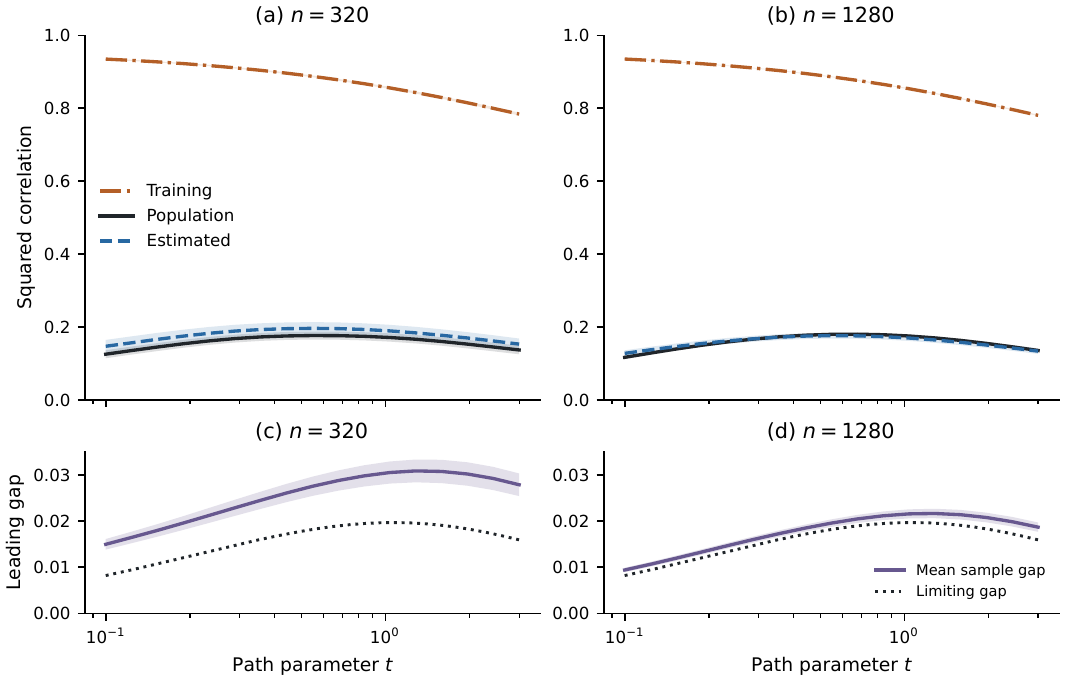}
\caption{Squared correlations along $\lambda=(.2t,.6t)$ in the spherical model with $\rho=.8$. Panels (a) and (b) compare the squared training correlation, the unsmoothed estimate, and $Q_n$ for the same fit. Panels (c) and (d) compare the mean sample gap with its deterministic limit (dotted). Sample curves average 32 independent datasets at each $n$. Shaded bands extend one Monte Carlo standard error on either side of each sample mean.}
\label{fig:separated-path}
\end{figure}

Panels (a) and (b) of Figure~\ref{fig:separated-path} compare the squared correlations for the same fitted directions, averaged over datasets. The squared training correlation remains high and favors small penalties. The unsmoothed estimate follows the average population curve closely and captures its broad interior maximum, particularly at the larger sample size. Panels (c) and (d) compare the mean gap between the two leading sample roots with its deterministic limit. A positive limiting gap still allows small gaps in individual datasets.

\subsection{Estimation after selection and tuning regret}

\begin{figure}[!htb]
\centering
\includegraphics[width=.99\textwidth]{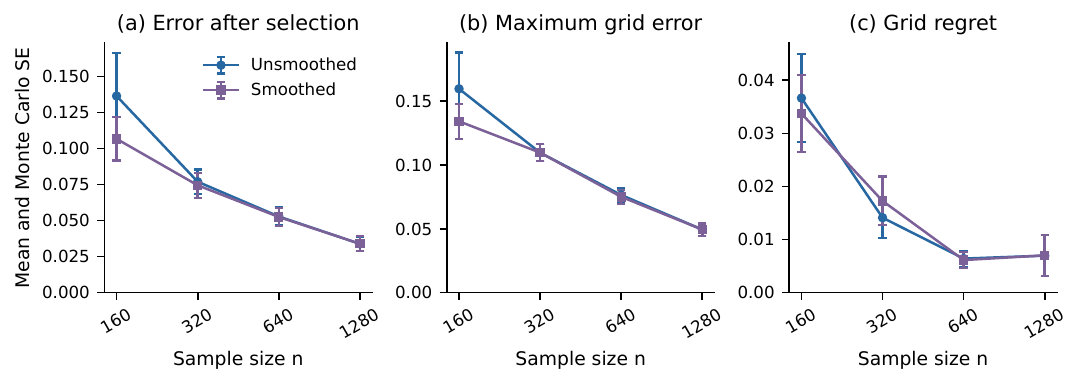}
\caption{Estimation and tuning on the 17-point grid in Figure~\ref{fig:separated-path}. Within each dataset, each rule selects its own maximizer. We compute (a) the absolute estimation error at the selected pair, (b) the maximum absolute error on the grid, and (c) the difference between the largest $Q_n$ on the grid and $Q_n$ at the selected pair. Points average these quantities over 32 independent datasets at each $n$. Error bars show one Monte Carlo standard error. The smoothed rule uses $\eta_n=.01n^{-1/5}$.}
\label{fig:separated-tuning}
\end{figure}

Agreement between average curves can conceal errors within individual datasets. We therefore let each correction select its own maximizer on each dataset. Figure~\ref{fig:separated-tuning} reports the absolute error after selection, the maximum absolute grid error, and the tuning regret relative to the best fit on that dataset's grid (Corollary~\ref{cor:tuning}). The grid stays fixed as $n$ increases.

Maximizing the squared training correlation selects the smallest value of $t$ in all 128 datasets. At $n=1280$, this rule reports a mean squared correlation of $.9352$, yet the selected fits achieve a mean $Q_n$ of only $.1162$. The unsmoothed rule reports $.1803$ and achieves $.1748$. The correction thus improves both estimation and tuning in this example.

As $n$ increases from $160$ to $1280$, the unsmoothed rule's mean absolute error after selection falls from $.1364$ to $.0339$. Even at $n=1280$, the mean signed error is much smaller ($.0055$) because positive and negative errors partially cancel. Mean maximum grid error falls from $.1593$ to $.0493$ and mean regret from $.0367$ to $.0070$. The small rise in regret from $n=640$ to $1280$ is within Monte Carlo uncertainty (Figure~\ref{fig:separated-tuning}(c)).

At $n=1280$, the unsmoothed rule selects the maximizer of $Q_n$ on the grid in only 7 of the 32 datasets. Its mean regret is nevertheless just $.0070$. The broad maximum in Figure~\ref{fig:separated-path}(b) suggests why several nearby penalty pairs can yield similar population correlations. Figure~\ref{fig:separated-tuning} also shows that smoothing has little effect at the larger sample sizes in this separated example.

\subsection{Correlated features within each view}\label{sec:nonspherical-numerics}

Theorem~\ref{thm:general} also allows correlated features within each view. To examine this case, we use the Gaussian model in Appendix~\ref{app:nonspherical-path}, with aspect ratios $(.1,.3)$, population canonical correlation $.9$, and marginal covariance blocks
$\Bigl(\begin{smallmatrix}2.5&1.5\\1.5&2.5\end{smallmatrix}\Bigr)$.
Proposition~\ref{prop:nonspherical-path} verifies separation along $\lambda=(.1t,.3t)$, $.02\le t\le1$. We use 32 independent datasets at each $n\in\{200,400,800,1600\}$ and 15 geometrically spaced path points. The data are sample centered without feature standardization. We compare the unsmoothed criterion with the squared training correlation and retain all datasets.

\begin{figure}[!htb]
\centering
\includegraphics[width=.99\textwidth]{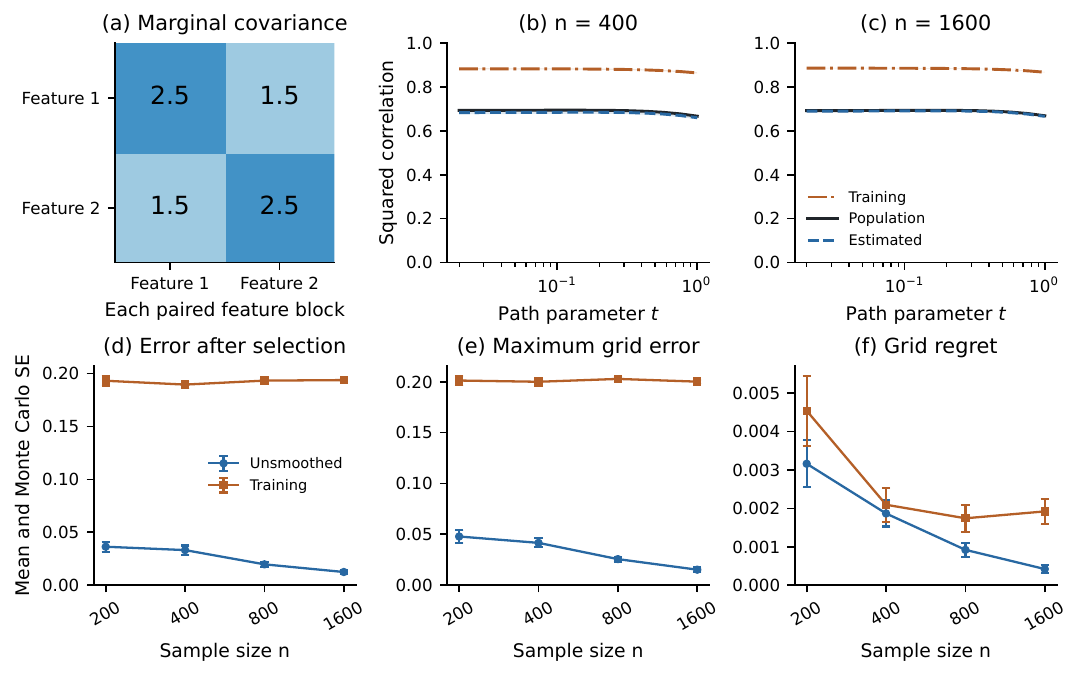}
\caption{Estimation with correlated features within each view. Panel (a) shows the covariance of each feature pair, whose correlation is $.6$. Panels (b)--(c) compare the squared training correlation, $Q_n$, and the unsmoothed estimate along the path. Panels (d)--(f) show absolute error after selection, maximum absolute grid error, and grid regret. Each rule maximizes its own criterion over the same 15 candidates. Curves and points are means over 32 independent datasets at each $n$. Bands and error bars show one Monte Carlo standard error.}
\label{fig:nonspherical-assessment}
\end{figure}

Panels (b) and (c) of Figure~\ref{fig:nonspherical-assessment} show that estimation improves with sample size, while the squared training correlation still overstates performance. In panel (d), mean absolute error after selection falls from $.0363$ (Monte Carlo standard error $.0048$) at $n=200$ to $.0124$ ($.0022$) at $n=1600$. Mean maximum grid error falls from $.0478$ to $.0152$ in panel (e). The corresponding mean maximum error in operator norm for the estimated score covariance falls from $.1011$ to $.0263$, supporting the covariance conclusion of Theorem~\ref{thm:general}.

The mean population curve is flatter than in Section~\ref{sec:separated-curve}. At $n=1600$, maximizing the squared training correlation gives a mean $Q_n$ of $.6928$ and reports $.8866$. The unsmoothed rule achieves $.6943$ and reports $.6919$. Its mean grid regret is $.00042$ with Monte Carlo standard error $.00011$. At the largest sample size in each experiment, the gain in mean $Q_n$ from using the correction is $.0586$ in the spherical example and only $.0015$ here. When the curve is nearly flat, the main benefit is more accurate estimation after selection.

\subsection{Evaluation of the covariance approximation}\label{sec:mechanism}

To measure how each approximation in Section~\ref{sec:covariance-correction} changes the estimated squared correlation, we compute the deleted fits and introduce the approximations one at a time.

\begin{figure}[!htb]
\centering
\includegraphics[width=.99\textwidth]{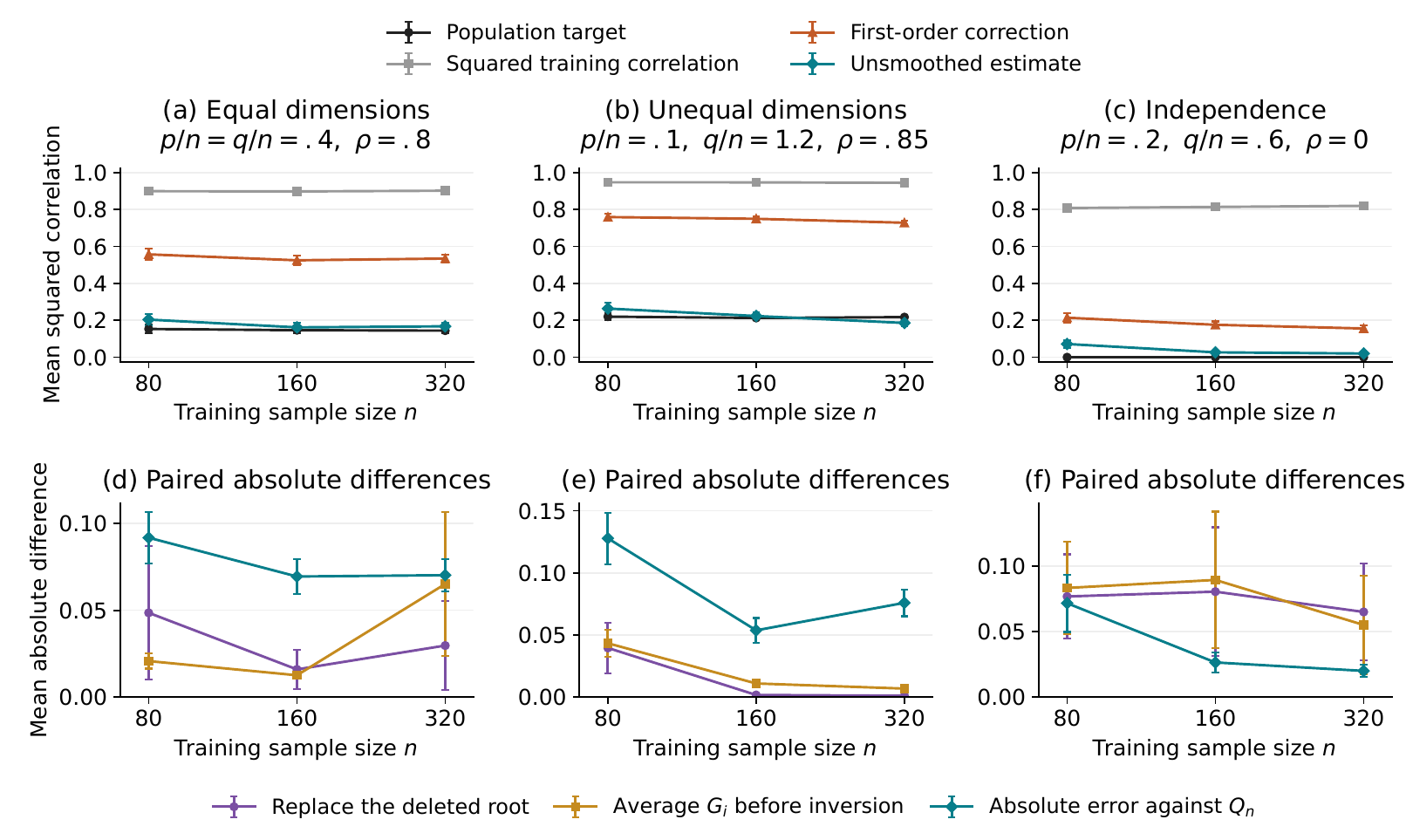}
\caption{Covariance correction at fixed penalties. Panels (a)--(c) compare the estimates with $Q_n$. Panels (d)--(f) show the absolute changes at each step of \eqref{eq:mechanism-stages} and the absolute error of the unsmoothed estimate, on different vertical scales. Points average 24 independent datasets. Error bars show one Monte Carlo standard error.}
\label{fig:mechanism}
\end{figure}

We use the oracle penalties \eqref{eq:oracle-penalty} in the two informative settings of Figure~\ref{fig:mechanism}(a)--(b) and $(.2,.6)$ under independence in panel (c). For each spherical Gaussian model and $n\in\{80,160,320\}$, we subtract the sample means and retain all 24 independent datasets.

After deleting observation $i$, we recompute the means, leading root $t_i$, and direction $k_i$. We use the full fit to set $w_1^\top B_\lambda k_i=1$ as in Section~\ref{sec:loo-identity}. Ordinary leave-one-out evaluation uses only the retained data for normalization.

First, we replace $t_i$ by the full sample root $s_n$. The correction for observation $i$ becomes $(I_2+H_i)^{-1}$, where $H_i=G_i(s_n)E_{s_n}$ and $G_i(s_n)=U_i^\top R_0U_i$ with $U_i$ scaled for sample centering as in Appendix~\ref{sec:mechanism-details}. Second, we replace the $G_i(s_n)$ by their average $G_0$ before inversion. At each stage we compute the squared correlation from the average of the score outer products.

At $n=320$, Table~\ref{tab:mechanism} shows how the estimated squared correlation changes when we replace $(I_2+H_i)^{-1}$ by its first-order approximation $I_2-H_i$. With equal dimensions, the first-order approximation $I_2-H_i$ gives a mean estimate of $.5344$. Keeping the same $H_i$ and using $(I_2+H_i)^{-1}$ gives $.2257$. Averaging the $G_i(s_n)$ before inversion gives the unsmoothed estimate, with mean $.1675$, compared with a mean $Q_n$ of $.1440$.

Agreement with the deletion calculation need not imply accuracy. In Figure~\ref{fig:mechanism}(e) at $n=320$, the mean absolute changes are $.0011$ for root replacement and $.0069$ for averaging, yet the mean absolute error is $.0760$. Under independence, panel (f) shows that both changes exceed the final error on average. Small gaps can lead to large changes (Appendix~\ref{sec:mechanism-details}).

\subsection{Estimation under independence}

We finally examine smoothing when the leading gap vanishes, as allowed by Theorem~\ref{thm:uniform}. Under independence, $Q_n=0$ for every fitted pair. Tuning regret is therefore zero for any rule, and the reported squared correlation is itself the absolute estimation error.

In the preliminary Gaussian study (Appendix~\ref{sec:calibration-diagnostic}), the aspect ratios are $(.2,.6)$. At each of $n=320$ and $1280$, the 32 datasets form 16 independent pairs for a comparison with selection on a separate dataset. Here each rule selects and evaluates penalties on the same dataset using a $7\times7$ grid of geometrically spaced penalties from $.03$ to $3$ in each view.

\begin{figure}[!htb]
\centering
\includegraphics[width=.99\textwidth]{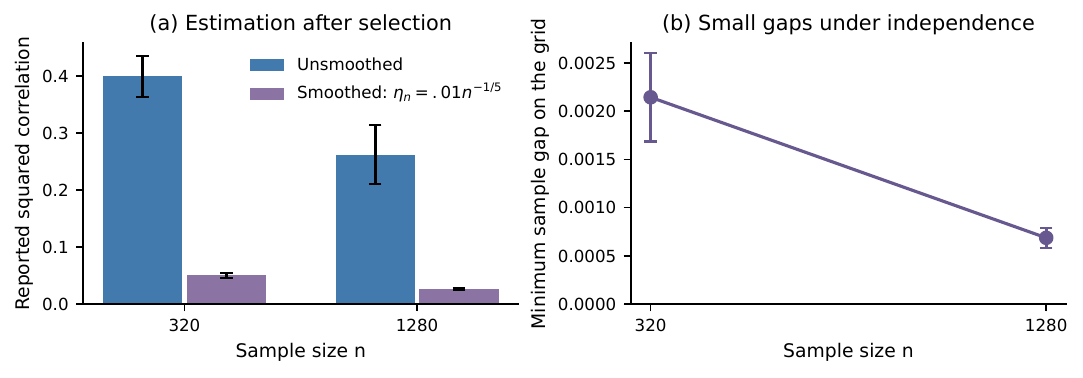}
\caption{Preliminary experiment under independence. Panel (a) shows the mean squared correlation reported after selection on the 49-point grid. The target is zero. Panel (b) shows the mean minimum gap over the grid. The smoothed rule uses $\eta_n=.01n^{-1/5}$. Error bars show one Monte Carlo standard error computed across the 16 independent pair averages at each $n$.}
\label{fig:null-extension}
\end{figure}

The smallest gap on the grid decreases on average as $n$ increases (Figure~\ref{fig:null-extension}(b)). At $n=1280$, the unsmoothed rule selects the point with the smallest gap in 23 of the 32 datasets. The smoothed rule selects it in none, consistent with the bound on the weights in \eqref{eq:smooth-resolvent}.

At $n=1280$, smoothing with $\eta_n=.01n^{-1/5}$ reduces the mean reported squared correlation from $.2621$ to $.0266$ (Figure~\ref{fig:null-extension}(a)). We fixed this bandwidth before the independent evaluation in Appendix~\ref{sec:confirmation}. At the same sample size, the mean estimate over 64 new datasets under independence is $.0302$. At the recovery threshold $\rho^4=\gamma_x\gamma_y$, the mean estimate is $.0334$ and the mean $Q_n$ is $.0018$. Positive bias remains in both settings.

\section{Application to handwritten digit data}\label{sec:real-data}

In the simulations, the generating covariance lets us evaluate the squared population correlation of each fitted pair exactly. We now consider an application in which this quantity is unknown. We use two representations of each handwritten digit image in the Multiple Features dataset \citep{duin1998multiple}. The first consists of 76 Fourier coefficients describing the shape of the digit. The second consists of 216 profile correlations computed from the same image.

Using only the training images, we fit a linear combination of the features in each view and estimate the squared correlation of the two fitted scores on new images. At our smallest training size, the 216 features in the second view outnumber the 160 images. The sample covariance matrix of this view is singular, and adding a positive ridge penalty makes it invertible.

\subsection{Data and evaluation procedure}

After removing six duplicate records, we set aside 1,000 of the 1,994 images, 100 per digit, for evaluation. From the remaining 994 we draw 30 training subsets at each $n\in\{160,320,640\}$, balanced by digit. The subsets are nested across sizes within each repetition and overlap across repetitions. All fits share the same held-out sample, so variation across subsets reflects the choice of training images. Without writer identifiers, we cannot assess generalization to new writers.

We standardize both samples using the training subset's means and standard deviations. Our theory does not cover this standardization (Section~\ref{sec:estimation-procedure}). Digit labels balance the samples and cross-validation folds but do not enter the ridge CCA fit.

The two leading sample roots may be close, so our primary rule maximizes the smoothed estimate with $\eta_n=.01n^{-1/5}$ as in Section~\ref{sec:numerics}. We compare it with the unsmoothed rule, five-fold cross-validation, and maximization of the squared training correlation. All four rules use a $7\times7$ grid with penalties geometrically spaced from $.03$ to $3$ in each view. We also prespecified the pair $(.2,.2)$ from Appendix~\ref{sec:calibration-diagnostic} as a benchmark. This pair is not on the grid.

In each cross-validation split, we estimate feature means and scales and fit ridge CCA on the training portion. We maximize the average squared score correlation across the five validation folds, then refit on the full training subset at the selected penalties.

Let $r_{\mathrm{ext}}$ be the Pearson correlation of the fitted scores on the held-out images. Its square is a noisy reference for $Q_n$ in an equal mixture of the ten digits. We pool scores across digits, so class differences can contribute to the correlation. We use the held-out sample only for evaluation. Appendix~\ref{sec:mfeat-details} quantifies uncertainty in the reference.

To evaluate estimation, we compare $\widehat Q_{\eta,n}$ and the squared training correlation with $r_{\mathrm{ext}}^2$ for the same fit. To evaluate tuning, we compare $r_{\mathrm{ext}}^2$ across fits selected by different rules. Table~\ref{tab:mfeat} in Appendix~\ref{app:section9} reports the smoothed estimate for every method, including the fixed penalty pair.

\subsection{Results}

\begin{figure}[!htb]
\centering
\includegraphics[width=.99\textwidth]{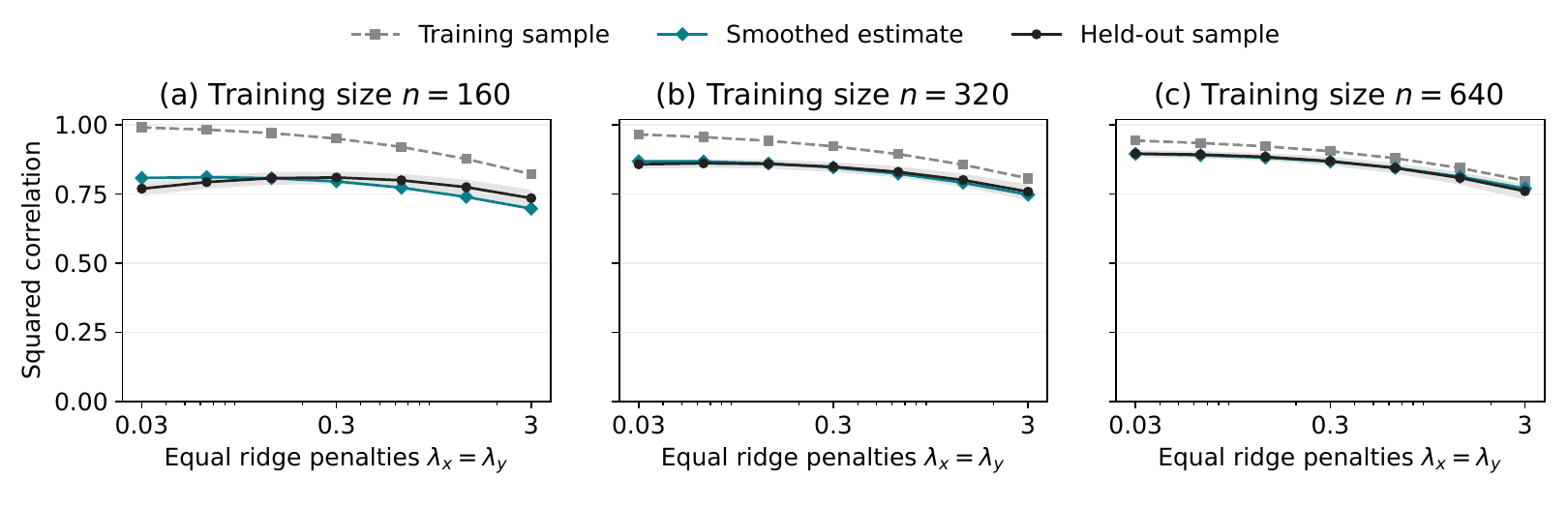}
\caption{Squared correlations for handwritten digits at (a) $n=160$, (b) $n=320$, and (c) $n=640$. Each panel uses the first prespecified subset and the same fit for all three curves at each penalty pair. Shading gives pointwise 95\% bootstrap intervals for the held-out squared correlation conditional on the fitted directions. We resample the 1,000 held-out images within digit classes, keeping both views together, and transform the intervals for the signed correlation to the squared scale.}
\label{fig:mfeat-paths}
\end{figure}

Figure~\ref{fig:mfeat-paths} shows the seven pairs with $\lambda_x=\lambda_y$ on the first prespecified subset at each size. The squared training correlation exceeds the held-out value, especially at $n=160$ in panel (a). The smoothed estimate follows the held-out curve more closely.

For fits selected by the smoothed rule, the mean absolute discrepancy from $r_{\mathrm{ext}}^2$ at $n=160$ is $.1695$ for the squared training correlation and $.0358$ for the smoothed estimate. The corresponding discrepancies are $.0976$ and $.0150$ at $n=320$, and $.0502$ and $.0067$ at $n=640$. The smoothed estimate is closer to the noisy held-out reference in all 30 subsets at each size (Figure~\ref{fig:mfeat-summary}(a) in Appendix~\ref{app:section9}).

At $n=160,320,640$, the mean held-out squared correlations are $.7983$, $.8634$, and $.8953$ for fits selected by the smoothed rule and $.8012$, $.8602$, and $.8950$ for five-fold cross-validation. At $n=320$, the rules choose the same penalties in only one of the 30 subsets, yet their means differ by just $.0032$ (Figure~\ref{fig:mfeat-summary}(b)--(c)).

At $n=160$ and $320$, the unsmoothed rule gives means of $.8007$ and $.8634$, compared with $.7869$ and $.8630$ for selection by $r_{\mathrm{train}}^2$. The fixed pair $(.2,.2)$ gives $.8088$, $.8572$, and $.8798$ across the three sizes and has the largest mean at $n=160$ (Table~\ref{tab:mfeat}).

At $n=640$, both corrected criteria and $r_{\mathrm{train}}^2$ select $(.03,.03)$ in every subset. For these fits, the mean squared training correlation is $.9455$, the mean smoothed estimate is $.8993$, and the mean held-out squared correlation is $.8953$. The correction improves estimation even when the fit stays the same.

The smoothed rule and five-fold cross-validation yield similar mean held-out squared correlations on this grid. Since $(.03,.03)$ is the lower corner of the grid, we cannot tell whether smaller penalties would improve performance.

\section{Discussion}\label{sec:discussion}

The tuning regret in \eqref{eq:loss-decomposition} can vanish even when the loss from learning the directions is substantial. In the spherical Gaussian model with one canonical pair and $0<\rho<1$, oracle ridge CCA attains the asymptotic Bayes and minimax bounds on expected squared population correlation among all estimators of the directions (Theorem~\ref{thm:oracle}). Yet its limiting squared correlation falls strictly below $\rho^2$. In Figure~\ref{fig:correlation-objective}(a), the limit is about $.19$ even though $\rho^2=.64$.

The oracle penalties in \eqref{eq:oracle-penalty} depend on $\rho$. To tune without estimating $\rho$, we correct both score variances and their covariance using one fit to the full sample per penalty pair. Under the Gaussian and separation assumptions of Theorem~\ref{thm:general}, uniform consistency ensures accurate estimation of $Q_n$ after selection. Maximizing the estimate gives vanishing regret relative to the best fit in the search set (Corollary~\ref{cor:tuning}). In the spherical model, the bandwidth conditions of Theorem~\ref{thm:uniform} ensure consistency of the smoothed estimate even as the sample gap vanishes. Smoothing leaves the directions unchanged at fixed penalties. Under Corollary~\ref{cor:adaptive}, the smoothed rule attains the oracle limit on increasingly dense grids in a compact set containing the limiting oracle penalties in its interior. The selected penalties need not converge.

When $Q_n$ is nearly flat across penalties, as in Section~\ref{sec:nonspherical-numerics}, the main gain is better estimation after selection. On the digit data, the smoothed rule and five-fold cross-validation often chose different penalties with similar mean held-out squared correlations. At $n=640$, maximizing either the smoothed estimate or $r_{\mathrm{train}}^2$ gave the same fits, yet the smoothed estimates were closer to the held-out values.

Smoothing reduced overestimation under independence (Figure~\ref{fig:null-extension}(a)). With fixed penalties and bandwidth $\eta$, first let $n\to\infty$ (Proposition~\ref{prop:smoothing-bias}). As $\eta\downarrow0$, the limiting error in squared correlation is positive and proportional to $\eta$ at the noise edge and $O(\eta^2)$ when the limiting root lies strictly above it. Smaller bandwidths increase the fluctuation bound for the estimated traces. Choosing among finitely many prespecified bandwidth sequences satisfying Theorem~\ref{thm:uniform} preserves consistency (Appendix~\ref{app:smoothing-bias}). It remains to determine whether the observed eigenvalue gaps can guide bandwidth selection in finite samples.

Our proof without separation relies on $Q_n$ tending to zero at the noise edge. With several nonzero population canonical correlations, can we estimate $Q_n$ consistently when the two leading sample roots approach each other above the edge and $Q_n$ stays bounded away from zero? Other extensions concern non-Gaussian data and sample standardization as in Section~\ref{sec:real-data}. Another open problem is to construct confidence intervals for $Q_n$ after tuning on the same data. Even precise estimates of $Q_n$ reveal little about how individual coefficients vary across samples.

\section*{Formal verification}
We have formalized all seventeen numbered results in the Lean~4 proof assistant.
Theorem~\ref{thm:general}, Corollary~\ref{cor:tuning}, and
Lemmas~\ref{lem:oracle-conditional}, \ref{lem:analytic-edge}, and~\ref{lem:smoothed-edge-tail}
are verified under their stated assumptions. For the other twelve, we
explicitly assume, as needed, strong convergence for the Gaussian orthogonal ensemble
\citep[Theorem~4.3]{fan2021principal}, the upper edge for ordinary CCA
under independence \citep[Theorem~1.5]{bao2019canonical}, and the regular
left-edge estimate and averaged local law of \citet[Theorems~2.7, 2.9(b), and~3.5]{fan2022tracy}.
A companion Lean package verifies the limits of the empirical spectral
distribution and the largest eigenvalue of the marginal Gaussian Gram matrices.
The Lean~4 proofs, a theorem index, and instructions for checking the proofs are available at \href{https://pratikpatil.io/lean/ridge-cca/}{pratikpatil.io/lean/ridge-cca/}.

\section*{Acknowledgments}
We thank Ryan Tibshirani and Alessandro Rinaldo for discussions about ``ridgeless'' canonical correlation analysis in overparameterized settings.
We also thank OpenAI for providing complimentary access to GPT models, which assisted with numerical experiments, exact computational checks, literature searches, proof development and simplification, formal verification in Lean, and revising and proofreading.
We take full responsibility for the paper contents.

\section*{Data and code availability}
The numerical code and data are available at \url{https://github.com/ispnp/ridge-cca}.
The handwritten digit data come from the UCI Machine Learning Repository
\citep{duin1998multiple} and are available at \url{https://doi.org/10.24432/C5HC70}.

\let\RidgeBibItem\bibitem
\renewcommand{\bibitem}[2][]{\RidgeBibItem[#1]{#2}\ifstrequal{#2}{duin1998multiple}{{[dataset]}\space\ignorespaces}{}}

\clearpage
\begin{center}
\fbox{\Large\bfseries Supplement}
\end{center}

\begingroup
\setlength{\parindent}{0pt}
\setlength{\parskip}{.5\baselineskip}
This supplement accompanies ``\PaperTitle.''
It contains proofs, additional theoretical results, and further details
of the simulations and data analysis.

The supplement follows the order of the main paper.
Appendix~\ref{app:section4} proves the oracle optimality result in
Section~\ref{sec:oracle} and derives the limiting performance of ridge CCA
at arbitrary penalties. Appendix~\ref{app:section6} proves the consistency
result in Section~\ref{sec:tuning} and gives examples that satisfy the
separation condition. Appendix~\ref{app:section7} proves the results of
Section~\ref{sec:stabilization}, examines the choice of bandwidth, and
applies the theory to a spectral estimator. Appendix~\ref{app:section8}
reports additional simulations for Section~\ref{sec:numerics}, and
Appendix~\ref{app:section9} gives details of the handwritten digit analysis
in Section~\ref{sec:real-data}.
A detailed outline is provided below.

\makeatletter
\@starttoc{toc}
\makeatother
\endgroup

\addtocontents{toc}{\protect\setcounter{tocdepth}{2}}
\appendix
\numberwithin{equation}{section}
\numberwithin{figure}{section}
\numberwithin{table}{section}

\section{Proofs and additional results for Section~\ref{sec:oracle}}\label{app:section4}

Appendix~\ref{app:oracle} proves Theorem~\ref{thm:oracle}. Appendix~\ref{app:performance} proves the uniform limit in Section~\ref{sec:performance}. Both assume a Gaussian model with identity marginal covariances and one canonical pair.

\subsection{Proof of Theorem~\ref{thm:oracle}}
\label{app:oracle-proof}
\label{app:oracle}

Throughout this section, the observations have known zero mean and covariance
\[
 \Sigma_{u_\star,v_\star}
 =\begin{pmatrix}I_p&\rho u_\star v_\star^\top\\
 \rho v_\star u_\star^\top&I_q\end{pmatrix},
 \qquad \|u_\star\|=\|v_\star\|=1,\qquad 0<\rho<1.
\]
Put $r=\rho^2$, $\gamma_{x,n}=p/n\to\gamma_x\in(0,\infty)$, and
$\gamma_{y,n}=q/n\to\gamma_y\in(0,\infty)$.
Since $r^2=\rho^4$, we call $r^2<\gamma_x\gamma_y$ subcritical and $r^2>\gamma_x\gamma_y$
supercritical, referring to the recovery threshold in \eqref{eq:threshold}.
All sample second moments
have divisor $n$. For Euclidean unit coefficient directions $(a,b)$, write
\[
 U(a,b;u_\star,v_\star)
 =(a^\top u_\star)^2(b^\top v_\star)^2.
\]
The corresponding squared correlation of scores on a new observation is $rU$. The oracle
penalties are
\begin{equation}
 \lambda_{x,n}^\star=\gamma_{x,n}\frac{1-r}{r},\qquad
 \lambda_{y,n}^\star=\gamma_{y,n}\frac{1-r}{r}.
 \label{eq:oracle-penalties-app}
\end{equation}
The proof compares ridge with all competing directions through their
posterior products of squared alignments. Integration by parts on
the sphere reduces this comparison to the spectrum of a matrix $K_n$
defined below. Lemma~\ref{lem:oracle-conditional} makes the comparison
uniform over the competing directions. To analyze this spectrum, we
remove the two signal columns, study the remaining independent noise,
and restore the columns by a two-dimensional Schur complement. The
resulting spectral bounds identify an isolated mode with the leading
ridge pair. Weighted posterior identities then determine its overlaps
and their concentration. Finally, a comparison of Gaussian experiments
treats equality at the recovery threshold, where the spectral gap
argument does not apply.

\subsubsection{Exact posterior identities}

Give $u_\star$ and $v_\star$ independent uniform sphere priors. In posterior
expectations, denote a possible parameter value by $(u,v)$. As in the
main paper, we identify this pair with the column vector $w=(u,v)$
obtained by stacking $u$ above $v$. The determinant of the covariance is $1-r$,
independent of $(u,v)$. Direct inversion on the span of $(u,0)$ and $(0,v)$
therefore shows that the posterior density is proportional to
$\exp(nw^\top\mathcal B_nw/2)$, where
\[
 \mathcal B_n=\frac1{1-r}
 \begin{pmatrix}-rS_{xx}&\rho S_{xy}\\
 \rho S_{yx}&-rS_{yy}\end{pmatrix}.
\]
Define
\[
 K_n=\operatorname{diag}(\gamma_{x,n}I_p,\gamma_{y,n}I_q)-\mathcal B_n,
 \qquad \mathcal C=\mathbb E[ww^\top\mid X,Y],
\]
and the radial derivatives
\[
 h_x=u^\top(\mathcal B_{n,xx}u+\mathcal B_{n,xy}v)
 =\frac{\rho u^\top S_{xy}v-r u^\top S_{xx}u}{1-r},
 \qquad
 h_y=\frac{\rho v^\top S_{yx}u-r v^\top S_{yy}v}{1-r}.
\]
In the next two displays, all expectations are conditional on $X,Y$.
Write $\mathcal C_{uv}=\mathbb E[uv^\top\mid X,Y]$ and
$\mathcal C_{vu}=\mathcal C_{uv}^\top$ for the cross blocks of $\mathcal C$.

The sphere constraint is what produces the dimension terms in the
oracle penalty. For a differentiable $f$ on the product of spheres,
apply the divergence theorem on the first sphere, with the posterior
density as weight. The tangent projection is $I-uu^\top$, and the
surface divergence of the projected coordinate field $(I-uu^\top)e_i$,
where $e_i$ is the $i$th coordinate vector,
is $-(p-1)u_i$. Integration by parts therefore gives
\[
 (p-1)\mathbb E[u_if]
 =\mathbb E\bigl[((I-uu^\top)\nabla_uf)_i
 +nf\{(\mathcal B_{n,xx}u+\mathcal B_{n,xy}v)_i-u_ih_x\}\bigr].
\]
Apply this identity with $f=u_j$ and $f=v_j$, and repeat on the second
sphere. One obtains the exact finite-sample identity
\begin{equation}
 K_n\mathcal C=\frac1n
 \begin{pmatrix}I_p&\mathcal C_{uv}\\
 \mathcal C_{vu}&I_q\end{pmatrix}
 -\mathbb E[D_hww^\top],
 \qquad D_h=\operatorname{diag}(h_xI_p,h_yI_q).
 \label{eq:oracle-posterior-identity}
\end{equation}
The diagonal coefficients in $K_n$ are $p/n,q/n$, rather than
$(p-1)/n,(q-1)/n$: differentiating the coordinate supplies the extra unit.

To control the remainder under the joint law of the true parameter and data, write
$\xi_i=u_\star^\top x_i$ and
$v_\star^\top y_i=\rho\xi_i+\sqrt{1-r}\,z_i$, with independent standard
Gaussian $\xi_i,z_i$. Then
\[
 h_x=\frac{\rho}{n\sqrt{1-r}}\sum_i\xi_iz_i,\qquad
 \mathbb E[h_x^2]=\frac{r}{n(1-r)},
\]
and the same second moment holds for $h_y$. Sampling from the posterior
and then averaging over the data reproduces the joint law of the
parameter and data: first draw the true directions from their sphere
priors, then draw the Gaussian observations.
Consequently, with
$\zeta_n=\mathbb E[\sqrt{h_x^2+h_y^2}\mid X,Y]$,
\begin{equation}
 \begin{aligned}
 \delta_n\coloneqq \|K_n\mathcal C\|
 &\le\frac2n+\sqrt{2\mathbb E[h_x^2+h_y^2\mid X,Y]},\\
 \mathbb E\zeta_n&\le\sqrt{\frac{2r}{n(1-r)}},\qquad
 \mathbb E\delta_n\le\frac2n+2\sqrt{\frac{r}{n(1-r)}}.
 \end{aligned}
 \label{eq:oracle-posterior-residual}
\end{equation}
Here $\|\mathcal C_{uv}\|\le1$ and $\|w\|=\sqrt2$ were used.

\begin{lemma}[Conditional statistical consequence of a spectral gap]
\label{lem:oracle-conditional}
Assume $K_n$ has a unit eigenvector $z_{0,n}$ with both blocks nonzero.
Suppose every eigenvalue of $K_n$ restricted to $z_{0,n}^\perp$ has absolute
value at least $c>0$. Let $a_0,b_0$ be the two blocks of $z_{0,n}$,
each rescaled to unit Euclidean norm. Define
$F_{X,Y}(a,b)=\mathbb E[U(a,b;u,v)\mid X,Y]$. Then
\[
 0\le\sup_{\|a\|=\|b\|=1}F_{X,Y}(a,b)-F_{X,Y}(a_0,b_0)
 \le4\sqrt{\delta_n/c}.
\]
If instead every eigenvalue of $K_n$ has absolute value at least $c$,
then $\sup_{\|a\|=\|b\|=1}F_{X,Y}(a,b)\le\delta_n/c$.
\end{lemma}

\begin{proof}
Let $P=z_{0,n}z_{0,n}^\top$ and $P^\perp=I-P$. Inverting $K_n$ on the range of $P^\perp$ gives
$\|P^\perp\mathcal CP^\perp\|\le\delta_n/c$.
Write $a=\alpha a_0+a_\perp$ and $b=\beta b_0+b_\perp$.
The vectors $(a_\perp,0)$ and $(0,b_\perp)$ belong to this range, so their
posterior squared projections are at most $\delta_n/c$.
All scalar projections have absolute value at most one. The inequality
$|x^2-y^2|\le2|x-y|$ and Cauchy--Schwarz imply
\[
 |F_{X,Y}(a,b)-\alpha^2\beta^2F_{X,Y}(a_0,b_0)|
 \le2\mathbb E[|a_\perp^\top u|+|b_\perp^\top v|\mid X,Y]
 \le4\sqrt{\delta_n/c}.
\]
Use $\alpha^2\beta^2\le1$. If every eigenvalue of $K_n$ has absolute value at least $c$,
$\|\mathcal C\|\le\delta_n/c$ and
$F_{X,Y}(a,b)\le\mathbb E[(a^\top u)^2\mid X,Y]$.
These inequalities hold uniformly over direction pairs and also cover
randomized choices by averaging.
\end{proof}

\subsubsection{The bulk operator and strong convergence}

Rotate the true directions to the first coordinates and remove those two
columns. The remaining $X_0\in\mathbb R^{n\times(p-1)}$ and
$Y_0\in\mathbb R^{n\times(q-1)}$ are independent standard Gaussian.
The principal bulk block of $K_n$ is
\begin{equation}
 K_{0,n}=D_n+H_n^\top T_nH_n,\qquad
 D_n=\operatorname{diag}(\gamma_{x,n}I_{p-1},\gamma_{y,n}I_{q-1}),
 \quad H_n=n^{-1/2}\operatorname{diag}(X_0,Y_0),
 \label{eq:oracle-bulk}
\end{equation}
where
\[
 T_n=\frac1{1-r}\begin{pmatrix}rI_n&-\rho I_n\\
 -\rho I_n&rI_n\end{pmatrix},\qquad
 T_n^{-1}=\begin{pmatrix}-I_n&-I_n/\rho\\-I_n/\rho&-I_n\end{pmatrix}.
\]
We need more than convergence of the empirical eigenvalue distribution:
an isolated noise eigenvalue could invalidate the posterior comparison.
Strong convergence controls normalized traces and operator norms of
matrix polynomials simultaneously, and hence also confines the spectrum.
The following construction verifies the assumptions for real
Gaussian matrices in \citet[Theorem 4.3]{fan2021principal}.

Let $N=2n+(p-1)+(q-1)$ and split $\mathbb R^N$ into four blocks of
sizes $n,n,p-1,q-1$, with projections $P_1,P_2,P_3,P_4$.
Let $J$ map the second sample block isometrically to the first, so that
$JJ^\top=P_1$, $J^\top J=P_2$. If $W_N$ is a normalized Gaussian
orthogonal ensemble (GOE) matrix, with off-diagonal variance $1/N$
and diagonal variance $2/N$, its disjoint
corners $P_1W_NP_3$ and $P_2W_NP_4$ are independent rectangular Gaussian
arrays. Hence
\[
 \widetilde H_N=\sqrt{N/n}(P_1W_NP_3+P_2W_NP_4)
\]
has the law of the zero-padded $H_n$. Define
\[
 \widetilde T_N=\frac{r}{1-r}(P_1+P_2)
 -\frac{\rho}{1-r}(J+J^\top),\qquad
 \widetilde D_N=\gamma_{x,n}P_3+\gamma_{y,n}P_4.
\]
The self-adjoint polynomial
\[
 \widetilde D_N+\widetilde H_N^\top\widetilde T_N\widetilde H_N
 +P_1+P_2
\]
has spectrum $\operatorname{spec}(K_{0,n})\cup\{1\}$, where
$\operatorname{spec}$ denotes the spectrum.
The deterministic projections and $J$ generate
$M_2(\mathbb C)\oplus\mathbb C\oplus\mathbb C$. On this algebra the norm
of $(R,c_x,c_y)$ is $\max(\|R\|,|c_x|,|c_y|)$ and its normalized trace is
\[
 \frac nN\tr R+\frac{p-1}{N}c_x+\frac{q-1}{N}c_y.
\]
These weights converge to strictly positive limits. The deterministic tuple
therefore converges strongly with a faithful limiting trace, meaning
that a positive element has trace zero only when it is zero.
Theorem 4.3 of \citet{fan2021principal} applies to the polynomial above.
Its hypotheses concern normalized GOE matrices and joint convergence in
trace and norm of every self-adjoint polynomial in the deterministic
tuple. The displayed finite-dimensional algebra verifies the latter
condition directly; the non-self-adjoint $J$ is allowed as a member of a
polynomial involving matrices and their adjoints, or may be replaced by its real and imaginary
Hermitian parts. The limiting algebra can be embedded in its reduced free
product with a semicircular algebra, which retains a faithful trace.
Converging scalar coefficients can be included in the deterministic tuple.

For a self-adjoint matrix or operator $A$, the inverse $(A-zI)^{-1}$,
defined for $z$ outside its spectrum, is called its resolvent.
Its normalized trace is the Stieltjes transform of the corresponding
spectral distribution.

It follows that the bulk and its block projections converge jointly in
normalized traces and operator norms to their free-semicircular
counterparts. In particular there are eventually no bulk eigenvalues
outside a fixed neighborhood of the limiting spectrum. Exterior block
resolvent traces, and traces of fixed products with $H_n,T_n$, converge
by polynomial approximation on a common compact spectral set. In detail,
the coefficient projection belongs to the deterministic algebra, so joint
polynomial convergence also applies in that compression. At a fixed
exterior point $z$, choose a continuous function equal to
$t\mapsto(t-z)^{-1}$ on a neighborhood of the limiting spectrum and approximate it
uniformly by polynomials. Spectral confinement then gives the inverse and
weighted trace limits. We next prove positivity of the limiting spectrum.

\subsubsection{Dyson equations and selection of the resolvent branch}

The bulk traces satisfy a finite system of matrix equations. We obtain
them by linearization: replace the quadratic form in $H$ by a larger
matrix that is linear in $H$, while preserving its inverse through a
Schur complement. Let $k_0$ be the limiting bulk operator on the
coefficient coordinates. Its self-adjoint linearization is
\[
 \mathcal L(z)=\begin{pmatrix}D-zI&H^*\\H&-T^{-1}\end{pmatrix},
 \qquad D=\operatorname{diag}(\gamma_xI,\gamma_yI).
\]
The Schur complement on the coefficient coordinates is $k_0-zI$.
On the finite-dimensional base algebra
$\mathcal A=M_2(\mathbb C)\oplus\mathbb C\oplus\mathbb C$, write an element
as $(R,c_x,c_y)$, with $R$ on the two sample blocks. The centered random
part of the linearization is operator-valued semicircular: the Gaussian
matrix limit is described relative to $\mathcal A$ by the covariance map
below. Its conditional resolvent satisfies the quadratic matrix equation
studied by \citet{helton2007operator}. The covariance map is
\begin{equation}
 \mathcal V(R,c_x,c_y)
 =\bigl(\operatorname{diag}(\gamma_xc_x,\gamma_yc_y),R_{11},R_{22}\bigr).
 \label{eq:oracle-covariance-map}
\end{equation}
For example, the contribution to the first sample diagonal from the
first rectangular corner is $\gamma_xc_x$; the reverse corner gives
$R_{11}$. The mixed contributions vanish because the two Gaussian corners
are independent. These identities also follow by compressing the free
semicircular identity with the four projections.

Let $m_x,m_y$ be the traces of the coefficient resolvent blocks,
normalized by their respective block dimensions. The sample block of
the resolvent is $-F$. With the covariance map in \eqref{eq:oracle-covariance-map}, the Dyson equations become
\begin{equation}
 \begin{aligned}
 m_j(z)&=\{\gamma_j-z+F_{jj}(z)\}^{-1},\\
 F(z)&=\Biggl[
 \begin{pmatrix}-1&-1/\rho\\-1/\rho&-1\end{pmatrix}
 +\operatorname{diag}(\gamma_xm_x(z),\gamma_ym_y(z))
 \Biggr]^{-1}.
 \end{aligned}
 \label{eq:oracle-dyson}
\end{equation}
These are exact equations for the limiting linearization. They are
called Dyson equations because they express the resolvent in terms of
its own block averages. A real algebraic solution need not describe the
matrix spectrum. We must identify the branch that is the actual
resolvent outside the spectrum; this is often called the physical branch.

To identify this branch, suppose a real parameter $z_0$ admits an
invertible self-adjoint solution $M_0=(-F,m_x,m_y)$ to
$M_0=(A-\mathcal V(M_0))^{-1}$, where $A$ is the deterministic part of
$\mathcal L(z_0)$. Define the completely positive map
$\mathcal T[R]=M_0\mathcal V(R)M_0$.
Here complete positivity means that the map preserves positivity even
when applied entrywise to matrices with entries in $\mathcal A$.
It alternates the sample and coefficient blocks. Its square on the
coefficient scalars is the nonnegative matrix
\begin{equation}
 J_{ij}=m_i^2\gamma_jF_{ij}^2,\qquad i,j\in\{x,y\}.
 \label{eq:oracle-stability}
\end{equation}
The remaining nonzero spectrum of $\mathcal T^2$ is the same, by equality
of the nonzero spectra of two products in opposite orders. Therefore
$\operatorname{spr}(\mathcal T)=\sqrt{\operatorname{spr}(J)}$, where
$\operatorname{spr}$ denotes spectral radius.

If $\operatorname{spr}(J)<1$, the analytic implicit function theorem gives
a local solution to
$M(\zeta)=(A-\zeta I-\mathcal V(M(\zeta)))^{-1}$, with
\[
 M'(0)=(I-\mathcal T)^{-1}[M_0^2]
 =\sum_{\ell\ge0}\mathcal T^\ell[M_0^2]\succ0.
\]
In particular $M'(0)\succeq M_0^2\succ0$, so
$\operatorname{Im}M(\mathrm{i}\epsilon)\succ0$ for sufficiently small positive
$\epsilon$. To apply the positive-real-part formulation of
\citet[Theorem 2.1]{helton2007operator}, put $W=-\mathrm{i}M(\mathrm{i}\epsilon)$. Its
equation is exactly
\[
 \{\epsilon I+\mathrm{i}A+\mathcal V(W)\}W=I,
 \qquad \operatorname{Re}W\succ0.
\]
The fixed coefficient $\epsilon I+\mathrm{i}A$ has strictly positive real part.
The linear map $\mathcal V$ is analytic, bounded on bounded sets, and
preserves strictly positive real parts: if $\operatorname{Re}W\succeq
\alpha I$, then
$\operatorname{Re}\mathcal V(W)\succeq
\alpha\min(\gamma_x,\gamma_y,1)I$.
The theorem therefore gives uniqueness. The conditional expectation of
$(\mathcal L(z_0)-\mathrm{i}\epsilon I)^{-1}$ has positive imaginary part and
satisfies the same semicircular equation, so it equals $M(\mathrm{i}\epsilon)$.
Perturbing every block of the linearization by $-\mathrm{i}\epsilon I$ is essential
here; perturbing only its coefficient blocks would not directly meet
the theorem's strict half-plane hypothesis.
The analytic solution is self-adjoint on a real interval about zero.
Stieltjes inversion yields zero spectral mass on that interval;
faithfulness of the trace implies an actual spectral gap of the
linearization. Its Schur complement proves that $k_0-z_0I$ is invertible.

\subsubsection{Global positivity and the gap at zero}

For $z=-t<0$, put $m_x=(1-\theta_x)/\gamma_x$ and
$m_y=(1-\theta_y)/\gamma_y$. Equations \eqref{eq:oracle-dyson} reduce to
\begin{equation}
 \begin{aligned}
 \frac{\gamma_x\theta_x}{1-\theta_x}
 &=t+\frac{r\theta_y}{1-r\theta_x\theta_y},\\
 \frac{\gamma_y\theta_y}{1-\theta_y}
 &=t+\frac{r\theta_x}{1-r\theta_x\theta_y},
 \qquad 0<\theta_x,\theta_y<1.
 \end{aligned}
 \label{eq:oracle-negative-fixed-point}
\end{equation}
They have an interior solution: the map with first coordinate
\[
 \frac{t+r\theta_y/(1-r\theta_x\theta_y)}
 {\gamma_x+t+r\theta_y/(1-r\theta_x\theta_y)}
\]
and the analogous second coordinate is coordinatewise increasing on
$[0,1]^2$. Iteration from $(1,1)$ decreases to a fixed point.
For $t>0$ both coordinates of the limit are bounded away from zero and
one. At this solution, writing $\Delta=1-r\theta_x\theta_y$,
\[
 F=\begin{pmatrix}r\theta_y/\Delta&-\rho/\Delta\\
 -\rho/\Delta&r\theta_x/\Delta\end{pmatrix}.
\]

Every such solution is strictly stable. To see this, put
$k=r\theta_x\theta_y/(1-r\theta_x\theta_y)$,
$u=1-\theta_x$, $v=1-\theta_y$, and
$\tau_x=F_{xx}/(t+F_{xx})$, $\tau_y=F_{yy}/(t+F_{yy})$.
Substitution into \eqref{eq:oracle-stability} gives
\[
 J_{xx}=ku\tau_x,\qquad J_{yy}=kv\tau_y,\qquad
 J_{xy}J_{yx}=uv(1+k)^2\tau_x\tau_y.
\]
The Perron root, the largest nonnegative eigenvalue, is at most that of the nonnegative two-by-two matrix
$J_*$ whose diagonal is $(ku,kv)$ and whose off-diagonal product is
$uv(1+k)^2$. Since $r<1$,
$k<\theta_x\theta_y/(1-\theta_x\theta_y)$,
which gives $ku<1$, $kv<1$, and
\[
 \det(I-J_*)=1-uv-k(u+v+2uv)>0.
\]
Indeed, replacing $k$ by its upper bound and multiplying by
$1-\theta_x\theta_y$
reduces the last assertion to
$ (u-v)^2+uv(1-uv)>0$.
Thus both principal minors of $I-J_*$ are positive and
$\operatorname{spr}(J)<1$. The physical-branch argument applies at every
$z<0$, proving that the entire bulk spectrum is nonnegative.

At $z=0$, the solution $\theta_x=\theta_y=0$ has $m_j=1/\gamma_j$.
Its stability matrix has zero diagonal and off-diagonal product
$r^2/(\gamma_x\gamma_y)$. It is strictly stable when
$r^2<\gamma_x\gamma_y$.

When $r^2>\gamma_x\gamma_y$, the system obtained by setting $t=0$ in \eqref{eq:oracle-negative-fixed-point} has a unique positive solution $(\theta_x,\theta_y)$ satisfying
\begin{equation}
 \frac{\gamma_x\theta_x}{1-\theta_x}
 =\frac{r\theta_y}{1-r\theta_x\theta_y},\qquad
 \frac{\gamma_y\theta_y}{1-\theta_y}
 =\frac{r\theta_x}{1-r\theta_x\theta_y}.
 \label{eq:oracle-overlap-equations}
\end{equation}
For a proof, let
\[
 \begin{aligned}
 k&=\frac{\gamma_x\theta_x^2}{1-\theta_x}
 =\frac{\gamma_y\theta_y^2}{1-\theta_y},\\
 \theta_x(k)&=\frac{\sqrt{k^2+4\gamma_xk}-k}{2\gamma_x},\qquad
 \theta_y(k)=\frac{\sqrt{k^2+4\gamma_yk}-k}{2\gamma_y}.
 \end{aligned}
\]
It remains to solve $R(k)=r$, where
$R(k)=k/\{(1+k)\theta_x(k)\theta_y(k)\}$.
Its limits at zero and infinity are respectively
$\sqrt{\gamma_x\gamma_y}$ and $1$. Moreover
\[
 k\frac{d}{dk}\log R(k)
 =\frac1{1+k}-\frac{1-\theta_x}{2-\theta_x}
 -\frac{1-\theta_y}{2-\theta_y}>0
 \quad\text{whenever }R(k)<1.
\]
For the inequality, $R(k)<1$ implies
$1/(1+k)>1-\theta_x\theta_y$, and
\[
 \begin{aligned}
 1-\theta_x\theta_y-\frac{1-\theta_x}{2-\theta_x}
 -\frac{1-\theta_y}{2-\theta_y}
 &=\frac{u^2}{1+u}+\frac{v^2}{1+v}-uv\\
 &\ge\frac{(u-v)^2}{2}\ge0.
 \end{aligned}
\]
A component of the sublevel set $R<1$ cannot begin at a positive point
with value one and then increase. Consequently there is exactly one
admissible solution when $\sqrt{\gamma_x\gamma_y}<r<1$, and none for
$0<r\le\sqrt{\gamma_x\gamma_y}$.
For the positive solution the preceding stability argument applies with
$t=0$, $\tau_x=\tau_y=1$.
We conclude that, whenever $r^2\ne\gamma_x\gamma_y$, the nonnegative
compact bulk spectrum is bounded away from zero. Strong convergence gives
\begin{equation}
 \begin{aligned}
 &K_{0,n}\succeq cI
 \quad\text{with probability tending to one},\\
 &\frac1n\operatorname{tr}(\Pi_xK_{0,n}^{-1})\toP 1-\theta_x,\qquad
 \frac1n\operatorname{tr}(\Pi_yK_{0,n}^{-1})\toP 1-\theta_y.
 \end{aligned}
 \label{eq:oracle-bulk-gap}
\end{equation}
Here $\theta_x=\theta_y=0$ in the subcritical case and $\Pi_x,\Pi_y$ are the
retained-coordinate projections. The trace identities are the definitions
of the block resolvents, with their dimension factors.

\subsubsection{Reinserting the two correlated columns}

Partition the full matrix as
\[
 K_n=\begin{pmatrix}A_n&C_n\\C_n^\top&K_{0,n}\end{pmatrix}
\]
with the two signal coordinates first. Given the bulk, their columns
are jointly Gaussian with correlation $\rho$ and independent of the bulk.
The effective sample-space quadratic form in their Schur complement is
\[
 T_n-T_nH_nK_{0,n}^{-1}H_n^\top T_n.
\]
Its normalized two diagonal traces and its matching-coordinate
off-diagonal trace converge to $F(0)$: its negative is the sample block
of the inverse linearization. Its norm is bounded on
\eqref{eq:oracle-bulk-gap}. Conditional Gaussian quadratic and bilinear
form variances, after normalization by $n$, are therefore $O(1/n)$.
The off-diagonal mean acquires the signal covariance factor $\rho$.
It follows that
\begin{equation}
 A_n-C_nK_{0,n}^{-1}C_n^\top\toP
 M=\begin{pmatrix}
 \gamma_x+r\theta_y/\Delta&-r/\Delta\\
 -r/\Delta&\gamma_y+r\theta_x/\Delta
 \end{pmatrix},\qquad \Delta=1-r\theta_x\theta_y.
 \label{eq:oracle-planted-schur}
\end{equation}

Below the threshold, the limit in \eqref{eq:oracle-planted-schur} is
$M=\Bigl(\begin{smallmatrix}\gamma_x&-r\\
-r&\gamma_y\end{smallmatrix}\Bigr)\succ0$.
Above it, \eqref{eq:oracle-overlap-equations} gives
$M(\theta_x,\theta_y)^\top=0$, and $\operatorname{tr}M>0$, so $M$ is positive
semidefinite of rank one. The exact congruence
\[
 K_n=L_n\operatorname{diag}
 (A_n-C_nK_{0,n}^{-1}C_n^\top,K_{0,n})L_n^\top,\qquad
 L_n=\begin{pmatrix}I&C_nK_{0,n}^{-1}\\0&I\end{pmatrix}
\]
has both $L_n$ and $L_n^{-1}$ bounded on a high-probability event:
$\|K_{0,n}^{-1}\|$ is bounded by \eqref{eq:oracle-bulk-gap}, and
the bound on the norm of the Gaussian sample covariance matrix also bounds $\|C_n\|$.
Replacing the Schur block by $M$ changes $K_n$ by $o_P(1)$ in norm.
The replacement is positive definite below the threshold. Above it,
it is positive semidefinite with exactly one zero eigenvalue. Its
remaining eigenvalues have a common positive lower bound, since its
middle factor has that property and the least singular value of $L_n$
is bounded away from zero. Weyl's inequality now proves:
\begin{itemize}
 \item if $r^2<\gamma_x\gamma_y$, all eigenvalues of $K_n$ exceed
 a fixed positive constant with probability tending to one;
 \item if $r^2>\gamma_x\gamma_y$, its smallest eigenvalue $\mu_{0,n}$
 tends to zero and every other eigenvalue exceeds a fixed positive
 constant with probability tending to one.
\end{itemize}
The isolated eigenvalue may have either sign at finite sample size.

\subsubsection{Identification of the leading ridge direction}

At the penalties \eqref{eq:oracle-penalties-app}, put
$A_x=S_{xx}+\lambda_{x,n}^\star I$, $A_y=S_{yy}+\lambda_{y,n}^\star I$.
There is the exact identity
\begin{equation}
 K_n=\frac r{1-r}
 \begin{pmatrix}A_x&-S_{xy}/\rho\\-S_{yx}/\rho&A_y\end{pmatrix}.
 \label{eq:oracle-ridge-identity}
\end{equation}
The signal-dependent construction of \citet[Section 2]{du2026optimal}
has a direct relation to this identity. In our normalization it is
\[
 W_\rho=\begin{pmatrix}
 -\rho X^\top X/p&X^\top Y/\sqrt{pq}\\
 Y^\top X/\sqrt{pq}&-\rho Y^\top Y/q
 \end{pmatrix},\qquad z_\rho=\frac{1-r}{\rho}.
\]
With $\Gamma_n=\operatorname{diag}(\gamma_{x,n}I_p,\gamma_{y,n}I_q)$,
direct multiplication gives the exact congruence
\begin{equation}\label{eq:oracle-tap-relation}
 \Gamma_n^{1/2}(z_\rho I-W_\rho)\Gamma_n^{1/2}
 =\rho B_{\lambda_n^\star}-C=\frac{1-r}{\rho}K_n.
\end{equation}
This relates their candidate equations to the oracle ridge equations.
The argument for the isolated eigenvalue below is still needed to identify the fitted
directions, since the finite-sample eigenvalue need not equal $z_\rho$.

Let $z_{0,n}$ be a unit eigenvector of $K_n$ for $\mu_{0,n}$. It satisfies the ridge
equations exactly after subtracting
$\epsilon_n=(1-r)\mu_{0,n}/r$ from both penalties. The shifted ridge
matrices remain bounded above and below. Whitening the shifted version
of \eqref{eq:oracle-ridge-identity} gives
\[
 \begin{pmatrix}I&-T/\rho\\-T^\top/\rho&I\end{pmatrix},
 \qquad
 T=(A_x-\epsilon_nI)^{-1/2}S_{xy}
 (A_y-\epsilon_nI)^{-1/2}.
\]
Its eigenvalues are $1\pm\sigma_j(T)/\rho$ together with possible ones.
Since $\mu_{0,n}$ is the smallest eigenvalue, $K_n-\mu_{0,n}I$ is positive
semidefinite with a unique zero eigenvalue and a fixed positive gap to the
remaining spectrum. The bounded whitening matrices preserve these
properties. Thus $\rho$ is the leading singular value of $T$, separated
from the second.

Denote the displayed symmetric matrix by $\mathcal H_\epsilon$ and its
unshifted version by $\mathcal H_0$. The bounds on the ridge matrices give
a fixed $C<\infty$ such that, with probability tending to one,
\[
 \|\mathcal H_\epsilon-\mathcal H_0\|
 \le C|\epsilon_n|=o_P(1).
\]
Apply the eigenvector perturbation bound of
\citet[Theorem 2]{yu2015useful} to their smallest eigenvectors. This is a
deterministic bound, so it applies on this event even though both matrices
are random. Multiplication by the corresponding block inverse square
roots recovers the coefficient directions. These inverse square roots
also differ by $o_P(1)$, so the unshifted ridge directions converge, up to
a common sign, to the normalized blocks $a_0,b_0$ of $z_{0,n}$.

Both block norms of $z_{0,n}$ are bounded away from zero. Indeed the two
shifted ridge equations imply equality of its positive shifted block
energies; bounded upper and lower eigenvalues of the ridge matrices and
$\|z_{0,n}\|=1$ give the claim. Normalizing either block therefore preserves
the convergence of its direction.

\subsubsection{Weighted posterior identities and exact overlaps}

We first make explicit how the spectral argument gives a comparison with
all estimators. Recall the posterior utility $F_{X,Y}$ from
Lemma~\ref{lem:oracle-conditional}, and let $\widehat a,\widehat b$ denote
the oracle ridge directions normalized to Euclidean unit length. The
product utility is unchanged by signs and is $2$-Lipschitz in each unit
direction. On the gap event, the lemma therefore gives
\[
\begin{split}
 0&\le\sup_{\|a\|=\|b\|=1}F_{X,Y}(a,b)
       -F_{X,Y}(\widehat a,\widehat b)\\
 &\le4\sqrt{\delta_n/c}
   +2\min_{\sigma,\tau\in\{-1,1\}}
       \{\|\widehat a-\sigma a_0\|+\|\widehat b-\tau b_0\|\}
   =o_P(1).
\end{split}
\]
This bound is simultaneous over all data-dependent competitors.
Randomized estimators cannot exceed this conditional supremum. The difference
on the left lies in $[0,1]$, so its expectation also tends to zero,
including the complement of the gap event. Thus the oracle ridge rule is
asymptotically Bayes optimal above the threshold. We next compute its
limiting utility.

Let $g=g(u,v)$ be a differentiable bounded function,
which may depend on the observed data. Write $\bar g=\mathbb E[g\mid X,Y]$ and set
\[
 \mathcal C_g=\mathbb E[gww^\top\mid X,Y],\qquad
 J_g=\mathbb E\Biggl[
 \begin{pmatrix}(I-uu^\top)\nabla_ug\\
 (I-vv^\top)\nabla_vg\end{pmatrix}w^\top\Biggm| X,Y\Biggr].
\]
Applying the same integration by parts as in \eqref{eq:oracle-posterior-identity} to $f=w_jg$ gives
\begin{equation}
 K_n\mathcal C_g=\frac1n
 \begin{pmatrix}\bar g I_p&(\mathcal C_g)_{uv}\\
 (\mathcal C_g)_{vu}&\bar g I_q\end{pmatrix}
 +\frac1nJ_g-\mathbb E[gD_hww^\top\mid X,Y].
 \label{eq:oracle-weighted-identity}
\end{equation}

In the supercritical case, complete $z_{0,n}$ to an orthonormal eigenbasis
$(z_{j,n})_{j=0}^{p+q-1}$ of $K_n$ with corresponding eigenvalues $\mu_{j,n}$.
Omitting the isolated eigenvalue $\mu_{0,n}$, define
\[
 G_n=\sum_{j=1}^{p+q-1}\mu_{j,n}^{-1}z_{j,n}z_{j,n}^\top.
\]
Then $G_nK_n=I-z_{0,n}z_{0,n}^\top$ and $\|G_n\|\le c^{-1}$ on the gap event.
The two squared overlaps $U_x=(a_0^\top u)^2$ and $U_y=(b_0^\top v)^2$
satisfy $U(a_0,b_0;u,v)=U_xU_y$. For the first view, define
\[
 P_x=\operatorname{diag}(I-a_0a_0^\top,0),\quad
 t_{x,n}=\frac1n\operatorname{tr}(P_xG_n).
\]
Since $P_xz_{0,n}=0$, multiplication of
\eqref{eq:oracle-weighted-identity} by $P_xG_n$ and taking traces gives
\begin{equation}
 \mathbb E[g(1-U_x)\mid X,Y]
 =t_{x,n}\mathbb E[g\mid X,Y]+e_x(g).
 \label{eq:oracle-weighted-trace}
\end{equation}
If $|g|\le M$ and the norm of its combined tangent gradient is at most
$L$, trace-norm duality gives the following bound, whose constant does not grow with dimension:
\begin{equation}
 |e_x(g)|\le\frac1c
 \biggl\{\frac{2M+\sqrt2L}{n}+\sqrt2M\zeta_n\biggr\}.
 \label{eq:oracle-weighted-error}
\end{equation}
To verify this bound, the off-diagonal matrix formed from
$(\mathcal C_g)_{uv}$ has nuclear norm at most $2M$;
$\|J_g\|_*\le\sqrt2L$; and
$\|\mathbb E[gD_hww^\top\mid X,Y]\|_*\le\sqrt2M\zeta_n$.
Here the nuclear norm is the sum of singular values. These estimates
avoid multiplying a small operator norm
error by the dimension. The analogous identities hold for $P_y$.

The inverse traces in \eqref{eq:oracle-weighted-trace} converge to the
bulk traces. The difference between $K_n$ and
$\operatorname{diag}(0_2,K_{0,n})$ has bounded rank and norm.
Choose a fixed continuous function $f$ that is zero near zero and
$1/z$ on the common positive bulk interval. Then $G_n=f(K_n)$ on
the gap event. For a fixed polynomial the normalized projected traces of
its values at these two matrices differ by $O(1/n)$, by telescoping
powers and using bounded rank. Uniform polynomial approximation extends
the statement to $f$. Replacing $P_x$ by the full first-block projection
costs at most $1/(nc)$. Equation \eqref{eq:oracle-bulk-gap} therefore gives
\begin{equation}
 t_{x,n}\toP 1-\theta_x,\qquad t_{y,n}\toP 1-\theta_y.
 \label{eq:oracle-deleted-traces}
\end{equation}

Apply \eqref{eq:oracle-weighted-trace} first with $g=1$ and then
with $g=U_x$, whose tangent gradient has norm at most two.
By \eqref{eq:oracle-weighted-error},
\[
\begin{aligned}
\mathbb E[U_x\mid X,Y]&=1-t_{x,n}+o_P(1),\\
\mathbb E[U_x^2\mid X,Y]&=(1-t_{x,n})\mathbb E[U_x\mid X,Y]+o_P(1).
\end{aligned}
\]
By \eqref{eq:oracle-deleted-traces}, the posterior mean converges in
probability to $\theta_x$. Substituting the first identity into the
second shows that the posterior variance vanishes. Hence
$\mathbb E[(U_x-\theta_x)^2\mid X,Y]\toP 0$ on events of probability
tending to one. On their complements choose any unit directions; the
conditional squared deviation is always bounded by one. Its unconditional
expectation therefore tends to zero. More explicitly, conditional on the
data, the true parameter has exactly the posterior distribution, so
\[
 \mathbb E\bigl[((a_0^\top u_\star)^2-\theta_x)^2\bigr]
 =\mathbb E\bigl[\mathbb E[(U_x-\theta_x)^2\mid X,Y]\bigr]\to 0.
\]
This is a fourth-moment argument for the directional projection; a
posterior second-moment limit alone would not give the concentration used
here.
The same argument applies to $U_y$ and $\theta_y$. Hence the normalized ridge
directions satisfy
\[
 (\widehat a^\top u_\star)^2\toP \theta_x,\qquad
 (\widehat b^\top v_\star)^2\toP \theta_y,\qquad
 Q_n\toP  r\theta_x\theta_y
\]
under the sphere prior. Here the fitted directions are Euclidean
normalized; their correlations are unchanged by another normalization.
Orthogonal equivariance makes the distribution of these overlaps
independent of the fixed true orientation, so the assertion holds for
every deterministic sequence $(u_\star,v_\star)$.
Boundedness also gives convergence of expectations.

\subsubsection{Criticality, Bayes optimality and minimax risk}

Off the threshold, \eqref{eq:oracle-posterior-residual},
Lemma~\ref{lem:oracle-conditional}, and the spectral statement prove
\[
 \sup_\delta\mathbb E U(\delta;u_\star,v_\star)\to
 \begin{cases}
 0,&r^2<\gamma_x\gamma_y,\\
 \theta_x\theta_y,&r^2>\gamma_x\gamma_y,
 \end{cases}
\]
where the expectation includes independent uniform sphere priors and the
supremum is over all measurable, possibly randomized estimators allowed
to know $\rho$ and the identity marginal covariances. In the supercritical
case the upper bound follows from the uniform conditional inequality;
ridge provides the matching lower bound. In the subcritical case every
conditional choice of directions has vanishing utility. Since utility is bounded, the
contribution from samples for which the spectral bounds fail tends to zero.

At equality $r^2=\gamma_x\gamma_y$, the spectral gap may vanish.
We instead compare statistical experiments by adding independent noise:
a stronger signal can simulate a weaker one, so its optimal performance
cannot be worse.
For any fixed $\rho'\in(\rho,1)$, a sample from the weaker experiment
can be simulated from the stronger one by
\[
 Y_{\mathrm{weak}}=\frac{\rho}{\rho'}Y_{\mathrm{strong}}
 +\sqrt{1-\frac{\rho^2}{(\rho')^2}}\,Z,
\]
where $Z$ is independent standard Gaussian and $X$ is unchanged.
Identity marginals and the unknown directions are preserved.
Thus the optimal prior-averaged utility is nondecreasing in $\rho$ at
every $n$. Apply the supercritical upper bound at fixed $\rho'>\rho$,
then let $\rho'\downarrow\rho$. The positive branch
\eqref{eq:oracle-overlap-equations} tends to $(0,0)$: its scalar parameter
$k$ tends to zero by the strictly increasing admissible branch of $R$.
Critical optimal utility is therefore zero. This reasoning needs no
uniform near-critical spectral theorem. It also forces the prior-averaged
utility of ridge to zero, and equivariance gives its fixed-orientation
conclusion.

Under loss $1-U$, the Bayes risk for the uniform sphere prior is at
most the minimax risk, which in turn is at most the maximum risk of
oracle ridge \citep{lehmann1998theory}. Separate orthogonal rotations of
the two views show that the risk of ridge at the deterministic oracle
penalties is constant over all pairs of unit directions. One may use an
equivariant random choice at ties, which have probability zero at these
penalties under the continuous Gaussian model. Thus the maximum risk of
oracle ridge equals its average risk under the prior. Both this risk
and the Bayes risk tend to $1-\theta_x\theta_y$,
with $\theta_x\theta_y=0$ at and below the
threshold. This proves asymptotic Bayes and minimax optimality among all
estimators, and the sharp population performance limit $r\theta_x\theta_y$.

\subsubsection{Monotonicity and behavior at the recovery threshold}

Recall the parameter $k=\gamma_x\theta_x^2/(1-\theta_x)$ introduced just after \eqref{eq:oracle-overlap-equations}. Then
\[
 Q_\star=r\theta_x\theta_y=\frac{k}{1+k}.
\]
At fixed $k$, increasing either aspect ratio decreases its corresponding
$\theta_j(k)$ and therefore increases $R(k)$. Since $R$ is strictly
increasing on the admissible branch, its solution to $R(k)=r$ decreases
when either aspect ratio increases and increases when $r$ increases.
Together with the zero value below the threshold, this proves that
$Q_\star$ is nondecreasing in $r$ and nonincreasing in either aspect ratio.
For fixed aspect ratios with $\sqrt{\gamma_x\gamma_y}<1$, as $k\downarrow0$,
\begin{align*}
 \theta_j(k)&=\sqrt{\frac{k}{\gamma_j}}
 -\frac{k}{2\gamma_j}+O(k^{3/2}),\\
 R(k)&=\sqrt{\gamma_x\gamma_y}
 +\frac{\sqrt{\gamma_x}+\sqrt{\gamma_y}}{2}\sqrt{k}+O(k).
\end{align*}
Solving $R(k)=r$ and using $Q_\star\sim k$ gives \eqref{eq:onset}.

\subsubsection{Sample centering and scope}

For sample-centered Gaussian data, an orthogonal rotation of sample
coordinates gives $m=n-1$ independent residual contrasts. Apply the
preceding result with covariance divisor $m$ and penalties
$(p/m)(1-r)/r$, $(q/m)(1-r)/r$. Rescaling covariances and penalties by
$c_n=m/n$ gives divisor $n$ and exactly
\eqref{eq:oracle-penalties-app}, without changing coefficient directions.
The centered and known-mean experiments both have the same limiting
oracle performance. Since the lower bound was proved even with known
means, the centered procedure attains that limit as well.

The argument is pointwise at fixed $\rho\in(0,1)$ and fixed positive
finite aspect ratios. It proves neither finite-sample optimality nor
uniqueness of the optimal penalties. It does not assert uniformity for
sequences approaching $\rho=1$ or the threshold.
Corollary~\ref{cor:adaptive} shows how to attain the oracle limit
without knowing the signal strength.
\subsection{Population performance: details for Section~\ref{sec:performance}}\label{app:performance}

We give the scalar formula used for Figure~\ref{fig:performance}, then prove its uniform limit. The calculation uses population parameters; it is not needed to compute the correlation estimate.

We return to the normalization in \eqref{eq:normalization} and calculate the three moments defining $Q_n$. In the spherical
model the score variances are $\|\widehat a\|^2$ and
$\|\widehat b\|^2$, whereas their covariance depends on the projections onto
$u_\star$ and $v_\star$. To separate these signal coordinates from noise,
rotate $u_\star,v_\star$ to the first coordinates and remove those columns.
The remaining views are independent. Let $B_0,C_0$ be their versions of
\eqref{eq:pencil}. We call the limiting support of their generalized
eigenvalues the \emph{noise spectrum}, or \emph{bulk}; its upper endpoint
is the \emph{noise edge}. These terms follow the usual distinction between
the bulk and separated signal eigenvalues in high-dimensional CCA
\citep{bao2019canonical,bykhovskaya2025high}.
For $t$ above the noise edge, the noise contribution is
summarized by two normalized block traces. As $n\to\infty$,
\begin{equation}\label{eq:performance-trace-motivation}
 \frac1n\tr\{[(tB_0-C_0)^{-1}]_{xx}\}\toP u_0(t),\qquad
 \frac1n\tr\{[(tB_0-C_0)^{-1}]_{yy}\}\toP v_0(t).
\end{equation}
The matrix $(tB_0-C_0)^{-1}$,
viewed as a function of $t$, is the generalized \emph{resolvent} of this
eigenvalue problem. The two trace equations simplify
after setting $U=\operatorname{diag}(u_0,v_0)$ and
$w=u_0v_0/\det(I+UE_t)$, with $E_t$ as in Section~\ref{sec:estimator}.
This change of variable separates the equations into one quadratic per
view. The smaller roots will be denoted by $z_j(w)$ below. They determine
$t$ as a function of $w$, allowing the noise edge to be found from one
scalar equation. A signal eigenvalue above this edge is called
an \emph{outlier}. The corresponding fit has positive limiting
squared population correlation.

For $j\in\{x,y\}$ and $w>0$, define
\begin{equation}\label{eq:performance-scalar}
\begin{aligned}
A_j&=\gamma_j+1+\lambda_j,\qquad
D_j(w)=\sqrt{A_j^2-4\gamma_j+4\lambda_jw},\\
z_j(w)&=\frac{A_j-D_j(w)}2,
\qquad k_j(w)=w+z_j(w),
\qquad \xi_j(w)=\frac{k_j(w)}{1-z_j(w)}.
\end{aligned}
\end{equation}
For the scalar calculation in this section, set
\begin{equation}\label{eq:performance-functions}
\begin{aligned}
q(w)&=\frac{k_x(w)k_y(w)}{w(1+w)},\qquad
r_c(w)=\frac{\gamma_x\gamma_y(1+w)}
{w[1-z_x(w)][1-z_y(w)]},\\
L&=\log q,\qquad R=\log r_c.
\end{aligned}
\end{equation}
The solution corresponding to spectral parameters above the noise edge starts at $w=0$, where $q(w)\to\infty$, and ends at the first positive stationary point $w_e$ of $q$. The upper noise edge is $e=\sqrt{q(w_e)}$. This choice selects the branch that agrees with the resolvent for large positive spectral parameters; we call it the physical branch. The function $r_c$ is strictly decreasing, so the signal equation below has at most one root on this interval. All derivatives in the next statement are ordinary partial derivatives of the explicit functions in \eqref{eq:performance-functions}.

\begin{proposition}[Population performance at arbitrary penalties]\label{prop:performance}
Under Assumption~\ref{ass:spherical}, fix $\lambda_x,\lambda_y>0$ and put $r=\rho^2$. If $r\le r_c(w_e)$, set $w_s=w_e$. Otherwise, let $w_s\in(0,w_e)$ solve
\begin{equation}\label{eq:performance-outlier}
r_c(w_s)=r.
\end{equation}
Let $s=\sqrt{q(w_s)}$, $u_0=\xi_x(w_s)/s$, and $v_0=\xi_y(w_s)/s$.
Choose any maximizing pair normalized as in \eqref{eq:normalization},
including at ties. With either known means or sample centering, we have
\begin{equation}\label{eq:performance-limit}
s_n\toP s,\qquad
M_n\toP \begin{pmatrix}\alpha_x&c\\c&\alpha_y\end{pmatrix},
\qquad Q_n\toP Q_\infty(\lambda)\coloneqq \frac{c^2}{\alpha_x\alpha_y},
\end{equation}
where $M_n$ is the population covariance matrix of the two fitted scores and $\alpha_x,\alpha_y>0$. In the informative region $r>r_c(w_e)$,
\begin{equation}\label{eq:performance-moments}
\alpha_j=-\frac12\biggl(L_{\lambda_j}
-L_w\frac{R_{\lambda_j}}{R_w}\biggr),\qquad
c=\frac{u_0v_0s}{2w_s}\,\frac{L_w}{R_w},
\end{equation}
with derivatives evaluated at $w_s$. At and below the transition,
\begin{equation}\label{eq:performance-edge-moments}
\alpha_j=-\frac12L_{\lambda_j}(w_e),\qquad c=0,\qquad Q_\infty(\lambda)=0.
\end{equation}
The limits are continuous in the positive penalties, and the convergence is uniform on each fixed compact subset of $(0,\infty)^2$.
\end{proposition}

Restoring the two signal columns and eliminating the noise coordinates
leaves a limiting $2\times2$ matrix, the Schur complement of the noise
block in $tB_\lambda-C$. Block elimination and its relation to matrix
inversion are reviewed by \citet{hager1989updating}.
The determinant vanishes precisely when $r_c(w)=r$.
This explains the two cases in the proposition. The limiting squared
population correlation is positive when the limiting leading root lies
above the noise edge and zero when it equals the edge.

The moment formulas have separate interpretations. Increasing a penalty
reduces the sample objective more rapidly when the corresponding
coefficient norm is large. At a simple sample root, generalized
eigenvalue differentiation makes this exact:
\begin{equation}\label{eq:performance-slope-motivation}
 \|\widehat a\|^2=-\partial_{\lambda_x}\log s_n,\qquad
 \|\widehat b\|^2=-\partial_{\lambda_y}\log s_n.
\end{equation}
Applying the chain rule to $\log s=L(w_s,\lambda)/2$ gives the two
limiting variances. The covariance also requires the signal projections.
At a simple sample root, the inverse Schur complement has a pole. Its
residue, the coefficient of $1/(t-s_n)$, is the outer product of the
sample signal projections under the stated normalization. For a separated limiting root, convergence of the
Schur complement and its derivative determines this residue in the limit.
Multiplying its off-diagonal entry by $\rho$ gives $c$ and hence the ratio
$c^2/(\alpha_x\alpha_y)$. The proof justifies passage to the root derivatives
using convexity of $\log s_n$ and continuous differentiability of its
limit, and treats vanishing separation directly at the noise edge.

The proof below derives these formulas, verifies the branch choice, and gives the elementary derivatives needed to implement them. The computation requires one scalar equation for the noise edge and, when the fit is informative, one additional scalar equation. The quantity
$\rho_c(\lambda)=\sqrt{r_c(w_e(\lambda))}$ is the threshold for separation at the specified penalties. The limiting leading root exceeds the noise edge precisely when $\rho>\rho_c(\lambda)$. If $\rho_c(\lambda)$ is at least one, then $Q_\infty(\lambda)=0$ for every admissible signal strength at those penalties. At the oracle penalties \eqref{eq:oracle-penalty}, Proposition~\ref{prop:performance} agrees with Theorem~\ref{thm:oracle}.

\subsubsection{Bulk equations and the resolvent branch}

We first subtract the known means; sample centering is treated at the end.
Rotate the population directions to the first coordinates and remove
those two columns. The remaining views are independent Gaussian
matrices; their limiting spectrum is the noise bulk. For a real
parameter $t$ above this spectrum, let $u_0,v_0$ be the limiting traces
of the two diagonal blocks of $(tB_0-C_0)^{-1}$, each divided by $n$,
as in \eqref{eq:performance-trace-motivation}.
Write
\begin{equation}\label{eq:performance-dyson}
\begin{aligned}
E_t&=\begin{pmatrix}t&-1\\-1&t\end{pmatrix},\quad
U=\operatorname{diag}(u_0,v_0),\quad F=(E_t^{-1}+U)^{-1},\\
\frac{\gamma_x}{u_0}&=t\lambda_x+F_{11},\qquad
\frac{\gamma_y}{v_0}=t\lambda_y+F_{22}.
\end{aligned}
\end{equation}
At $t=1$, the notation for $F$ means its continuous extension
$F=E_t(I+UE_t)^{-1}$. These are the equations for the diagonal blocks
of the bulk resolvent. They follow from the Gaussian block
linearization in Appendix~\ref{app:oracle}: the deterministic coefficient
diagonal is now $t\operatorname{diag}(\lambda_x I,\lambda_y I)$,
the quadratic-form coefficient is $E_t$, and the lower-right
linearization block is $-E_t^{-1}$. The strong-convergence construction
there, using \citet[Theorem 4.3]{fan2021principal}, gives convergence of
exterior block traces and excludes noise eigenvalues outside the limiting
support. The branch obtained by continuation from large positive $t$
is the actual resolvent branch, also called the physical branch.

Put
\begin{equation}\label{eq:performance-Dcal}
\mathcal D=\det(I+UE_t)
=1+t(u_0+v_0)+(t^2-1)u_0v_0,\qquad
w=\frac{u_0v_0}{\mathcal D}.
\end{equation}
Then
\begin{equation}\label{eq:performance-Fentries}
F_{11}=\frac{t+(t^2-1)v_0}{\mathcal D},\qquad
F_{22}=\frac{t+(t^2-1)u_0}{\mathcal D},\qquad
F_{12}=-\frac1{\mathcal D}.
\end{equation}
Set $\xi_x=tu_0$, $\xi_y=tv_0$, and
$z_j=(\xi_j-w)/(1+\xi_j)$. Substituting \eqref{eq:performance-Fentries} into the two equations in \eqref{eq:performance-dyson}, and then using \eqref{eq:performance-Dcal}, yields
\begin{equation}\label{eq:performance-reduction}
t^2=\frac{(w+z_x)(w+z_y)}{w(1+w)},\qquad
\lambda_j(w+z_j)=(\gamma_j-z_j)(1-z_j).
\end{equation}
The second equation is the quadratic
$z_j^2-(\gamma_j+1+\lambda_j)z_j+\gamma_j-\lambda_jw=0$.
Its smaller root is selected at infinity by the positive marginal covariance resolvent, giving \eqref{eq:performance-scalar}. Its discriminant is strictly positive for every $w\ge0$. The root satisfies $z_j<\min(1,\gamma_j)$ and
\begin{equation}\label{eq:performance-xi}
\xi_j=\frac{w+z_j}{1-z_j}=\frac{\gamma_j-z_j}{\lambda_j}>0,
\qquad \frac{d\xi_j}{dw}=\frac1{D_j(w)}>0.
\end{equation}
Conversely, these formulas and $u_0=\xi_x/t$, $v_0=\xi_y/t$ solve
\eqref{eq:performance-dyson} identically. Thus the scalar reduction is
an exact reparameterization of the limiting equations.

We next specify where this real solution is the exterior resolvent. Its symmetric stability matrix is
\begin{equation}\label{eq:performance-stability}
J=\operatorname{diag}(\gamma_x/u_0^2,\gamma_y/v_0^2)-F\circ F,
\end{equation}
where $\circ$ denotes entrywise multiplication. For sufficiently large $t$, $J$ is positive definite: the diagonal limiting inequalities reduce to
$\gamma_j>z_j(0)^2$, which follows from $0<z_j(0)<\min(1,\gamma_j)$, while the off-diagonal entries remain bounded. This identifies a stable physical solution at the start of the branch.

At fixed $U$, differentiation gives
\begin{equation}\label{eq:performance-eta}
\partial_tF=(I+UE_t)^{-\top}(I+UE_t)^{-1},\qquad
\zeta_j=\lambda_j+(\partial_tF)_{jj}>0.
\end{equation}
Differentiating the two Dyson equations along the scalar parameterization and using \eqref{eq:performance-eta} gives
\begin{equation}\label{eq:performance-stability-derivative}
J\binom{u_{0,w}}{v_{0,w}}=-\binom{\zeta_x}{\zeta_y}t_w.
\end{equation}
As long as $t_w<0$, both entries on the left-hand vector before multiplication by $J$ are positive, by \eqref{eq:performance-xi}. The first loss of positive definiteness of $J$ cannot occur while $t_w<0$: its null vector would be positive, since the off-diagonal entries of $J$ are strictly negative, and multiplying \eqref{eq:performance-stability-derivative} by that vector would give a contradiction. At the first zero of $t_w$, the vector $(u_{0,w},v_{0,w})$ is strictly positive and lies in the kernel of $J$. The kernel is one dimensional, again because the off-diagonal entries are strictly negative. Thus the first turning point is exactly the first loss of exterior stability.

Such a turning point exists. Near zero, $q(w)$ is a positive constant times $w^{-1}$ and decreases. At infinity,
\[
q(w)=1-\frac{\sqrt{\lambda_x}+\sqrt{\lambda_y}}{\sqrt w}+O(w^{-1}),
\]
so a first stationary point exists. The next lemma identifies it with the
physical edge and proves that it is a nondegenerate minimum. It also
controls derivatives of the edge expansions, which we need to establish
uniform convergence as the leading root meets the noise edge.

\subsubsection{Joint regularity at the bulk edge}

\begin{lemma}[Analytic edge coordinates]\label{lem:analytic-edge}
Fix $\gamma_x,\gamma_y\in(0,\infty)$ and a compact set
$K\subset(0,\infty)^2$. There is a neighborhood of $K$ on which the bulk
edge $e(\lambda)\in(0,1)$, its scalar coordinate $w_e(\lambda)>0$, and the
boundary traces $u_e(\lambda),v_e(\lambda)>0$ are real analytic.
The scalar function $t(w,\lambda)=\sqrt{q(w,\lambda)}$ satisfies
\begin{equation}\label{eq:edge-nondegenerate-fold}
 t_w(w_e,\lambda)=0,\qquad t_{ww}(w_e,\lambda)>0.
\end{equation}
There is $h_0>0$ such that the physical traces at
$t=e(\lambda)+h^2$, $0\le h<h_0$, have analytic extensions to
$|h|<h_0$ of the form
\begin{equation}\label{eq:edge-analytic-traces}
\begin{aligned}
\widetilde u(h,\lambda)&=u_e(\lambda)-c_x(\lambda)h
                      +h^2 r_x(h,\lambda),\\
 \widetilde v(h,\lambda)&=v_e(\lambda)-c_y(\lambda)h
                      +h^2 r_y(h,\lambda).
\end{aligned}
\end{equation}
Both $c_x,c_y$ are positive and bounded away from zero on $K$.
For each fixed finite derivative order, all mixed derivatives in $h$
and $\lambda$ of the remainders are uniformly bounded after reducing
$h_0$ if necessary.

The same signed-coordinate extension applies to $F$ and, for every fixed
$0\le\rho<1$, to
\[
 S_\rho(t,\lambda)=
 \begin{pmatrix}\gamma_x/u_0&\rho F_{12}\\
 \rho F_{12}&\gamma_y/v_0\end{pmatrix}.
 \]
Write $F_e$ for the boundary value of $F$ at $t=e(\lambda)$ and set
$T=F_e\operatorname{diag}(c_x,c_y)F_e$. Then
\begin{equation}\label{eq:edge-analytic-schur}
\begin{aligned}
\widetilde S_\rho(h,\lambda)
 &=S_\rho(e,\lambda)+A_\rho(\lambda)h
   +h^2 R_\rho(h,\lambda),\\
 A_\rho&=T\circ\begin{pmatrix}1&\rho\\\rho&1\end{pmatrix}\succ0.
\end{aligned}
\end{equation}
The remainders have the same derivative bounds, and the least eigenvalue
of $A_\rho$ is uniformly positive on $K$. Consequently, uniformly on $K$,
\begin{equation}\label{eq:edge-schur-derivative}
 \partial_tS_\rho(e+x,\lambda)
 =\frac{A_\rho(\lambda)}{2\sqrt{x}}+O(1)
 \succeq a_K x^{-1/2}I,\qquad 0<x<h_0^2,
\end{equation}
for some $a_K>0$ after a further reduction of $h_0$.
\end{lemma}

\begin{proof}
We keep the spectral measure in the conditional scalar equation fixed
while varying the penalties. In this proof $X,Y$ denote the independent
noise matrices left after removing the signal coordinate from each view.
Let $\nu_y$ be the companion
Marchenko--Pastur law of $YY^\top/n$, with aspect ratio $\gamma_y$,
and write $b_+=(1+\sqrt{\gamma_y})^2$. Its support is compact and its
continuous density has square-root decay at $b_+$. It may have an atom
at zero. Define, for $\xi$ in this support,
\[
 H_{\lambda_y}(\xi)=\frac{\xi}{\xi+\lambda_y},\qquad
 a(t,\xi,\lambda_y)=t-\frac{H_{\lambda_y}(\xi)}t.
\]
Write $P_y=Y(Y^\top Y+n\lambda_y I)^{-1}Y^\top$ for the ridge hat
matrix on the observation space. Conditioning on $Y$ gives the coefficient Schur complement
$t\lambda_xI+X^\top(tI-P_y/t)X/n$. Its scalar inverse-transform equation,
with the normalized coefficient trace $u_0=n^{-1}\operatorname{tr}
(tB-C)^{-1}_{xx}$ in the limit, is
\begin{equation}\label{eq:edge-scalar-Phi}
 \Phi(t,u;\lambda)=t\lambda_x-\frac{\gamma_x}{u}
 +\int\frac{a(t,\xi,\lambda_y)}
 {1+u a(t,\xi,\lambda_y)}\,d\nu_y(\xi)=0.
\end{equation}
This normalization follows by taking $N=p$, $M=n$, Gaussian entries
of variance $1/p$, and population eigenvalues
$(p/n)a(t,\xi,\lambda_y)$ in the signed-covariance equation
\citep[Section 2.1]{fan2022tracy}. The scalar Stieltjes parameter in that
normalization is $u/\gamma_x$, giving the aspect-ratio factors in
\eqref{eq:edge-scalar-Phi}.

Put $h_+=H_{\lambda_y}(b_+)$. For $0<t<\sqrt{h_+}$ and
$0<u<(h_+/t-t)^{-1}$, all denominators in \eqref{eq:edge-scalar-Phi}
are positive. Define
\[
 \mathcal I(t,u;\lambda_y)
 =\int\biggl\{\frac{u a(t,\xi,\lambda_y)}
 {1+u a(t,\xi,\lambda_y)}\biggr\}^2\,d\nu_y(\xi).
\]
Its derivative is
\[
 \mathcal I_u
 =\int\frac{2u a(t,\xi,\lambda_y)^2}
 {[1+u a(t,\xi,\lambda_y)]^3}\,d\nu_y(\xi)>0.
\]
The function starts at zero and diverges at the upper endpoint of this
$u$ interval: the upper square-root density of $\nu_y$, together with
the nonzero derivative of $H_{\lambda_y}$ at $b_+$, makes the integral
of the squared ratio diverge. Hence there is exactly one critical
point $\zeta(t,\lambda)$ before the pole, determined by
\begin{equation}\label{eq:performance-conditional-edge}
 \mathcal I(t,\zeta;\lambda_y)=\gamma_x,\qquad
 \Phi_u(t,\zeta;\lambda)=0.
\end{equation}
At this point
\begin{equation}\label{eq:edge-scalar-signs}
 \Phi_{uu}=-\frac{\mathcal I_u}{\zeta^2}<0,\qquad
 \Phi_t=\lambda_x+
 \int\frac{1+H_{\lambda_y}(\xi)/t^2}
 {[1+\zeta a(t,\xi,\lambda_y)]^2}\,d\nu_y(\xi)>0.
\end{equation}

The first positive critical point of this inverse transform is the
leftmost signed-covariance edge, reached from its exterior Stieltjes
branch \citep[Proposition 2.1]{fan2022tracy}. Its shifted location is
$\ell(t,\lambda)=\Phi(t,\zeta(t,\lambda);\lambda)$, and
\begin{equation}\label{eq:performance-edge-monotonicity}
 \ell_t(t,\lambda)=\Phi_t(t,\zeta(t,\lambda);\lambda)>\lambda_x.
\end{equation}
This edge is negative for sufficiently small $t$: the unshifted left
edge is at most the mean of its spectral law,
$t-\int H_{\lambda_y}(\xi)\,d\nu_y(\xi)/t$.
Near $\sqrt{h_+}$ from below it is positive after the shift:
the negative part of $tI-P_y/t$ tends to zero in norm, Gaussian sample
covariance norms stay bounded, and $t\lambda_x$ stays positive.
There is therefore a unique root $e\in(0,\sqrt{h_+})$ of $\ell$.
Positivity of $tB-C$ is equivalent to positivity of its coefficient
Schur complement. The signed-covariance support characterization thus
identifies this crossing as the upper bulk ridge edge.
The critical point stays strictly before its pole and has nonzero
curvature by \eqref{eq:edge-scalar-signs}, so this is a regular edge.

Write $u_e=\zeta(e,\lambda)$. At any fixed positive penalty pair,
$e>0$, $u_e>0$, and
\[
 \inf_{\xi\in\operatorname{supp}\nu_y}
 \{1+u_ea(e,\xi,\lambda_y)\}>0.
\]
It follows that $\Phi$ is jointly real analytic in $(t,u,\lambda)$ in
a neighborhood of this point: the measure $\nu_y$ is fixed, and the
integrand extends analytically to a complex neighborhood with uniformly
nonzero denominators. The Jacobian of $(\Phi,\Phi_u)$ with respect
to $(t,u)$ at the edge is triangular with diagonal
$(\Phi_t,\Phi_{uu})$, both nonzero. The analytic implicit function theorem
therefore gives analytic $e(\lambda),u_e(\lambda)$. Uniqueness of the
edge makes these local definitions agree on intersections.

The same nonsingular Jacobian justifies passage from the finite conditional
spectral law to this edge. The empirical law of $YY^\top/n$ and its largest
eigenvalue converge to $\nu_y$ and $b_+$, respectively. On the neighborhood
with denominators bounded away from zero, the empirical inverse-transform
equations and their derivatives converge uniformly to those of $\Phi$.
The solutions of the two empirical equations therefore converge to
$(e,u_e)$, linking the finite support characterization to the limiting
integral equation.

Since $\Phi_t>0$, we can also solve $\Phi(t,u;\lambda)=0$ locally as
$t=\mathcal T(u,\lambda)$, analytically. At $u=u_e(\lambda)$,
\[
 \mathcal T=e,\qquad \mathcal T_u=0,\qquad
 \mathcal T_{uu}=-\Phi_{uu}/\Phi_t>0.
\]
Taylor factorization in the analytic coordinates $u-u_e(\lambda)$ gives
the exact identity
\begin{equation}\label{eq:edge-fold-factor}
 \mathcal T(u,\lambda)-e(\lambda)
 =(u-u_e(\lambda))^2 B(u,\lambda),\qquad
 B(u_e,\lambda)=-\frac{\Phi_{uu}}{2\Phi_t}>0,
\end{equation}
where $B$ is analytic. Choose its positive analytic square root.
The map
$h=(u_e(\lambda)-u)\sqrt{B(u,\lambda)}$
has nonzero $u$ derivative at the edge. Its analytic inverse gives
$\widetilde u(h,\lambda)$ with
\[
 c_x=\biggl(\frac{2\Phi_t}{-\Phi_{uu}}\biggr)^{1/2}>0.
\]
For $h>0$ it is the physical branch: the exterior Stieltjes solution
approaches the first critical point from smaller positive $u$.
Thus $\widetilde u(h,\lambda)=u_0(e(\lambda)+h^2,\lambda)$.

We next transfer this analytic coordinate to the second trace and to
the explicit scalar parameterization. For every $t>e$, the physical
pencil inverse is finite and positive. Its two normalized block traces
are finite, and its effective sample-block resolvent is finite.
For $t\ne1$, passing the identity $F(E_t^{-1}+U)=I$ to the
exterior real limit shows that $\mathcal D=\det(I+UE_t)$ is nonzero.
At $t=1$ this follows directly from $\mathcal D=1+u_0+v_0>0$.
Continuity from $t>1$ shows that $\mathcal D>0$ for all $t>e$.
Hence $w=u_0v_0/\mathcal D>0$, and the smaller quadratic roots in
\eqref{eq:performance-reduction} remain selected: their discriminants
are strictly positive for all $w\ge0$.
In particular, with $\xi_x=tu_0$,
\begin{equation}\label{eq:edge-w-polynomial}
 w=\lambda_x\xi_x^2+(1+\lambda_x-\gamma_x)\xi_x-\gamma_x,
 \qquad
 v_0=\frac{\xi_y(w,\lambda_y)}t.
\end{equation}
These identities hold throughout the exterior branch.

The function $w(t)$ is analytic for $t>e$, positive, and tends to zero
as $t\to\infty$. From $q(w(t),\lambda)=t^2$ one has
$q_w(w(t),\lambda)w'(t)=2t$. Neither factor can vanish.
The large-$t$ branch has $w'(t)<0$, so $w(t)$ increases strictly as
$t$ decreases towards $e$. Formula \eqref{eq:edge-w-polynomial} and
finiteness of $u_e$ give a finite limit $w_e>0$.
The second formula then gives a finite positive $v_e$.
It also proves that the analytic extension
\begin{align*}
 \widetilde w(h,\lambda)
 &=\lambda_x\{(e+h^2)\widetilde u(h,\lambda)\}^2
   +(1+\lambda_x-\gamma_x)(e+h^2)\widetilde u(h,\lambda)-\gamma_x,\\
 \widetilde v(h,\lambda)
 &=\frac{\xi_y(\widetilde w(h,\lambda),\lambda_y)}{e+h^2}
\end{align*}
is the physical second trace for $h\ge0$.
All quantities are analytic because $w_e>0$ and the discriminants
$D_j(w_e)^2$ are strictly positive.
At $h=0$,
\[
 \widetilde w_h=-eD_x(w_e)c_x,\qquad
 c_y=\frac{D_x(w_e)}{D_y(w_e)}c_x>0,
\]
using $\partial_{\xi_x}w=D_x(w)$ and
$\partial_w\xi_y=1/D_y(w)$.

This also verifies the claimed nondegenerate scalar turning point.
Along the curve $t=\mathcal T(u,\lambda)$ at its edge,
$\partial_uw=eD_x(w_e)>0$. Changing coordinates in
\eqref{eq:edge-fold-factor} gives
\[
 t_w(w_e)=0,\qquad
 t_{ww}(w_e)=
 \frac{-\Phi_{uu}}
 {\Phi_t\{eD_x(w_e)\}^2}>0.
\]
Since $q_w<0$ for $0<w<w_e$, this is its first stationary point, and
$q_{ww}(w_e)=2e\,t_{ww}(w_e)>0$. Thus the edge constructed here is
$e=\sqrt{q(w_e)}$ from Proposition~\ref{prop:performance}.

At the edge $\mathcal D_e=u_ev_e/w_e>0$, and $e<1$. Thus
$F_e=E_e(I+U_eE_e)^{-1}$ is finite and invertible.
The analytic extensions of $u_0,v_0$ therefore give analytic extensions
of $F$ and $S_\rho$. Since $t=e+h^2$ has zero $h$ derivative at zero,
differentiating $F^{-1}=E_t^{-1}+U$ gives
$\partial_hF|_{h=0}=F_e\operatorname{diag}(c_x,c_y)F_e=T$.
The diagonal Dyson identities give the same diagonal coefficient for
$S_\rho$, and its off-diagonal coefficient is $\rho T_{12}$.
This proves \eqref{eq:edge-analytic-schur}. Positivity follows from
$T\succ0$ and
$A_\rho=(1-\rho)\operatorname{diag}(T)+\rho T\succ0$.

Finally take a slightly larger compact positive neighborhood of $K$.
All strict inequalities just proved persist locally. A finite cover gives
uniform positive margins for the pole distance, $\Phi_t$, $-\Phi_{uu}$,
$c_x,c_y$, and the least eigenvalue of $A_\rho$, as well as a common
signed-coordinate radius. Analyticity on a still larger local
neighborhood and Taylor's formula give the stated uniform bounds for
each finite collection of mixed derivatives of the remainders.
Differentiating \eqref{eq:edge-analytic-schur} with
$h=\sqrt{x}>0$ gives
$\partial_tS_\rho=A_\rho/(2h)+R_\rho+(h/2)\partial_hR_\rho$.
The bounds give~\eqref{eq:edge-schur-derivative}.
\end{proof}

\subsubsection{The signal root and the coefficient norms}

Conditional on the independent bulk, the two removed columns form a jointly Gaussian pair with correlation $\rho$. Their exterior Schur complement converges to
\begin{equation}\label{eq:performance-Schur}
S_\rho(t)=\begin{pmatrix}
\gamma_x/u_0&-\rho w/(u_0v_0)\\
-\rho w/(u_0v_0)&\gamma_y/v_0
\end{pmatrix}.
\end{equation}
Indeed, the effective sample-block quadratic form has limiting block traces $F$; correlation of the two removed columns multiplies its off-diagonal trace by $\rho$. Bounded exterior resolvents imply that the conditional variances of the quadratic forms are of order $n^{-1}$. Its determinant is
\begin{equation}\label{eq:performance-Schur-det}
\det S_\rho(t)=\frac{\gamma_x\gamma_y}{u_0v_0}
\biggl(1-\frac{r}{r_c(w)}\biggr),\qquad
r_c(w)=\frac{\gamma_x\gamma_yu_0v_0}{w^2}.
\end{equation}
Substitution of \eqref{eq:performance-reduction} gives the expression in \eqref{eq:performance-functions}. Since
\begin{equation}\label{eq:performance-Rw}
R_w=\frac1{1+w}-\frac1w+
\frac{z_{x,w}}{1-z_x}+\frac{z_{y,w}}{1-z_y}<0,
\qquad z_{j,w}=-\frac{\lambda_j}{D_j},
\end{equation}
the determinant changes sign at most once on the physical interval. Both Schur diagonal entries are positive. If $r\le r_c(w_e)$, there is no root above the noise edge. If $r>r_c(w_e)$, the unique root above the edge is $s=\sqrt{q(w_s)}$, where $w_s$ solves \eqref{eq:performance-outlier}. Symmetric block elimination preserves inertia, the numbers of positive, negative, and zero eigenvalues. Since the noise block is positive definite above its edge, the Schur complement counts the full roots above $t$. Together with exterior concentration and bulk spectral convergence, this gives $s_n\toP s$ and shows that the second sample root converges to $e$.

The derivatives in Proposition~\ref{prop:performance} are
\begin{equation}\label{eq:performance-derivatives}
\begin{aligned}
z_{j,\lambda_j}&=\frac12\biggl(1-\frac{A_j+2w}{D_j}\biggr),\\
L_w&=\frac{1+z_{x,w}}{k_x}+\frac{1+z_{y,w}}{k_y}
-\frac1w-\frac1{1+w},\qquad
L_{\lambda_j}=\frac{z_{j,\lambda_j}}{k_j},\\
R_{\lambda_j}&=\frac{z_{j,\lambda_j}}{1-z_j}.
\end{aligned}
\end{equation}
When the limiting leading root lies above the noise edge, differentiation of $R(w_s,\lambda)=\log r$ gives
$\partial_{\lambda_j}w_s=-R_{\lambda_j}/R_w$.
At a simple leading root, differentiating $Cw_1=s_nB_\lambda w_1$ with
$w_1^\top B_\lambda w_1=1$ recovers the generalized Hellmann--Feynman identity \eqref{eq:performance-slope-motivation},
\[
\|\widehat a\|^2=-\partial_{\lambda_x}\log s_n,
\qquad \|\widehat b\|^2=-\partial_{\lambda_y}\log s_n.
\]
The chain rule for $\log s=L/2$ now yields the variances in \eqref{eq:performance-moments}.
At the edge, $L_w=0$ gives the variances in \eqref{eq:performance-edge-moments}. Below we justify the passage to limiting derivatives, including at transitions, by convexity.

\subsubsection{The population cross-covariance}

Suppose first that $s>e$. Let $h$ be a Euclidean unit null vector of $S_\rho(s)$ with $h_1h_2>0$.
When the leading sample root $s_n$ is simple and separated from the noise roots,
the signal block of $(tB_\lambda-C)^{-1}$ has a pole at $s_n$.
Its residue converges to that of $S_\rho(t)^{-1}$ at the limiting root $s$. Specifically,
\begin{equation}\label{eq:performance-residue}
\binom{\widehat a^\top u_\star}{\widehat b^\top v_\star}
\begin{pmatrix}\widehat a^\top u_\star&\widehat b^\top v_\star\end{pmatrix}
\toP\frac{hh^\top}{h^\top S_{\rho,t}(s)h}.
\end{equation}
Indeed, $w_1^\top B_\lambda w_1=1$, so the full inverse has residue $w_1w_1^\top$ at $s_n$. Its signal block gives the left side of \eqref{eq:performance-residue}. On a small circle around $s$ outside the noise spectrum, the signal block of the inverse converges uniformly in probability to $S_\rho(t)^{-1}$ by exterior resolvent convergence. With probability tending to one, $s_n$ is the only pole inside the circle. Integrating around this circle gives the claimed convergence of residues.

Write $a_0=\gamma_x/u_0$ and $b_0=\gamma_y/v_0$ for the diagonal entries of \eqref{eq:performance-Schur}. At the root,
\[
h_1h_2=\frac{\sqrt{a_0b_0}}{a_0+b_0},\qquad
h^\top S_{\rho,w}h=\frac{\partial_w\det S_\rho}{a_0+b_0},\qquad
\partial_w\det S_\rho=a_0b_0R_w.
\]
Also $\sqrt{a_0b_0}=\rho w/(u_0v_0)$ and $t_w=sL_w/2$. Multiplying the off-diagonal residue by $\rho$ gives
\[
c=\frac{\rho\sqrt{a_0b_0}\,t_w}{a_0b_0R_w}
=\frac{u_0v_0s}{2w}\,\frac{L_w}{R_w},
\]
as asserted.

When the leading root is at the noise edge, there is no isolated pole
whose residue we can take. Positivity of the exterior resolvent supplies
the required bound instead. For any $t>s_n$ and any selected leading
generalized unit vector $w_1$,
\begin{equation}\label{eq:performance-projection-bound}
w_1w_1^\top\preceq(t-s_n)(tB_\lambda-C)^{-1}.
\end{equation}
Taking the two signal coordinates and then the limit bounds their total
squared magnitude by $(t-s)\tr S_\rho(t)^{-1}$. If $S_\rho(e)$ is positive
definite, this tends to zero as $t\downarrow e$. If it has a zero eigenvalue,
Lemma~\ref{lem:analytic-edge} gives
$S_\rho(e+\epsilon)\succeq b_K\sqrt{\epsilon}I$ for some $b_K>0$, so
$\|S_\rho(e+\epsilon)^{-1}\|=O(\epsilon^{-1/2})$.
Thus the same conclusion holds. Both signal coefficients vanish and
$c=0$ at and below the transition.

\subsubsection{Continuity, derivatives, and uniformity}

Fix a compact positive penalty set and a slightly larger compact
neighborhood. By Lemma~\ref{lem:analytic-edge}, the analytic extension in
\eqref{eq:edge-analytic-schur} has the expansion
\[
 \widetilde S_\rho(h,\lambda)
 =S_\rho(e(\lambda),\lambda)+A_\rho(\lambda)h
  +h^2R_\rho(h,\lambda),\qquad A_\rho\succ0.
\]
The remainder and its derivatives are uniformly bounded. At a transition, $S_\rho(e)$ has one zero eigenvalue and a strictly
positive other eigenvalue. The smaller eigenvalue
$\mu(h,\lambda)$ of this analytic two-by-two matrix is therefore
jointly analytic near that point. If $b$ is a unit vector in the
edge null space, then
$\partial_h\mu(0,\lambda)=b^\top A_\rho b>0$.
The analytic implicit function theorem gives a signed analytic root
$\widetilde h(\lambda)$ of $\mu(h,\lambda)=0$.
For $\widetilde h>0$, it corresponds to the unique exterior outlier;
for $\widetilde h\le0$, the edge Schur complement is positive
semidefinite and no exterior outlier exists. Consequently,
\begin{equation}\label{eq:performance-smooth-join}
s(\lambda)=e(\lambda)+\{\max(\widetilde h(\lambda),0)\}^2.
\end{equation}
The right side is continuously differentiable across the transition.
Away from transitions, either the analytic bulk edge or a simple
exterior Schur zero applies. Hence $\log s$ is continuously
differentiable throughout the positive penalty quadrant.

Sample roots are locally uniformly Lipschitz in the penalties on the event
that sample covariance norms are bounded. Pointwise convergence and finite
nets therefore give local uniform convergence of $s_n$ to $s$. Moreover,
$f_n=\log s_n$ is convex: it is a supremum over coefficient pairs of the
logarithm of a positive cross-covariance minus one half of each log affine
ridge variance. Each maximizing pair contributes a subgradient, the
slope of an affine function supporting $f_n$ from below:
$(-\|\widehat a\|^2,-\|\widehat b\|^2)$. This holds even at a tie, since
the pair's log objective is convex and touches $f_n$ from below at that penalty pair.

The continuously differentiable limit $f=\log s$ now determines all these
supporting slopes \citep[Lemma 3.10]{seijo2011nonparametric}. To see the
implication in probability, let $e_x,e_y$ be the coordinate unit vectors
in the penalty plane. For every subgradient $v\in\partial f_n(\lambda)$,
convexity gives
\[
 \frac{f_n(\lambda)-f_n(\lambda-he_j)}h
 \le v_j\le
 \frac{f_n(\lambda+he_j)-f_n(\lambda)}h,
 \qquad j\in\{x,y\}.
\]
Choose $h>0$ small enough that these points lie in the larger compact
neighborhood. For fixed $h$, uniform convergence controls both difference
quotients in probability. Letting $h\downarrow0$ then gives uniform
convergence to $\partial_{\lambda_j}f$, by continuity of the derivative.
Thus $\|\widehat a\|^2$ and $\|\widehat b\|^2$ converge uniformly in probability
to the variances $\alpha_x$ and $\alpha_y$ in
\eqref{eq:performance-moments}--\eqref{eq:performance-edge-moments} for every choice of maximizing pair.
The limiting variances are uniformly positive on compact penalty regions,
since each block has ridge energy $1/2$ and the sample covariance norms are bounded.

On any region where $s-e$ is bounded away from zero, we establish uniformity
of the exterior resolvent convergence and the residue calculation by covering
the region with a finite net. For the remaining region write $g=s-e$ and take
$0<\delta<h_0^2$. By the definition of the full limiting root,
$S_\rho(e+g,\lambda)\succeq0$, including when $g=0$.
For every $\lambda$ in the compact set with $g(\lambda)\le\delta/2$,
the differentiated expansion \eqref{eq:edge-schur-derivative} gives
\begin{equation}\label{eq:performance-uniform-weak-gap}
 S_\rho(e+\delta,\lambda)
 \succeq 2a_K(\sqrt{\delta}-\sqrt g)I
 \succeq b_K\sqrt{\delta}I.
\end{equation}
Here $b_K=2a_K(1-1/\sqrt{2})>0$. Integration from zero is valid when $g=0$, since $x^{-1/2}$ is
integrable and the Schur matrix is continuous at the edge.
For each fixed $\delta$, uniform root convergence ensures
$e(\lambda)+\delta>s_n(\lambda)$ on this set with probability tending
to one. Uniform exterior Schur convergence transfers
\eqref{eq:performance-uniform-weak-gap} to the sample Schur matrix.
Applying \eqref{eq:performance-projection-bound} at $t=e(\lambda)+\delta$
then bounds the total squared magnitude of the two signal coefficients
by $C\sqrt\delta+o_P(1)$ uniformly on the set. Here and below the
$o_P(1)$ term is for fixed $\delta$.
Both score variances are bounded below, so
$Q_n\le C\delta+o_P(1)$ there.
The deterministic cross-moment formula is continuous at a transition:
$L_w\to0$, whereas $R_w<0$ and all other factors in
\eqref{eq:performance-moments} have finite limits.
Join the separated and small-gap regions, first taking $n\to\infty$
and then $\delta\downarrow0$. This proves uniform convergence of the
cross-covariance and of $Q_n$ for known means.

For sample centering, use the exact Gaussian contrast identities in
\eqref{eq:centering-exact}. Put $m=n-1$ and $c_n=m/n$. The centered fit
at $\lambda$ has the same roots and squared population correlation as
the fit to $m$ independent contrasts at $\lambda/c_n$, while its population
score covariance is $c_n^{-1}$ times that of the contrast fit.
The sets $K/c_n$ lie in a common compact positive neighborhood for all
large $n$. Uniform convergence there, continuity of the limits, and
$c_n\to1$ give the same conclusions for centered data. This completes
the proof of Proposition~\ref{prop:performance}.

\subsubsection{A covariance identity}

There is a second useful form of the limit. Define
\[
A_*=I+\operatorname{diag}(u_0,v_0)E_s,\qquad
V_*=\begin{pmatrix}1/2-\lambda_x\alpha_x&s/2\\s/2&1/2-\lambda_y\alpha_y\end{pmatrix}.
\]
Substituting the derivatives in \eqref{eq:performance-Rw}--\eqref{eq:performance-derivatives} into the moment formulas gives
\begin{equation}\label{eq:performance-covariance-identity}
A_*V_*A_*^\top=\begin{pmatrix}\alpha_x&c\\c&\alpha_y\end{pmatrix}.
\end{equation}
This identity connects the population calculation to the trace correction
in Section~\ref{sec:estimator}.

\section{Proofs and additional results for Section~\ref{sec:tuning}}\label{app:section6}

We first prove Theorem~\ref{thm:general}, which establishes uniform
consistency under a separated leading sample root. We then verify the
separation condition in the two examples summarized in
Section~\ref{sec:separation-examples}. The tuning consequence,
Corollary~\ref{cor:tuning}, is proved in the main text.

\subsection{Proof of Theorem~\ref{thm:general}}\label{app:separated}

We prove Theorem~\ref{thm:general} in the four steps outlined in
Section~\ref{sec:tuning}. Separation first makes
the fitted directions stable when one observation is removed. This
stability lets the exact deletion identity replace refitting by a
two-dimensional inverse. Third, a leave-two-out argument shows that
the pooled deleted scores estimate the covariance of the full fitted
pair. Finally, uniformity over the penalties follows from a finite covering
argument. Constants depend only on the fixed bounds in the theorem.
Initially the means are known and all deleted covariance matrices keep
the full divisor $n$.

\subsubsection{Deleted roots and directions}

Write the known-mean joint data as $Z=W\Sigma^{1/2}$, where $W$ has
independent standard Gaussian entries. Write $z_i=(x_i,y_i)$
for its $i$th observation, after subtracting the known means. A finite net on each unit
sphere (a collection of points within a fixed distance of every unit
vector), together with scalar Gaussian tails, gives $\|W\|\le C_D\sqrt n$ with
probability tending to one when $p+q\le Dn$. Thus, on such an event,
\begin{equation}\label{eq:opbounds}
\|S\|\le C_S,\qquad \ell I\preceq B_\lambda\preceq C_B I,
\end{equation}
uniformly over the penalty set, where $S$ is the joint sample covariance and $C_B=C_S+L$ with $C_S=MC_D^2$.
This is the usual net argument for Gaussian matrix norms; see
\citet[Sections 4.2--4.4]{vershynin2026high}.
Ridge roots belong to $[-1,1]$. Recall that $w_1=(\widehat a,\widehat b)$
is normalized by $w_1^\top B_\lambda w_1=1$,
and $U_i$ is the two-column matrix describing deletion of row $i$ in
Section~\ref{sec:estimator}. Conditional on the full joint Gram matrix
$Z^\top Z$, the Gaussian sample has a uniformly distributed row
orientation. Eigenvectors chosen as functions of this Gram matrix
therefore have scores to which spherical concentration applies.
For $h_i=U_i^\top w_1$,
\begin{equation}\label{eq:score-bound}
\max_i\|h_i\|=O_P(\sqrt{\log n/n}).
\end{equation}
The concentration argument also supplies the bounds on quadratic forms used
below. If $v$ is uniform on the unit sphere in $\mathbb R^n$ and $T$ is
deterministic and symmetric, then
\[
 \mathbb E(v^\top Tv)=\frac{\tr T}{n},\qquad
 \operatorname{Var}(v^\top Tv)
 =\frac{2\{\tr(T^2)-(\tr T)^2/n\}}{n(n+2)}.
\]
When $\|T\|\le C_T$, writing $v=\xi/\|\xi\|$ for a standard Gaussian
vector and applying the inequality for quadratic forms due to
\citet[Theorem 1.1]{rudelson2013hanson} to
$T-(\tr T/n)I$ gives, with constants depending only on $C_T$,
\begin{equation}\label{eq:spherical-concentration}
 \Pr\{|v^\top Tv-\tr T/n|>t\}\le C_1e^{-c_1nt^2},
 \qquad 0<t\le C_T.
\end{equation}
Concentration of $\|\xi\|^2$ controls the denominator. After conditioning
on the joint Gram matrix, fix a representative of its row-rotation orbit.
The matrix in each quadratic form is then distributed as $OTO^\top$, with $T$
fixed by that representative and $O$ Haar orthogonal, meaning uniformly
distributed on the orthogonal group. Its diagonal entries
have the displayed spherical law. Thus the inequality is used conditionally;
no independence between the original data and its fitted directions is asserted.
The score bound follows from the analogous linear spherical bound.
It holds for the top two eigenvectors. The fit computed without row
$i$ is independent of that row, so conditional Gaussian tails give the
analogous bound for its omitted scores. Union bounds permit all single
and double deletions needed below. Singular joint covariance causes no
problem, since left row-rotation invariance still holds.

Write $(C_i,B_i)=(C-U_iJU_i^\top,B_\lambda-U_iU_i^\top)$ and denote its two largest roots by $t_{1i}$ and $t_{2i}$. Thus $t_{1i}=t_i$ in the notation of Section~\ref{sec:loo-identity}. For a nonzero vector $v$, let $\mathcal R(v)$ and $\mathcal R_i(v)$ be its full and deleted generalized Rayleigh quotients. The exact identity
\[
 \mathcal R_i(v)-\mathcal R(v)
 =\frac{v^\top U_iE_{\mathcal R(v)}U_i^\top v}{v^\top B_iv}
\]
shows that the difference is small on the relevant subspaces even though
the deletion is indefinite. On either the full or deleted top-two
eigenspace, the removed quadratic forms are $O_P(\log n/n)$ by
\eqref{eq:score-bound}. Use the full leading $j$-dimensional space as a
candidate in the deleted max--min problem, and then the deleted space as
a candidate in the full problem, for $j=1,2$. These two comparisons give
\begin{equation}\label{eq:deleted-roots}
\max_i\max_{j=1,2}|t_{ji}-d_j|=O_P(\log n/n).
\end{equation}
Thus the full gap implies a deleted gap. We need no separate assumption on the fits after deletion.
The generalized spectrum is symmetric about zero, so $d_2\ge-d_1$
and the full gap gives $s_n\ge g/2$. Equation~\eqref{eq:deleted-roots}
therefore also makes every deleted leading root positive with probability
tending to one. The equal block normalization in
\eqref{eq:normalization} consequently applies to these fits.

Let $w_{-i}$ be a deleted leading vector with $w_{-i}^\top B_iw_{-i}=1$. Its residual in the full pencil is
\[
(C-t_{1i}B_\lambda)w_{-i}=-U_iE_{t_{1i}}U_i^\top w_{-i}.
\]
The right side has norm $O_P(\sqrt{\log n/n})$ uniformly in $i$.
The gap lets us convert this residual bound into a direction bound:
expand in the full generalized eigenbasis and divide each nonleading
coefficient by its distance from $t_{1i}$. Using
\eqref{eq:deleted-roots} gives
\begin{equation}\label{eq:deleted-vectors}
\max_i\min_{\epsilon=\pm1}\|w_{-i}-\epsilon w_1\|
=O_P(\sqrt{\log n/n}).
\end{equation}
Here $w_{-i}^\top B_\lambda w_{-i}=1+O_P(\log n/n)$ accounts for normalization. Both coefficient block norms are bounded below by \eqref{eq:normalization} and \eqref{eq:opbounds}. The result also holds after separate Euclidean normalization of each block, and after two deletions.

\subsubsection{Bounds for the correction inverse}

Recall that $R_0$ omits $w_1$ and inverts each remaining difference
$d_k-s_n$. Before replacing the matrices $G_i(s_n)$ by their average
as in Section~\ref{sec:covariance-correction}, we bound the inverse
associated with each observation. Let
$W_-=(w_2,\ldots,w_{p+q})$,
$D_- =\operatorname{diag}(d_2-s_n,\ldots,d_{p+q}-s_n)$,
and $Z_i=W_-^\top U_i$. Then
\[
G_i(s_n)=U_i^\top R_0U_i=Z_i^\top D_-^{-1}Z_i,
\qquad L_i=W_-^\top(C_i-s_nB_i)W_-=D_-+Z_iE_{s_n}Z_i^\top.
\]
We claim that $L_i\preceq-cI$ uniformly with high probability. For $z=W_-v$, its deleted inner product with $w_{-i}$ is $O_P(\sqrt{\log n/n})\|v\|$ by \eqref{eq:deleted-vectors} and \eqref{eq:score-bound}. Expanding $z$ in the deleted eigenbasis, and using $z^\top B_iz\ge c_0\|v\|^2$, gives
\[
z^\top(C_i-s_nB_i)z
\le(t_{2i}-s_n)z^\top B_iz
 +(t_{1i}-t_{2i})|z^\top B_iw_{-i}|^2\le-c\|v\|^2.
\]
The Woodbury identity \citep[Section 1]{hager1989updating} converts the
inverse after deletion into a correction of the original inverse.
It consequently gives the exact bounded inverse
\begin{equation}\label{eq:row-inverse}
(I_2+G_i(s_n)E_{s_n})^{-1}
=I_2-Z_i^\top L_i^{-1}Z_iE_{s_n}.
\end{equation}

Each entry of $G_i(s_n)$ is a diagonal entry of a matrix such as $XR_{0,xx}X^\top/n$ or the symmetric part of $XR_{0,xy}Y^\top/n$. Conditional on the joint Gram matrix, the spherical concentration bound \eqref{eq:spherical-concentration} applies to each of these matrices by row-rotation invariance and the operator norm bounds. For known means, $G_0$ in \eqref{eq:trace-matrix} is the average of the matrices $G_i(s_n)$. A union bound gives
\[
\max_i\|G_i(s_n)-G_0\|=O_P(\sqrt{\log n/n}),
\qquad G_0=n^{-1}\sum_iG_i(s_n).
\]
The inverse perturbation identity and \eqref{eq:row-inverse} show that the trace correction $A_0=(I_2+G_0E_{s_n})^{-1}$ is bounded and approximates the row-specific inverses uniformly.

\subsubsection{Consistency of leave-one-out moments}

By \eqref{eq:opbounds}, \eqref{eq:deleted-vectors}, and $w_1^\top B_\lambda w_1=1$,
$|w_1^\top B_\lambda w_{-i}|$ converges to one in probability uniformly over $i$.
Thus with probability tending to one we can rescale each $w_{-i}$ to a vector $k_i$
with $w_1^\top B_\lambda k_i=1$. Recall that $R(t)$ replaces $d_k-s_n$ by $d_k-t$
in the sum \eqref{eq:reduced-inverse}. The identities in \eqref{eq:loo-correction} give
\begin{equation}\label{eq:exactq}
\begin{aligned}
q_i&=\{I_2+G_i(t_{1i})E_{t_{1i}}\}^{-1}h_i,\\
k_i&=w_1-R(t_{1i})U_iE_{t_{1i}}q_i,\qquad U_i^\top k_i=q_i.
\end{aligned}
\end{equation}
Let $A_i^{\mathrm{del}}$ denote the inverse in \eqref{eq:exactq}.
The gap bounds $R(t)$ and its derivative near $s_n$. Combining
\eqref{eq:deleted-roots}, the inverse bound \eqref{eq:row-inverse},
and concentration of $G_i(s_n)$ around $G_0$ gives
\[
 \max_i\|A_i^{\mathrm{del}}-A_0\|
 =O_P(\sqrt{\log n/n}).
\]
Since $q_i=A_i^{\mathrm{del}}h_i$ and
$\sum_i\|h_i\|^2=\tr V_n=O_P(1)$, it follows that
\[
 \sum_i\|q_i-A_0h_i\|^2
 \le\max_i\|A_i^{\mathrm{del}}-A_0\|^2\,\tr V_n=o_P(1).
\]
Thus summation is controlled by the total squared score norm, rather than
by the number of observations. Cauchy--Schwarz now gives
\begin{equation}\label{eq:pooled-alo}
\sum_iq_iq_i^\top-A_0V_nA_0^\top\toP0.
\end{equation}

It remains to identify the population target of the pooled deleted scores. Write $\delta_i=(a_i,b_i)=(\widehat a_{-i},\widehat b_{-i})$ for the deleted directions, each normalized to Euclidean length one as in Section~\ref{sec:loo-motivation}. Let $\delta_{ij}$ omit both observations. For a generic observation $z=(x,y)$ and direction pair $\delta=(a,b)$, define
\[
f_x(z;\delta)=(a^\top x)^2,\quad
f_y(z;\delta)=(b^\top y)^2,\quad
f_{xy}(z;\delta)=(a^\top x)(b^\top y),
\]
put $\theta_f(\delta)=\mathbb E_z f(z;\delta)$ and
$e_i=f(z_i;\delta_i)-\theta_f(\delta_i)$.
All unit directions here are defined from the retained observations alone, with any fixed unit-vector convention if a coefficient block vanishes. Choose the joint sign of $\delta_{ij}$ to minimize its distance to $\delta_i$. This comparison is measurable without observation $i$, and joint signs do not change any of the three functions. The gap event and \eqref{eq:deleted-vectors} give convergence of this distance to zero in probability. Its deterministic bound then gives convergence in every fixed positive moment, even though no rate is assumed for the probability of the exceptional event.

For two deterministic pairs of unit vectors $\delta=(a,b)$ and $\delta'=(a',b')$, the Gaussian fourth-moment formula and $\|\Sigma\|\le M$ imply
\begin{equation}\label{eq:loo-moment-bound}
\begin{aligned}
\mathbb E_z\bigl[f(z;\delta)^2\bigr]&\le C_M,\\
\mathbb E_z\bigl[|f(z;\delta)-f(z;\delta')|^2\bigr]
&\le C_M\{\|a-a'\|^2+\|b-b'\|^2\}.
\end{aligned}
\end{equation}
For example, the difference of squared $x$ scores is
$\{(a-a')^\top x\}\{(a+a')^\top x\}$, and the difference of cross products is
$\{(a-a')^\top x\}(b^\top y)+(a'^\top x)\{(b-b')^\top y\}$.
These decompositions prove \eqref{eq:loo-moment-bound} directly. The population moments also satisfy
$|\theta_f(\delta)-\theta_f(\delta')|\le C_M(\|a-a'\|+\|b-b'\|)$.
Conditioning on all rows except $i$ therefore gives
\[
\mathbb E\bigl[|f(z_i;\delta_i)-f(z_i;\delta_{ij})|^2\bigr]=o(1),
\qquad \mathbb E|\theta_f(\delta_i)-\theta_f(\delta)|=o(1),
\]
where $\delta$ denotes the full fit with each coefficient block normalized to unit Euclidean norm. The second assertion uses boundedness and convergence in probability of the full/deleted direction distance; it does not require the full fit to be independent of $z_i$.

The remaining obstacle is dependence between different deleted scores.
Removing both rows $i,j$ restores the conditional independence needed
to control their covariance. Define
$e_i^{(ij)}=f(z_i;\delta_{ij})-\theta_f(\delta_{ij})$.
This residual is unchanged by the sign used in the comparison, so its
fitted direction pair depends only on the data with $i,j$ omitted.
The same bounds give $\|e_i-e_i^{(ij)}\|_{L^2}=o(1)$ and uniformly bounded
$L^2$ norms of all these residuals. Conditional on the data with $i,j$
omitted, $e_i^{(ij)}$ and $e_j^{(ij)}$ have mean zero and are independent. Thus
$\mathbb E[e_i^{(ij)}e_j^{(ij)}]=0$.
Adding and subtracting these two residuals and applying Cauchy--Schwarz gives $\mathbb E e_ie_j=o(1)$. The bounds are identical for each distinct pair by row exchangeability. Hence
\[
\mathbb E\Bigl|n^{-1}\sum_ie_i\Bigr|^2\le C/n+o(1).
\]
Thus the pooled leave-one-out moments estimate the population moments of the normalized full fit. To check the normalization explicitly, put
$D_i=\operatorname{diag}(\|k_{i,x}\|,\|k_{i,y}\|)$ and
$D=\operatorname{diag}(\|\widehat a\|,\|\widehat b\|)$.
Up to a common sign, $\sqrt n\,q_i=D_i(a_i^\top x_i,b_i^\top y_i)^\top$.
On the gap event, \eqref{eq:deleted-vectors} and the normalization $w_1^\top B_\lambda k_i=1$ give
$\max_i\|D_i-D\|=o_P(1)$, with bounded $D_i,D$.
Moreover,
$n^{-1}\sum_i\{(a_i^\top x_i)^2+(b_i^\top y_i)^2\}=O_P(1)$,
since each summand has conditional mean at most $2M$. Replacing every $D_i$ by $D$ in the pooled outer products therefore costs $o_P(1)$. The limiting population moment matrix after this multiplication is exactly $M_n$. Consequently
\[
\sum_iq_iq_i^\top-M_n\toP0.
\]
Together with \eqref{eq:pooled-alo}, this proves pointwise covariance consistency. The target variances are at least $m/(2C_B)$ on the event in \eqref{eq:opbounds}, which also gives consistency of the ratio.

\subsubsection{Uniformity and centering}

Let $H=B_\lambda^{-1/2}CB_\lambda^{-1/2}$ and $P$ be its leading orthogonal projector. Positive penalties and bounded sample covariances make $H$ uniformly Lipschitz in the two penalties. The gap gives the same property for $P$, $s_n$, and
\[
R_0=B_\lambda^{-1/2}\{(H-s_nI+P)^{-1}-P\}B_\lambda^{-1/2}.
\]
Normalized traces inherit dimension-independent Lipschitz bounds, since
their trace weights have bounded norm and $(p+q)/n$ is bounded. First take
a fixed finite net of $K$ fine enough that the Lipschitz change in
$I_2+G_0E_{s_n}$ is smaller than half the pointwise lower bound
on its smallest singular value. The bound in \eqref{eq:row-inverse} and
trace concentration give this lower bound at every net point, with
common constants. Inverse perturbation
then bounds $A_0$ uniformly on $K$ and makes it uniformly Lipschitz.
The spectral gap persists in a fixed small neighborhood of $K$ by Weyl's
inequality, so these local comparisons require neither convexity nor
connectedness of $K$. Pairs of points farther apart are handled by the
uniform norm bounds.

Differences of leading rank-one projectors have rank at most two.
Consequently the trace representations of $V_n$ and $M_n$ have the same
dimension-independent Lipschitz bounds. Having established all these
common bounds, take a second fixed net for each desired accuracy level.
Pointwise consistency at its finitely many points and the Lipschitz
bounds imply uniform covariance consistency. Uniformly positive target
variances give the uniform ratio result.

Sample centering admits an exact reduction. Here $m=n-1$ denotes the number of contrasts. Put $c_n=m/n$ and let $O\in\mathbb R^{n\times m}$ have orthonormal columns spanning the orthogonal complement of $\mathbf1_n$. If $Z$ is the joint Gaussian data matrix, then $Z'=O^\top Z$ has $m$ independent zero-mean rows with covariance $\Sigma$, and the centered scatter is $Z'^\top Z'$. Let primes denote known-mean fitting to $Z'$ with divisor $m$ and penalties $\lambda'=\lambda/c_n$. Choose corresponding generalized eigenvectors in the two representations, matching the selected leading direction at a tie. Then
\begin{equation}\label{eq:centering-exact}
 S=c_n S',\quad B_\lambda=c_n B'_{\lambda'},\quad C=c_n C',\quad
d_k=d'_k,\quad w_k=c_n^{-1/2}w'_k.
\end{equation}
In particular, $V_n=V'_m$, $M_n=c_n^{-1}M'_m$, and
$R_{\eta,n}=c_n^{-1}R'_{\eta,m}$. Using $\nu=m$ in the trace correction gives exactly
\begin{equation}\label{eq:centering-correction}
G_{\eta,n}=G'_{\eta,m},\qquad
\widehat M_{\eta,n}=\widehat M'_{\eta,m},\qquad
\widehat Q_{\eta,n}=\widehat Q'_{\eta,m},\quad Q_n=Q'_m.
\end{equation}
The covariance scaling changes the target by a vanishing amount:
$\|M_n-M'_m\|\le |c_n^{-1}-1|M/\ell=O(n^{-1})$.
The preceding proof uses only the common penalty, norm, and gap bounds, so it applies also to the deterministic sets $K/c_n$ and to the sequence of sample sizes $m$. Thus \eqref{eq:centering-correction} proves the centered assertion. It also explains the divisor $n-1$ without assuming independence of the original centered rows. A change in the score intercept does not affect the conditional covariance target.

Finally, where the leading root is separated by at least $g$, the scalar smoothing difference obeys
\[
\biggl|\frac{d-s_n}{(d-s_n)^2+\eta_n^2}-\frac1{d-s_n}\biggr|
\le\frac{\eta_n^2}{g^3}\qquad(d\ne s_n).
\]
Both formulas omit the leading mode. Bounded score weights and
$(p+q)/n=O(1)$ give a uniform $O_P(\eta_n^2/g^3)$ trace error,
proving the smoothed assertion of Theorem~\ref{thm:general}.

\subsection{Examples for Section~\ref{sec:separation-examples}}\label{app:separated-path}

Theorem~\ref{thm:general} requires a separated leading sample root
throughout the penalty search set. We verify this condition first for
identity marginal covariances and then for a family with correlated
marginal covariances. These examples justify the penalty paths used in
Section~\ref{sec:numerics}; they do not provide a general rule for finding
such a search set from observed data.

\subsubsection{Identity marginal covariances}\label{sec:separated-example}

We use population parameters to verify separation along the spherical
penalty path \eqref{eq:numerical-path} in Section~\ref{sec:separated-curve}.

\begin{proposition}[An informative penalty path]\label{prop:separated-path}
Under Assumption~\ref{ass:spherical}, suppose
$(\gamma_x,\gamma_y,\rho)=(1/5,3/5,4/5)$ and let
\begin{equation}\label{eq:separated-path}
 K_{\mathrm{path}}=
 \{(t/5,3t/5):1/10\le t\le3\}.
\end{equation}
There is a constant $g>0$ for which the uniform separation condition
\eqref{eq:uniform-gap} holds on $K_{\mathrm{path}}$.
Thus Theorem~\ref{thm:general} and Corollary~\ref{cor:tuning} apply
to the unsmoothed estimator on this path, with either known means or
sample centering. On a fixed finite grid, the tuning benchmark is the
largest squared population correlation among the fits on that grid.
\end{proposition}

The path scales the penalties in proportion to the aspect ratios and
contains the limiting oracle pair at $t=9/16$. We verify separation
on the full interval using rational interval bounds for the scalar
population equations.

We first give a sufficient condition that can be checked without
computing the noise edge. Use the scalar functions $z_j(w,\lambda)$
and $r_c(w,\lambda)$ in \eqref{eq:performance-scalar}--\eqref{eq:performance-functions}.
The idea is to find a point on the exterior branch that lies beyond
the signal root but before the noise edge. Stability locates the point
before the edge, and the signal equation locates it beyond the root.
Define
\begin{equation}\label{eq:separation-witness-matrix}
 H(w,\lambda)=
 \begin{pmatrix}
 \gamma_x-z_x^2&-\dfrac{w}{1+w}(1-z_x)(1-z_y)\\
 -\dfrac{w}{1+w}(1-z_x)(1-z_y)&\gamma_y-z_y^2
 \end{pmatrix}.
\end{equation}

\begin{lemma}[A population sufficient condition]\label{lem:separation-witness}
Suppose Assumption~\ref{ass:spherical} holds with $0<\rho<1$, and let
$K\subset(0,\infty)^2$ be nonempty and compact. Suppose there is a continuous
$\bar w:K\to(0,\infty)$ such that, for every $\lambda\in K$,
\begin{equation}\label{eq:separation-witness-condition}
 H(\bar w(\lambda),\lambda)\succ0,
 \qquad r_c(\bar w(\lambda),\lambda)<\rho^2.
\end{equation}
Then $Q_\infty(\lambda)>0$ throughout $K$ and
$\min_{\lambda\in K}\{s(\lambda)-e(\lambda)\}>0$.
The uniform separation condition \eqref{eq:uniform-gap} holds with
either known means or sample centering.
\end{lemma}

\begin{proof}
Put $s=\sqrt{q(w,\lambda)}$, $u_0=\xi_x/s$, and $v_0=\xi_y/s$.
The reduction in Appendix~\ref{app:performance} gives
$u_0F_{11}=z_x$, $v_0F_{22}=z_y$, and
\[
 u_0v_0F_{12}^2
 =\frac{w}{1+w}(1-z_x)(1-z_y).
\]
Thus $H=\operatorname{diag}(u_0,v_0)J
\operatorname{diag}(u_0,v_0)$, where $J$ is the stability matrix in
\eqref{eq:performance-stability}.

Fix $\lambda$ and write $\bar w=\bar w(\lambda)$.
The smaller quadratic roots satisfy
$z_j(0)\in(0,\min(1,\gamma_j))$ and
$z_{j,w}=-\lambda_j/D_j<0$.
Positive definiteness at $\bar w$ therefore implies
$-\sqrt{\gamma_j}<z_j(w)<\sqrt{\gamma_j}$ for $0\le w\le\bar w$.
On this interval, the squared off-diagonal entry of $H$, divided by
the product of its diagonal entries, is
\[
 \Bigl(\frac{w}{1+w}\Bigr)^2
 \prod_{j\in\{x,y\}}
 \frac{(1-z_j(w))^2}{\gamma_j-z_j(w)^2}.
\]
It is strictly increasing in $w$, because
\[
 \frac{d}{dz}\log\frac{(1-z)^2}{\gamma_j-z^2}
 =\frac{2(z-\gamma_j)}{(1-z)(\gamma_j-z^2)}<0
 \quad\text{for }-\sqrt{\gamma_j}<z<\min\{1,\gamma_j\}.
\]
Since the ratio is less than one at $\bar w$, $H$ is positive
definite for every $0<w\le\bar w$. The characterization of the
physical branch in Appendix~\ref{app:performance} now gives
$\bar w<w_e$. The function $r_c$ decreases strictly from infinity,
so the second inequality in \eqref{eq:separation-witness-condition}
places the signal root at $w_s<\bar w<w_e$.
Consequently $s(\lambda)>e(\lambda)$.

Continuity and compactness give
$\delta=\min_K\{s(\lambda)-e(\lambda)\}>0$.
Proposition~\ref{prop:performance} gives pointwise convergence
$d_1\toP s$. To locate $d_2$, fix $e<t<s$. The bulk block of
$tB_\lambda-C$ is positive definite with probability tending to one,
while the limiting Schur complement in \eqref{eq:performance-Schur}
has negative determinant by \eqref{eq:performance-Schur-det} and hence one negative eigenvalue.
By the inertia formula for the Schur complement, exactly one
sample root exceeds $t$ with probability tending to one. Bulk spectral convergence bounds $d_2$ from below
by $e-o_P(1)$, so $d_2\toP e$. Both sample roots are uniformly
Lipschitz in the penalties on $K$, on an event where the sample
covariance norms are bounded: the positive penalty lower bound
controls the inverse square roots in $B_\lambda^{-1/2}CB_\lambda^{-1/2}$,
and Weyl's inequality controls each ordered eigenvalue.
Finite nets therefore make both convergences uniform.
It follows that the minimum sample gap exceeds $\delta/2$ with
probability tending to one. The leading root is also uniformly
positive, since the continuous bulk edge is positive on $K$.
Sample centering has the same limits by the residual-contrast
argument already used in Proposition~\ref{prop:performance}.
\end{proof}

\begin{proof}[Proof of Proposition~\ref{prop:separated-path}]
Choose the continuous comparison function
\begin{equation}\label{eq:path-witness}
 \bar w(t)=\frac1{1+3t/5},\qquad 1/10\le t\le3.
\end{equation}
Substitution in the explicit quadratic roots gives the following
uniform bounds:
\begin{equation}\label{eq:path-certified-bounds}
 H_{11}>\frac{16}{100},\qquad
 H_{22}>\frac{39}{100},\qquad
 \det H>\frac7{1000},\qquad
 r_c(\bar w)<\frac{55}{100}<\frac{16}{25}=\rho^2.
\end{equation}
For reproducibility, these are rational interval bounds, obtained as
follows. Partition $[1/10,3]$ into the 290 intervals
$[k/100,(k+1)/100]$, $k=10,\ldots,299$.
Evaluate \eqref{eq:path-witness}, the explicit formulas for $z_x,z_y$,
and \eqref{eq:separation-witness-matrix} by interval arithmetic on
each whole interval. All endpoints are rational except for square
roots. For a nonnegative rational $a$, replace its square root by
\[
 \biggl[\frac{m(a)}{10^{12}},
       \frac{m(a)+1}{10^{12}}\biggr],\qquad
 m(a)=\Bigl\lfloor\sqrt{\bigl\lfloor10^{24}a\bigr\rfloor}\Bigr\rfloor.
\]
Use the lower endpoint for a lower square-root bound and the upper
endpoint for an upper bound. Integer square root and rational
arithmetic make every operation an outward enclosure. Interval
squaring uses zero as its lower endpoint when the interval contains
zero. All division intervals are positive in this calculation.
The resulting enclosures, rounded further outward here, give
$H_{11}>.1696$, $H_{22}>.3957$, $\det H>.0072$, and
$r_c<.5493$, which imply \eqref{eq:path-certified-bounds}.
Lemma~\ref{lem:separation-witness} completes
the proof. Finally $(1-\rho^2)/\rho^2=9/16$, locating the oracle
inside the stated interval.
\end{proof}

\subsubsection{Correlated marginal covariances}\label{app:nonspherical-path}\label{sec:nonspherical-example}

The consistency guarantee extends beyond identity marginal covariances.
The following example verifies its separation assumption without a
formula for the fitted population performance.

For even $d=2m$, define
\begin{equation}\label{eq:nonspherical-transform}
 L_d=\frac1{\sqrt2}
 \begin{pmatrix}I_m&2I_m\\-I_m&2I_m\end{pmatrix},
 \qquad v_d=\mathbf1_d/\sqrt d.
\end{equation}
Let $(z,w)$ be centered Gaussian with identity marginal covariances
and cross-covariance $.9v_pv_q^\top$, and observe
$x=L_pz$, $y=L_qw$. Each marginal has eigenvalues $1$ and $4$
in equal proportions. All observed variables have variance $5/2$;
paired coordinates have covariance $3/2$, hence correlation $.6$.
The departure from spherical covariance therefore persists even
though the variables have the same scale.

\begin{proposition}[A nonspherical separated family]\label{prop:nonspherical-path}
In this model, let $p,q$ be even with $p/n\to1/10$ and
$q/n\to3/10$. The uniform separation condition
\eqref{eq:uniform-gap} holds with $g=1/200$ on
\begin{equation}\label{eq:nonspherical-path}
 K_{\mathrm{corr}}=\{(t/10,3t/10):1/50\le t\le1\}.
\end{equation}
Thus Theorem~\ref{thm:general} and Corollary~\ref{cor:tuning} apply
to the unsmoothed estimator on this path, with either known means or
sample centering.
\end{proposition}

The proof uses two elementary comparisons. The population canonical
directions $L_p^{-\top}v_p$ and $L_q^{-\top}v_q$ have score variance
one and squared Euclidean norm $5/8$. Evaluating the ridge objective
at this fixed pair gives, up to an $o_P(1)$ error, a lower bound
on the leading root that exceeds $.8$ uniformly on the path. The second ridge root is bounded above by
the largest ordinary CCA root after the one signal coordinate is
removed in a latent basis. The remaining views are independent,
and their largest ordinary sample canonical correlation converges to a
value below $.79$, by the null CCA limit \citep{bao2019canonical}.
The following lemma formalizes this comparison.

\begin{lemma}[A strong-signal sufficient condition]\label{lem:nonspherical-gap}
Suppose independent observations have a common Gaussian distribution with positive definite
marginal covariances, and exactly one nonzero population canonical
correlation $\rho\in(0,1)$. Let $a_\star,b_\star$ have population
score variances one, positive cross-covariance $\rho$, and
$\|a_\star\|^2\to h_x$, $\|b_\star\|^2\to h_y$ for finite $h_x,h_y$.
Suppose $p/n\to\gamma_x>0$, $q/n\to\gamma_y>0$, and
$\gamma_x+\gamma_y<1$. For a nonempty compact positive penalty
set $K$ with $\lambda_x\le c_x$, $\lambda_y\le c_y$, put
\begin{equation}\label{eq:nonspherical-bounds}
 b_0=\frac{\rho}{\sqrt{(1+c_xh_x)(1+c_yh_y)}},\qquad
 e_0=\sqrt{\gamma_x(1-\gamma_y)}+
     \sqrt{\gamma_y(1-\gamma_x)}.
\end{equation}
If $b_0>e_0$, condition~\eqref{eq:uniform-gap} holds for every
fixed $0<g<b_0-e_0$, with known means or sample centering.
\end{lemma}

\begin{proof}
First evaluate the ridge objective at the population directions:
\[
 d_1(\lambda)\ge
 \frac{|a_\star^\top S_{xy}b_\star|}
 {\sqrt{a_\star^\top S_{xx}a_\star+
                 \lambda_x\|a_\star\|^2}
  \,\sqrt{b_\star^\top S_{yy}b_\star+
                 \lambda_y\|b_\star\|^2}}.
\]
The two projected scores form a bivariate Gaussian sample with
variances one and correlation $\rho$. Their three sample moments
therefore converge to $1,1,\rho$, even as the ambient dimensions grow.
Replacing the penalties in the denominator by $c_x,c_y$ gives
$\inf_Kd_1\ge b_0-o_P(1)$. This bound is already uniform; no
covering of the penalty set is needed.

For the upper bound, $S_{xx},S_{yy}$ are invertible almost surely
for all sufficiently large $n$. Write
$T_0=S_{xx}^{-1/2}S_{xy}S_{yy}^{-1/2}$. The ridge cross-covariance
factors as
\[
 T_\lambda=F_x(\lambda_x)T_0F_y(\lambda_y),\qquad
 F_j(\lambda_j)=(S_{jj}+\lambda_jI)^{-1/2}S_{jj}^{1/2}.
\]
Both $F_j$ are contractions. The inequality for singular values
$\sigma_2(ATB)\le\|A\|\|B\|\sigma_2(T)$ gives
$d_2(\lambda)\le d_2(0)$ simultaneously for all nonnegative
penalties.

Ordinary CCA is invariant under invertible transformations within
each view. Whiten and rotate the population coordinates so that
the single correlated pair occupies the first coordinate in each
view. Remove the first column of the transformed $X$, writing
$X_-$ for the remaining matrix. Joint Gaussianity implies that
$X_-$ and the entire transformed $Y$ are independent.
Let $P_X,P_-$ project onto their first-view column spaces, and
let $Q_Y$ have orthonormal columns spanning the second-view space.
Adding the omitted column gives $P_X=P_-+vv^\top$ for a unit vector
$v$, almost surely. Thus rank-one interlacing yields
\[
 d_2(0)^2
 =\lambda_2(Q_Y^\top P_XQ_Y)
 \le\lambda_1(Q_Y^\top P_-Q_Y).
\]
The right side is the largest squared canonical correlation of
an independent Gaussian pair of dimensions $p-1$ and $q$.
\citet[Theorem~1.5]{bao2019canonical} bound this quantity by
$e_0^2+o_P(1)$. In their notation the eigenvalues are squared
correlations. To meet their strict
dimension-ordering convention, interchange the views when necessary.
If the dimensions coincide, first append an independent Gaussian
column to one view; enlarging its column space can only increase
the largest canonical correlation. Adding or removing one column
does not change the limiting aspect ratios.
Consequently $\sup_Kd_2\le e_0+o_P(1)$.

For sample centering, express the data in an orthonormal basis
of the subspace perpendicular to the constant vector. The $n-1$
contrast rows are independent Gaussian observations with the same
covariance. The covariance divisor $n$ introduces a common factor
$(n-1)/n$, which leaves ordinary CCA roots unchanged and tends to
one in the lower bound obtained from the population directions. The
limiting aspect ratios also remain unchanged.

Combining the two bounds gives
$\inf_K(d_1-d_2)\ge b_0-e_0-o_P(1)$ and
$\inf_Kd_1\ge b_0-o_P(1)$. These imply the claim.
\end{proof}

\begin{proof}[Proof of Proposition~\ref{prop:nonspherical-path}]
From the transformation in \eqref{eq:nonspherical-transform}, the directions
$a_\star=L_p^{-\top}v_p$ and $b_\star=L_q^{-\top}v_q$ have
score variances one and squared norms $h_x=h_y=5/8$.
The largest penalties on the path \eqref{eq:nonspherical-path} are $c_x=1/10$ and $c_y=3/10$.
In \eqref{eq:nonspherical-bounds},
\[
 b_0^2=\frac{(9/10)^2}{(17/16)(19/16)}
       =\frac{5184}{8075}>\frac{16}{25},\qquad
 e_0=\frac{\sqrt7+3\sqrt3}{10}
       <\frac{157}{200}<\frac{79}{100}.
\]
The radical bound follows from $\sqrt7<53/20$ and
$\sqrt3<26/15$, each verified by squaring.
Hence $b_0-e_0>1/100$, and Lemma~\ref{lem:nonspherical-gap}
applies with $g=1/200$.
The remaining assumptions for consistency hold because the marginal
eigenvalues lie in $[1,4]$, the joint covariance norm is at most
$4(1+\rho)=38/5$, and the penalty set lies in
$[1/500,3/10]^2$.
\end{proof}

The condition in Lemma~\ref{lem:nonspherical-gap} is sufficient but
need not be sharp. The restriction $\gamma_x+\gamma_y<1$ permits the
comparison with ordinary CCA. Theorem~\ref{thm:general} does not require
this restriction. The conservative bound $1/200$ neither identifies
the exact limiting gap nor gives a probability guarantee at a fixed
sample size.
\section{Proofs and additional results for Section~\ref{sec:stabilization}}\label{app:section7}

Appendix~\ref{app:smoothed-edge} provides trace bounds at the noise edge,
and Appendix~\ref{app:uniform} uses them to prove
Theorem~\ref{thm:uniform}. Appendix~\ref{app:smoothing-bias} studies
bandwidth choice. Appendix~\ref{app:spectral-assessment} applies the
consistency result to another spectral estimator. The proof of
Corollary~\ref{cor:adaptive}, which combines consistency with oracle
optimality, is given in the main text.

\subsection{Auxiliary results for the proof of Theorem~\ref{thm:uniform}}
\label{app:smoothed-edge}

This section supplies the smoothed trace bounds used in the proof of
Theorem~\ref{thm:uniform} in Appendix~\ref{app:uniform}.
We first establish a deterministic truncation lemma, verify its
hypotheses for the Gaussian noise model, and then allow a random
evaluation point and restore the signal columns.

Smoothing removes the need to bound the distance between adjacent sample
roots. To see this, we separate the trace into roots close to the noise
edge and roots farther away. Near the edge,
the absolute spectral weights in \eqref{eq:smooth-resolvent} are bounded
by $1/(2\eta_n)$, and the square-root decay of the spectral density
limits how many roots contribute. Away from the edge,
ordinary resolvent convergence suffices. The needed counting estimate
and confinement of the largest noise root follow from the covariance
results of \citet{fan2022tracy}, after the conditional reduction below.

\subsubsection{A deterministic truncation lemma}\label{app:sm-noise-model}

For independent standard Gaussian data matrices
$X\in\mathbb R^{n\times p}$ and $Y\in\mathbb R^{n\times q}$, form covariance
blocks with divisor $n$ and let
\[
 B=\operatorname{diag}(S_{xx}+\lambda_xI,S_{yy}+\lambda_yI),
 \qquad C=\begin{pmatrix}0&S_{xy}\\S_{yx}&0\end{pmatrix}.
\]
Write $Cw_k=d_kBw_k$, $w_j^\top Bw_k=\mathbf1\{j=k\}$, and
$s_n^{\mathrm{noise}}=d_1\ge d_2\ge\cdots$. We use $s_n^{\mathrm{noise}}$ here for the largest sample root of
the noise pencil and $t$ for a possibly random evaluation point.
For $w_k=(a_k,b_k)$ define
\begin{equation}
 V^{(k)}=\begin{pmatrix}
 a_k^\top S_{xx}a_k&a_k^\top S_{xy}b_k\\
 b_k^\top S_{yx}a_k&b_k^\top S_{yy}b_k
 \end{pmatrix}\succeq0,
 \qquad \operatorname{tr}V^{(k)}\le1.
 \label{eq:sm-mode-weight}
\end{equation}
The inequality follows from the generalized normalization. For $t\ge s_n^{\mathrm{noise}}$,
define the smoothed trace of the noise pencil with divisor $n$ by
\begin{equation}
 G_{\eta_n,n}^{\mathrm{noise}}(t)=-\frac1n\sum_k
 \frac{t-d_k}{(t-d_k)^2+\eta_n^2}V^{(k)}.
 \label{eq:sm-trace}
\end{equation}
The sum includes negative and zero roots and every basis vector of a tied leading eigenspace.
For the same weights and evaluation point, using the trace divisor $\nu$ in
\eqref{eq:trace-matrix} multiplies \eqref{eq:sm-trace} by $n/\nu$.
The sample covariances retain divisor $n$.

\begin{lemma}[Direct edge truncation]
\label{lem:smoothed-edge-tail}
Suppose $\eta_n\to0$ and, on events with probability tending to one,
there is a center $e_n$ such that
\begin{equation}
 |s_n^{\mathrm{noise}}-e_n|\le\eta_n,
 \qquad
 N_n(R)\coloneqq \#\{k:|d_k-e_n|\le R\}
 \le CnR^{3/2}+n^\varepsilon
 \label{eq:sm-count-assumption}
\end{equation}
for a grid of radii with bounded ratios from $\eta_n$ to a fixed $R_0>0$.
Assume $n^{\varepsilon-1}/\eta_n\to0$. For each fixed
$0<\tau<R_0/8$, on those events and for all sufficiently large $n$,
\begin{equation}
 \sup_{t\ge s_n^{\mathrm{noise}}}\biggl\|
 \frac1n\sum_{0\le s_n^{\mathrm{noise}}-d_k\le\tau}
 \frac{t-d_k}{(t-d_k)^2+\eta_n^2}V^{(k)}
 \biggr\|
 \le C_1\sqrt\tau+C_2\frac{n^{\varepsilon-1}}{\eta_n}.
 \label{eq:sm-tail}
\end{equation}
The constants do not depend on $t,n,\tau$.
\end{lemma}

\begin{proof}
Put $\Delta_k=s_n^{\mathrm{noise}}-d_k\ge0$. Simultaneously for every $t\ge s_n^{\mathrm{noise}}$,
\[
 0\le\frac{t-d_k}{(t-d_k)^2+\eta_n^2}\le\frac1{2\eta_n},
 \qquad
 \frac{t-d_k}{(t-d_k)^2+\eta_n^2}\le\frac1{\Delta_k}
 \quad(\Delta_k>0).
\]
For a radius between grid points, round up to the next grid point.
Since $N_n$ is nondecreasing and the ratios of consecutive radii are
bounded, \eqref{eq:sm-count-assumption} still holds after increasing $C$.
The group $\Delta_k\le\eta_n$ has at most
$Cn(2\eta_n)^{3/2}+n^\varepsilon$ elements. Its normalized contribution
is bounded by $C\sqrt{\eta_n}+n^{\varepsilon-1}/(2\eta_n)$.
On the annulus $2^j\eta_n<\Delta_k\le2^{j+1}\eta_n$, the weight is at
most $(2^j\eta_n)^{-1}$ and the count is at most
$Cn(2^{j+2}\eta_n)^{3/2}+n^\varepsilon$. Thus its contribution is bounded by
\[
 C(2^j\eta_n)^{1/2}
 +\frac{n^{\varepsilon-1}}{2^j\eta_n}.
\]
Summing up to the final annulus intersecting $[0,\tau]$ gives
\eqref{eq:sm-tail}; both sums are geometric. Positive semidefiniteness in
\eqref{eq:sm-mode-weight} bounds the norm of the matrix sum by its trace.
The innermost group contains every leading mode, so simplicity is not needed.
\end{proof}

\subsubsection{Verification of the edge hypotheses}

Suppose $p/n\to\gamma_x\in(0,\infty)$ and
$q/n\to\gamma_y\in(0,\infty)$, and allow any deterministic penalties
$\lambda_n\to\lambda\in(0,\infty)^2$. We first treat known means.
Condition on $Y$ and set
\[
 P_y=Y(Y^\top Y+n\lambda_yI)^{-1}Y^\top.
\]
Let $h_1,\ldots,h_n$ be the eigenvalues of $P_y$, counted with multiplicity. For $t>0$, the Schur complement of the $y$ block of $tB-C$ is
\begin{equation}
 H_n(t)=t\lambda_xI+\frac1nX^\top(tI-P_y/t)X.
 \label{eq:sm-signed-schur}
\end{equation}
On an event of probability tending to one, uniformly near a fixed positive
$t$, Gaussian sample-norm bounds give
\begin{equation}
 \lambda_xI\preceq H_n'(t)
 =\lambda_xI+\frac1nX^\top(I+P_y/t^2)X\preceq C_H I.
 \label{eq:sm-monotonicity}
\end{equation}
Conditional rotation diagonalizes $P_y$ while leaving $X$ independent
standard Gaussian. Thus \eqref{eq:sm-signed-schur} is a signed sample
covariance matrix plus a scalar shift. Here ``signed'' means that the
diagonal weights $t-h_j/t$ may be negative; the matrix remains symmetric
but need not be positive semidefinite.

Put $\gamma_{x,n}=p/n$, $r_j(t)=t-h_j/t$, and define
\[
 z_{n,t}(u)=-\frac{\gamma_{x,n}}u+
 \frac1n\sum_{j=1}^n\frac{r_j(t)}{1+ur_j(t)}.
\]
For $t<\sqrt{\max_jh_j}$, its first positive critical point $u_n(t)$
before the first positive pole (from a negative weight) is determined by
\begin{equation}
 \frac1n\sum_j\biggl\{\frac{u_nr_j(t)}{1+u_nr_j(t)}\biggr\}^2
 =\gamma_{x,n}.
 \label{eq:sm-scalar-edge}
\end{equation}
The left side starts at zero and diverges at that pole. It increases strictly because its derivative is
\[
 \frac1n\sum_j\frac{2ur_j(t)^2}{(1+ur_j(t))^3}>0.
\]
At the critical point $z_{n,t}''<0$. This nonzero curvature, together
with separation from the poles, is the regular-edge condition that
produces square-root density decay. The associated edge is the leftmost
edge of the signed covariance law, reached by its exterior Stieltjes
branch from minus infinity. Its shifted location is
\[
 L_n(t)=t\lambda_x+z_{n,t}(u_n(t)),\qquad
 L_n'(t)=\lambda_x+\frac1n\sum_j
 \frac{1+h_j/t^2}{(1+u_n(t)r_j(t))^2}>\lambda_x.
\]

The limiting law of the $h_j$ is the image of the companion Marchenko--Pastur law
under $x\mapsto x/(x+\lambda_y)$. Its density vanishes as a square root at the upper
endpoint $h_+\in(0,1)$, regardless of any atom at zero. Equation~\eqref{eq:sm-scalar-edge}
is the empirical version of \eqref{eq:performance-conditional-edge}. The limiting integral
diverges at the first positive pole, so the critical point lies strictly before
the pole and has nonzero curvature. At the limiting penalties the shifted edge
is $L(t)=\ell(t,\lambda)$ from Appendix~\ref{app:performance}. As shown there, it is
negative near zero and positive just below $\sqrt{h_+}$. Since
$L'(t)>\lambda_x$ by \eqref{eq:performance-edge-monotonicity}, it has a unique zero $e\in(0,\sqrt{h_+})$.

With sample centering, we compute $L_n(t)$ from the $n-1$ independent
Gaussian contrasts, keeping the divisor $n$ and $\gamma_{x,n}=p/n$.
Thus the sum in $z_{n,t}$ runs over the $n-1$ hat eigenvalues on the
contrast space. Using all $n$ eigenvalues instead would add the zero
hat eigenvalue in the sample mean direction, whose signed weight is $t$.
Its contribution to $z_{n,t}(u)$ is $t/[n(1+ut)]$. On the branch before
the first pole this lies between zero and $t/n$. Maximizing over that
same branch shows that including the mean direction raises the shifted
edge by at most $t/n$.

For either centering convention, let $e_n$ be the zero of the corresponding
$L_n$. Convergence of the empirical law and its largest eigenvalue, together
with the implicit function theorem, gives $e_n\toP e$. The center $e_n$ is
$Y$-measurable.
On a good event, uniformly near this zero, the critical point is bounded
above and below, all denominators are bounded away from zero, the curvature
is nonzero, and $L_n'$ is bounded above and below. These statements hold
along any convergent positive penalty sequence. Keeping $e_n$, rather than
replacing it by $e$, avoids any assumption on the rate of convergence of
the aspect ratios.

We apply the signed-covariance results of \citet{fan2022tracy} with
\begin{equation}
 N=p,\quad M=n,\quad X_{\mathrm{FJ}}=X/\sqrt p,
 \quad T_{\mathrm{FJ}}=\gamma_{x,n}(tI-P_y/t),
 \quad m_*^{\mathrm{FJ}}=u_n(t)/\gamma_{x,n}.
 \label{eq:sm-fj-normalization}
\end{equation}
For sample centering, take $M=n-1$, use the contrast rows of $X$, and
restrict $T_{\mathrm{FJ}}$ to the contrast space.
Their boundedness, moment, dimension, and regular-edge hypotheses follow
from the preceding bounds. Their framework permits signed and zero entries
of $T_{\mathrm{FJ}}$. Uniform constants in their marginal edge theorem
allow us to condition on good $Y$ and then integrate over $Y$.
More explicitly, both $M/N$ and its reciprocal are bounded, the entries
of $X_{\mathrm{FJ}}$ are independent real Gaussians with variance $1/N$,
and $\|T_{\mathrm{FJ}}\|$ is bounded. The critical point and curvature
are bounded away from zero and infinity. For every nonzero population
eigenvalue, the distance to its pole is
\[
 \biggl|m_*^{\mathrm{FJ}}+
       \frac1{\gamma_{x,n}r_j(t)}\biggr|
 =\frac{|1+u_n(t)r_j(t)|}{\gamma_{x,n}|r_j(t)|},
\]
which is bounded below. Small or zero $r_j(t)$ create no nearby pole.
These verify the regularity conditions in their Definition~2.5 with
common constants on the conditional good events. The scalar shift
$t\lambda_x I$ translates the edge and does not alter regularity.

For fixed $M>0$, applying Theorems~2.7 and~2.9(b) of \citet{fan2022tracy}
at $t_\pm=e_n\pm Mn^{-2/3}$ gives
\begin{equation}
 s_n^{\mathrm{noise}}-e_n=O_P(n^{-2/3}).
 \label{eq:sm-confinement}
\end{equation}
Indeed, $\lambda_{\min}(H_n(t_\pm))=L_n(t_\pm)+O_P(n^{-2/3})$ at each point.
Since $L_n(e_n)=0$, the bound $L_n'(t)>\lambda_x$ gives
$\pm L_n(t_\pm)\ge\lambda_x M n^{-2/3}$ on the regularity event.
By \eqref{eq:sm-monotonicity} the smallest eigenvalue increases with $t$,
and $H_n(t)\succeq0$ exactly when $tB-C\succeq0$, or $t\ge s_n^{\mathrm{noise}}$.
Thus opposite signs place $s_n^{\mathrm{noise}}$ between $t_-$ and $t_+$. Taking $n\to\infty$
and then $M\to\infty$ requires only marginal tightness.

Since $e_n\toP e$, \eqref{eq:sm-confinement} gives $s_n^{\mathrm{noise}}\toP e$.
Under independence, Proposition~\ref{prop:performance} gives the noise
edge $\sqrt{q(w_e)}$ as the limit of the same largest root. Thus the
zero of $L$ coincides with the noise edge in Appendix~\ref{app:performance}.

At $t=e_n$ the finite conditional edge of $H_n(e_n)$ is zero under either
convention. If one uses the zero $\tilde e_n$ computed from all $n$ hat
eigenvalues after sample centering, the conditional edge at $\tilde e_n$
lies in $[-\tilde e_n/n,0]$. This discrepancy is $O_P(n^{-1})$, smaller
than the $n^{-2/3}$ scale in \eqref{eq:sm-confinement}.
Let $m_n(z)=p^{-1}\tr(H_n(e_n)-zI)^{-1}$ and let $m_{0,n}$ be its
conditional deterministic approximation. The unshifted covariance
matrix in \eqref{eq:sm-fj-normalization} has left edge
$-e_n\lambda_x<0$; applying its local law at
$-e_n\lambda_x+\mathrm iR$ gives the following bounds for the shifted
resolvent at $\mathrm iR$. We use $A_n\prec B_n$ for
stochastic domination: for every $\epsilon,D>0$, the probability that
$|A_n|>n^\epsilon B_n$ is at most $n^{-D}$ for all sufficiently large
$n$. Proposition 3.3 and the averaged part of Theorem 3.5 of
\citet{fan2022tracy} give
\[
 \operatorname{Im}m_{0,n}(\mathrm{i}R)\le C\sqrt R,
 \qquad |m_n(\mathrm{i}R)-m_{0,n}(\mathrm{i}R)|\prec\frac1{nR},
 \qquad R\ge n^{-1+a},
\]
for any fixed $a>0$, locally at the edge. Such an estimate is called
an averaged local law because it controls
the normalized resolvent trace at imaginary parts tending to zero.
Consequently, for fixed
$\varepsilon>0$, with probability tending to one on a dyadic grid,
\begin{equation}
 \#\bigl\{1\le j\le p:|\lambda_j(H_n(e_n))|\le C_H R\bigr\}
 \le C'nR^{3/2}+n^\varepsilon.
 \label{eq:sm-schur-count}
\end{equation}
Here $\lambda_j(H)$ denotes the $j$th largest eigenvalue of $H$, counted with multiplicity. To obtain \eqref{eq:sm-schur-count}, bound the count by a constant times
$nR\operatorname{Im}m_n(\mathrm{i}C_H R)$. Stochastic domination permits a union
bound over $O(\log n)$ radii.

Every positive generalized root in $[e_n-R,e_n+R]$ is a zero of an
ordered eigenvalue branch of $H_n(t)$. The branches increase strictly
and their multiplicities agree with those of the positive roots.
By \eqref{eq:sm-monotonicity}, each corresponding eigenvalue at $e_n$
lies in $[-C_H R,C_H R]$. Thus \eqref{eq:sm-schur-count} transfers to
\eqref{eq:sm-count-assumption}. A fixed sufficiently small neighborhood
of $e>0$ contains no zero or negative generalized root.

These bounds give the following bandwidth conditions.
\begin{proposition}[Edge truncation for independent Gaussian views]
\label{prop:smoothed-gaussian-edge}
Consider the independent standard Gaussian matrices of
Appendix~\ref{app:sm-noise-model}, with either known means or sample centering.
Suppose $p/n\to\gamma_x$ and $q/n\to\gamma_y$, with
$\gamma_x,\gamma_y\in(0,\infty)$, and let the deterministic penalty pairs
satisfy $\lambda_n\to\lambda\in(0,\infty)^2$.
Let $\eta_n>0$ tend to zero and suppose that for some fixed $a,\varepsilon>0$,
\begin{align*}
 n^{-2/3}&=o(\eta_n),\qquad
 \eta_n\ge n^{-1+a},\\
 n^{\varepsilon-1}/\eta_n&\to0,\qquad
 \log(1/\eta_n)=O(\log n).
\end{align*}
Then there is an $R_0>0$ such that, for each fixed $0<\tau<R_0/8$,
the bound \eqref{eq:sm-tail} holds uniformly over $t\ge s_n^{\mathrm{noise}}$ with probability
tending to one. In particular, the bandwidth condition \eqref{eq:bandwidth}
suffices.
\end{proposition}

\begin{proof}
By \eqref{eq:sm-confinement} and $n^{-2/3}=o(\eta_n)$, we have
$|s_n^{\mathrm{noise}}-e_n|\le\eta_n$ with probability tending to one.
Since $\eta_n\ge n^{-1+a}$ and $\log(1/\eta_n)=O(\log n)$, the dyadic
grid starting at $\eta_n$ lies in the range of \eqref{eq:sm-schur-count}
and has $O(\log n)$ radii up to a sufficiently small fixed $R_0$.
The comparison using \eqref{eq:sm-monotonicity} transfers this count to
\eqref{eq:sm-count-assumption}. Lemma~\ref{lem:smoothed-edge-tail} now
gives \eqref{eq:sm-tail}.

Finally, \eqref{eq:bandwidth} implies $(\log n/n)^{1/4}\le\eta_n<1$
for all sufficiently large $n$. Hence $\log(1/\eta_n)=O(\log n)$,
and we may take $a=1/2$ and $\varepsilon=1/8$.
\end{proof}

For each deterministic penalty sequence as above, the edge argument permits
$\eta_n=cn^{-\alpha}$ with $c>0$ and $0<\alpha<2/3$.
The stronger restriction in Theorem~\ref{thm:uniform} comes from the
concentration argument needed for uniformity over the penalty set.

\subsubsection{A random evaluation center}

Using the weights in \eqref{eq:sm-trace}, define the matrix of measures $\mu_n=n^{-1}\sum_k V^{(k)}\delta_{d_k}$, where $\delta_a$ denotes unit
point mass at $a$. The total trace mass of $\mu_n$ is bounded by $(p+q)/n$,
and all generalized roots lie in $[-1,1]$. Along any deterministic sequence
of penalties converging to $\lambda\in(0,\infty)^2$, the global weighted
spectral law gives $\mu_n\Rightarrow_P\mu_\lambda$, where the deterministic
limit is supported on $[-1,e]$. Here $\Rightarrow_P$ means that the integrals
of each continuous test function converge in probability, entry by entry.
This global limit also follows from real Gaussian strong convergence
\citep[Theorem 4.3]{fan2021principal}: embed the independent rectangular
arrays in disjoint corners of a GOE matrix, include their deterministic
block projections and the isometry joining sample coordinates, and
approximate the positive ridge inverse square roots by polynomials on
a common compact spectral set. The weighted moments are normalized traces
of such products. Polynomial approximation and bounded total mass give
the asserted weak convergence. This argument needs no local eigenvalue
spacing information.

\begin{lemma}[Smoothed trace at a random center]
\label{lem:smoothed-random-center}
Under the assumptions of Proposition~\ref{prop:smoothed-gaussian-edge}, let $t_n\ge s_n^{\mathrm{noise}}$
be any random center with $t_n\toP t_0\ge e$. Then
\begin{equation}
 G_{\eta_n,n}^{\mathrm{noise}}(t_n)\toP
 -\int\frac1{t_0-x}\,d\mu_\lambda(x).
 \label{eq:sm-random-center-limit}
\end{equation}
The boundary integral at $t_0=e$ is finite. The center need not be
independent of the data, and no condition on $(t_n-s_n^{\mathrm{noise}})/\eta_n$ is needed.
\end{lemma}

\begin{proof}
If $t_0>e$, confinement separates the kernel from the spectrum and the
global weak law applies. If $t_0=e$, the count estimate and
\eqref{eq:sm-mode-weight} imply
$\operatorname{tr}\mu_\lambda([e-r,e])\le Cr^{3/2}$ for small fixed $r$.
For example obtain this inequality first with a continuous majorant and
an interval enlarged by a fixed factor, then use weak convergence.
There is no atom at $e$, and a dyadic sum gives
\[
 \int_{[e-r,e]}\frac1{e-x}\,d\operatorname{tr}\mu_\lambda(x)
 \le C\sqrt r.
\]
Fix a continuous cutoff equal to one on $x\le e-2\tau$ and zero on
$x\ge e-\tau$. On its support the smoothed kernel converges uniformly
in probability to $(e-x)^{-1}$, so weak convergence applies. With probability
tending to one, the complementary contribution is contained in
$0\le s_n^{\mathrm{noise}}-d_k\le3\tau$. Lemma~\ref{lem:smoothed-edge-tail} bounds it by
$C\sqrt\tau+o(1)$ uniformly over all $t_n\ge s_n^{\mathrm{noise}}$. The limiting omitted
integral has the same bound. Let $n\to\infty$ and then $\tau\downarrow0$.
\end{proof}

\subsubsection{Restoring the two signal columns}

In the spherical one-pair model, rotate $u_\star,v_\star$ to the first
coordinates and remove those columns. The remaining bulk views are
independent Gaussian matrices. By interlacing, the full leading root $s_n$
satisfies $s_n\ge s_n^{\mathrm{noise}}$, so we may take $t_n=s_n$ in
Lemma~\ref{lem:smoothed-random-center}. At $z=s_n+\mathrm i\eta_n$, the full inverse
$(C-zB)^{-1}$ differs from the embedded principal-bulk inverse by a matrix
of complex rank at most two. Since the ridge matrices are uniformly
bounded below on a compact positive penalty set, its nuclear norm is
at most $C/\eta_n$. Covariance-weighted normalized traces therefore differ
by $O_P((n\eta_n)^{-1})$, uniformly over that set. The complex rank bound
is applied before taking real parts.

Lemma~\ref{lem:smoothed-random-center} consequently proves the full
pointwise trace limit whenever the full top root has a deterministic limit,
including a limit at the bulk edge. In the proof of Theorem~\ref{thm:uniform},
we combine this limit with Gaussian concentration and a finite net of
penalties to obtain uniform trace convergence without assuming a sample gap.
\subsection{Proof of Theorem~\ref{thm:uniform}}\label{app:uniform}

We prove Theorem~\ref{thm:uniform}, beginning with known means. When the leading root approaches the noise edge, deleting
one row need not leave the leading direction nearly unchanged, so the
stability argument used to prove Theorem~\ref{thm:general} does not apply. We instead identify deterministic limits
for the corrected covariance and the population covariance, then show
that they agree. Appendix~\ref{app:smoothed-edge} controls the smoothed
trace when the leading root meets the noise edge. The main task here is
to make the limits uniform across that transition.
Choose $0<\ell<L<\infty$ such that $K\subset[\ell,L]^2$, which is
possible by compactness. Throughout this proof, $s(\lambda)$ denotes
the deterministic limit of $s_n(\lambda)$, and $e(\lambda)$ denotes
the noise edge, as in Proposition~\ref{prop:performance}.

\subsubsection{The bulk and the signal Schur complement}

Rotate the signal directions $u_\star,v_\star$ to the first coordinates.
Removing those columns leaves independent standard Gaussian matrices.
For $t>e$, write $u,v$ for the limiting traces $u_0(t),v_0(t)$
in \eqref{eq:performance-trace-motivation}. In this notation the matrices in
\eqref{eq:performance-dyson} are
\[
E_t=\begin{pmatrix}t&-1\\-1&t\end{pmatrix},\qquad
F=(E_t^{-1}+\operatorname{diag}(u,v))^{-1}.
\]
At $t=1$ the continuous expression $F=E_t(I+\operatorname{diag}(u,v)E_t)^{-1}$ is used. The bulk equations are
\begin{equation}\label{eq:bulk-equations}
\gamma_x/u=t\lambda_x+F_{11},\qquad
\gamma_y/v=t\lambda_y+F_{22}.
\end{equation}
Their exterior solution is the branch of the positive pencil inverse. The scalar reduction in Appendix~\ref{app:performance} gives the same branch explicitly.

Conditional quadratic-form concentration for the two removed Gaussian columns gives the limiting signal Schur complement
\begin{equation}\label{eq:signal-schur}
S_\rho(t)=\begin{pmatrix}\gamma_x/u(t)&\rho F_{12}(t)\\
\rho F_{12}(t)&\gamma_y/v(t)\end{pmatrix}.
\end{equation}
At a fixed distance above the edge, norm bounds, the resolvent identity, and a finite net give uniform convergence on $K$.
Minimizing the quadratic form of $tB_\lambda-C$ over the noise coordinates preserves the lower bound $\ell I$ on the derivative.
Hence the matrix in \eqref{eq:signal-schur} increases strictly with $t$.
Its diagonal entries are positive, so only its smaller eigenvalue can vanish, and only once.
The leading root converges to this exterior zero if it exists and to $e(\lambda)$ otherwise.
The second root converges to $e(\lambda)$. The Lipschitz bounds and finite net argument in the proof of Lemma~\ref{lem:separation-witness} make both limits uniform on $K$.

Write $u_e=u(e)$, $v_e=v(e)$, and $F_e=F(e)$ for the boundary values at the noise edge.
For $h\ge0$ tending to zero, equations \eqref{eq:edge-analytic-traces}--\eqref{eq:edge-analytic-schur} in Lemma~\ref{lem:analytic-edge} give
\[
u(e+h^2)=u_e-c_xh+O(h^2),\quad
v(e+h^2)=v_e-c_yh+O(h^2),\qquad c_x,c_y>0,
\]
and the corresponding Schur expansion
\begin{equation}\label{eq:schur-expansion}
S_\rho(e+h^2)=S_\rho(e)+A_\rho h+O(h^2),\qquad
A_\rho=\{F_e\operatorname{diag}(c_x,c_y)F_e\}
\circ\begin{pmatrix}1&\rho\\\rho&1\end{pmatrix}\succ0.
\end{equation}
Both factors in the entrywise product in \eqref{eq:schur-expansion} are positive definite for $\rho<1$.
For signed $h$, use the analytic extensions $\widetilde u,\widetilde v,\widetilde S_\rho$ of Lemma~\ref{lem:analytic-edge}.
At a transition the smaller eigenvalue of $\widetilde S_\rho$ is simple with positive $h$ derivative at zero.
The implicit function theorem gives an analytic root $\widetilde h(\lambda)$ of that eigenvalue.
Only positive roots correspond to outliers, so locally, as in \eqref{eq:performance-smooth-join},
\[
s(\lambda)=e(\lambda)+\{\max(\widetilde h(\lambda),0)\}^2.
\]
Thus $\log s$ is continuously differentiable across the transition.

For $s_n>0$, $\log s_n$ is convex in the penalties. It is the supremum over pairs with positive sample cross-covariance of the logarithm of the ratio in \eqref{eq:ridge-root}. For each fixed pair, both ridge variances are positive affine functions of the penalties, so the negative logarithms of these variances are convex. At a simple root,
\[
\partial_{\lambda_x}\log s_n=-\|\widehat a\|^2,
\qquad \partial_{\lambda_y}\log s_n=-\|\widehat b\|^2.
\]
At a tie, fix any maximizing pair normalized as in \eqref{eq:normalization}.
The gradient of its log objective with respect to the penalties is
$(-\|\widehat a\|^2,-\|\widehat b\|^2)$. This vector is a subgradient of
$\log s_n$ because the pair's log objective is convex and touches
$\log s_n$ from below.
Uniform convergence of convex functions to a continuously differentiable
limit gives uniform convergence of all these subgradients on compact
subsets \citep[Lemma~3.10]{seijo2011nonparametric}. For completeness, let $K^+$ be a
compact positive neighborhood of $K$, write $f_n=\log s_n$ and
$f=\log s$, and put $\epsilon_n=\sup_{K^+}|f_n-f|$. For any subgradient
$\xi\in\partial f_n(\lambda)$, the supporting-line inequalities give
\[
 |\xi_j-\partial_j f(\lambda)|
 \le 2\epsilon_n/r+\omega_j(r),\qquad \lambda\in K,
\]
where $r>0$ is small enough that the coordinate displacements remain
in $K^+$, and $\omega_j$ is the modulus of continuity of $\partial_j f$
on $K^+$. First let $n\to\infty$ and then $r\downarrow0$.
This bound applies to every maximizing pair at once. Hence the training
moment matrix $V_n$ converges uniformly to a continuous deterministic
matrix, including at transitions and ties.

\subsubsection{Population correlation near the noise edge}

Write $g(\lambda)=s(\lambda)-e(\lambda)$. For $t>d_1$, the generalized spectral decomposition gives
\begin{equation}\label{eq:positive-resolvent}
w_1w_1^\top\preceq(t-d_1)(tB_\lambda-C)^{-1}.
\end{equation}
For $g(\lambda)\le\delta/2$ and all sufficiently small $\delta>0$, equation~\eqref{eq:performance-uniform-weak-gap} gives $S_\rho(e(\lambda)+\delta,\lambda)\succeq b_K\sqrt\delta I$ uniformly on this set, with $b_K>0$. The bound follows by integrating \eqref{eq:edge-schur-derivative} from $s(\lambda)$ to $e(\lambda)+\delta$. When $s(\lambda)=e(\lambda)$, the integral starts at the edge, where the Schur complement is positive semidefinite. For fixed $\delta$, uniform exterior convergence gives the same bound for the sample Schur complement with probability tending to one, after replacing $b_K$ by $b_K/2$.

Restricting \eqref{eq:positive-resolvent} to the two signal coordinates therefore bounds the sum of their squared coefficients by $C\sqrt\delta+o_P(1)$ uniformly on this set. The two full coefficient norms are bounded below by normalization and sample norm bounds. Equation~\eqref{eq:overlap-target} yields
\begin{equation}\label{eq:weak-target}
\lim_{\delta\downarrow0}\limsup_n
\Pr\Bigl\{\sup_{\lambda\in K:g(\lambda)\le\delta}Q_n(\lambda)>\varepsilon\Bigr\}=0
\end{equation}
for every $\varepsilon>0$. The same argument makes the population cross moment uniformly small. The bound holds simultaneously over the fitted targets, so it also applies at penalties selected from the data.

\subsubsection{Smoothed trace limits and uniform concentration}

Evaluate the full and principal bulk resolvents at $z=s_n+\mathrm i\eta_n$.
Their difference after embedding the principal inverse has complex rank
at most two, by block inversion, and norm at most $C/\eta_n$. The covariance
weights have bounded norm, and their principal blocks are exactly the
corresponding noise weights. We evaluate the full trace $G_\eta$ and the noise trace in \eqref{eq:sm-trace} at the same full leading root $s_n$. Trace duality gives, uniformly over $K$,
\begin{equation}\label{eq:finite-rank-trace}
\|G_\eta-G_{\eta_n,n}^{\mathrm{noise}}(s_n)\|
=O_P((n\eta_n)^{-1}).
\end{equation}
The variational characterization gives $s_n\ge s_n^{\mathrm{noise}}$. For every deterministic convergent penalty sequence, ordinary exterior trace convergence applies when the limiting full root exceeds the edge. At the edge, Appendix~\ref{app:smoothed-edge} gives the same result at this random center.

In the noise model, fix $t>e$ and let
$Z=\operatorname{diag}(X/\sqrt n,Y/\sqrt n)$ and
$\mathcal E_t=E_t\otimes I_n$. The matrix on the observation coordinates
obtained by the Schur complement is
\[
 \mathcal E_t-\mathcal E_tZ(tB_\lambda-C)^{-1}Z^\top\mathcal E_t.
\]
The bulk equations identify its normalized block traces with $F(t)$.
Writing $G(t)$ for the limiting covariance-weighted trace of
$(C-tB_\lambda)^{-1}$, the displayed identity therefore gives
$F(t)=E_t+E_tG(t)E_t$. The limit \eqref{eq:sm-random-center-limit} in
Lemma~\ref{lem:smoothed-random-center} extends this identity to the edge.
Together with \eqref{eq:finite-rank-trace}, it follows that
\begin{equation}\label{eq:G-limit}
G_\eta\toP G_*=-E_s^{-1}+E_s^{-1}F(s)E_s^{-1}.
\end{equation}
All limiting full roots on a compact positive penalty set are strictly below one, so the inverses involving $E_s$ are well defined here.

To establish uniform convergence, write
$F_x=(X/\sqrt n)(S_{xx}+\lambda_x I)^{-1/2}$ and similarly $F_y$.
These maps have operator norm at most one and global Frobenius Lipschitz
constant $C/\sqrt n$. To see the latter, use the symmetric dilation and
the scalar function $z/\sqrt{z^2+\lambda}$, whose derivative is bounded
by $\lambda^{-1/2}$. Expanding two symmetric matrices in their respective
orthonormal eigenbases shows that a scalar Lipschitz bound also bounds
the Frobenius norm of the difference of their matrix functions. Applied
to the off-diagonal block of the dilation, this gives
\[
 \|F_x(X)-F_x(\widetilde X)\|_{\mathrm F}
 \le\frac{\|X-\widetilde X\|_{\mathrm F}}{\sqrt{n\lambda_x}},
\]
where $\|\cdot\|_{\mathrm F}$ denotes the Frobenius norm; the same bound
holds for the other view. Differentiating in the penalty also gives the
data-independent bound $\|\partial_{\lambda_j}F_j\|\le(2\lambda_j)^{-1}$.

The whitened matrix and the three symmetric trace weights are
\[
 \begin{gathered}
 H=\begin{pmatrix}0&F_x^\top F_y\\F_y^\top F_x&0\end{pmatrix},
 \qquad W_{xy}=W_{yx}=H/2,\\
 W_{xx}=\operatorname{diag}(F_x^\top F_x,0),\qquad
 W_{yy}=\operatorname{diag}(0,F_y^\top F_y).
 \end{gathered}
\]
Here $H=B_\lambda^{-1/2}CB_\lambda^{-1/2}$ and $s_n=\lambda_{\max}(H)$.
For $j,k\in\{x,y\}$, the trace used by the procedure is exactly
\[
 (G_\eta)_{jk}=n^{-1}\operatorname{Re}\tr
 \{(H-(s_n+\mathrm i\eta_n)I)^{-1}W_{jk}\}.
\]
The weights have bounded operator norm and the same global data
Lipschitz bound as $F_x,F_y$. For two data sets, write
$R=\{H-(s_n+\mathrm i\eta_n)I\}^{-1}$ and let tildes denote the
corresponding quantities from the second data set. The resolvent identity
and $\|R\|,\|\widetilde R\|\le\eta_n^{-1}$ give, for any one of the
three weights,
\[
 \frac1n\Bigl|\tr(RW-\widetilde R\widetilde W)\Bigr|
 \le\frac{p+q}{n}\biggl\{
 \frac{\|W\|}{\eta_n^2}
 \bigl(\|H-\widetilde H\|+|s_n-\widetilde s_n|\bigr)
 +\frac{\|W-\widetilde W\|}{\eta_n}\biggr\}.
\]
Weyl's inequality bounds $|s_n-\widetilde s_n|$ by
$\|H-\widetilde H\|$, including at a tie. Since $(p+q)/n$ is bounded,
these estimates give Lipschitz constant $C/(\sqrt n\eta_n^2)$ for the
normalized weighted traces as functions of the data. No derivative of
the leading eigenvector is used. The correlated Gaussian data add only the bounded factor
$\|\Sigma^{1/2}\|\le\sqrt2$. Gaussian concentration for Lipschitz
functions \citep[Theorem 5.2.3]{vershynin2026high} consequently gives,
for each entry, tails bounded by
\[
2\exp\{-c n\eta_n^4 t^2\}.
\]
The traces are also deterministically Lipschitz in the penalties with
constant $C\eta_n^{-2}$. A net $\mathcal N_n$ of mesh
$\eta_n^2/\log n$ has $\log|\mathcal N_n|=O(\log n)$. The expectation
has the same penalty Lipschitz bound. Thus the probability that a trace
differs from its expectation by more than $t+C/\log n$ anywhere on $K$
is at most
\[
 2|\mathcal N_n|\exp\{-cn\eta_n^4t^2\}.
\]
For every fixed $t>0$, this tends to zero by \eqref{eq:bandwidth}.
To prove uniform convergence of the expectations, take any convergent
deterministic penalty sequence. Concentration
makes each trace differ from its expectation by $o_P(1)$, while
\eqref{eq:G-limit} identifies its probability limit. The expectation
must have that same limit. We need no assumption of uniform integrability.
If uniform convergence failed, a violating sequence in $K$ would have a
convergent subsequence, contradicting this limit and continuity of $G_*$.
Thus
$G_\eta\to G_*$ uniformly in probability on $K$.

\subsubsection{Identification of the covariance limit}

The limiting inverse correction is
\begin{equation}\label{eq:A-limit}
A_*=(I_2+G_*E_s)^{-1}=F(s)^{-1}E_s
=I_2+\operatorname{diag}(u(s),v(s))E_s.
\end{equation}
To justify the inverse at an edge, the finite smoothed boundary trace gives a finite limit $F=E_s+E_sG_*E_s$. Edge regularity gives finite $U=\operatorname{diag}(u,v)$, and $E_s^{-1}$ is finite because $s<1$. The exterior identity $F(E_s^{-1}+U)=I$ passes to the boundary. Hence $F$ remains invertible there. Continuity and compactness give a uniform bound on $\|F^{-1}\|$ over $K$. The sample inverses therefore exist uniformly with probability tending to one. Together with the uniform limit of $V_n$, this proves that $\widehat M_\eta$ has a continuous deterministic uniform limit.

At an edge parameter, this limit is diagonal with entries equal to the limiting coefficient squared norms. We record the algebra to make the cancellation explicit. Put $U=\operatorname{diag}(u,v)$, $A=A_*=I+UE_e$, $F=(E_e^{-1}+U)^{-1}$, and
\[
\mathcal J=\operatorname{diag}(\gamma_x/u^2,\gamma_y/v^2)-F\circ F.
\]
The coefficient of $h$ in \eqref{eq:bulk-equations} gives
$\mathcal J(c_x,c_y)^\top=0$. Thus the analytic edge expansion supplies
a positive kernel vector $\psi=(c_x,c_y)^\top$. Set
$\zeta_j=\lambda_j+(A^{-\top}A^{-1})_{jj}$ and
$\alpha_j=\psi_j/(\psi_x\zeta_x+\psi_y\zeta_y)$.
Differentiating \eqref{eq:bulk-equations} along its edge and multiplying by $\psi^\top$ shows $\partial_{\lambda_j}\log e=-\alpha_j$.
Let $T=A^{-1}\operatorname{diag}(\alpha_x,\alpha_y)A^{-\top}$.
Writing $D=1+e(u+v)-(1-e^2)uv$ gives
\[
F=D^{-1}\begin{pmatrix}e-(1-e^2)v&-1\\-1&e-(1-e^2)u\end{pmatrix}.
\]
To check the cancellation, put $d=1+ev$ and $f=F_{11}$.
The first coordinate of $\mathcal J\alpha=0$ gives
$\alpha_y/D^2=(\gamma_x/u^2-f^2)\alpha_x$.
Since $d/D+uf=1$, substitution in $T$ yields
\[
 T_{12}-eT_{11}=(\gamma_x/u-f)\alpha_x
 =e\lambda_x\alpha_x,
\]
where the last equality is the first bulk equation. Interchanging
the views gives $T_{12}-eT_{22}=e\lambda_y\alpha_y$.
Also $\tr T+\lambda_x\alpha_x+\lambda_y\alpha_y=1$ by the definition of $\alpha_j$. These identities give
\[
T=\begin{pmatrix}1/2-\lambda_x\alpha_x&e/2\\e/2&1/2-\lambda_y\alpha_y\end{pmatrix}=V_*.
\]
Therefore $AV_*A^\top=\operatorname{diag}(\alpha_x,\alpha_y)$.

On every compact region $g\ge\delta>0$, Theorem~\ref{thm:general}
identifies the same limiting corrected matrix with the actual target.
On $g\le\delta$, \eqref{eq:weak-target} makes the true cross moment small,
and continuity makes the limiting corrected cross moment small.
The diagonal entries are the uniformly convergent coefficient squared
norms. First let $n\to\infty$, then $\delta\downarrow0$, to obtain uniform
matrix consistency. The generalized normalization gives, for example,
\[
 \|\widehat a\|^2\ge
 \{2(\|S_{xx}\|+\lambda_x)\}^{-1},
\]
so both population variances are bounded below uniformly with probability
tending to one. The ratio defining $Q_n$ is continuous on this set,
which proves the asserted correlation consistency.

For sample centering, put $m=n-1$ and $c_n=m/n$. An orthogonal contrast
matrix turns the centered sample into $m$ independent Gaussian rows.
With divisor $m$ and penalty $\lambda/c_n$, denote the contrast quantities
by primes. For corresponding eigenvectors, \eqref{eq:centering-exact} and \eqref{eq:centering-correction} give
\[
 s_n=s_m',\quad V_n=V_m',\quad
 G_{\eta,n}=G_{\eta,m}',\quad
 \widehat M_{\eta,n}=\widehat M_{\eta,m}',\quad M_n=c_n^{-1}M_m'.
\]
Both trace formulas use the same bandwidth $\eta_n$, so the contrast
sequence uses $\widetilde\eta_m=\eta_{m+1}$, which satisfies the stated
bandwidth conditions. The rescaled sets $K/c_n$ lie in one fixed compact
positive neighborhood of $K$. Applying the known-mean result there
and using $c_n\to1$ proves matrix consistency for centered data.
Correlation is unchanged by the common factor $c_n^{-1}$.
\subsection{Additional results on bandwidth choice}\label{app:smoothing-bias}

The bandwidth condition in Theorem~\ref{thm:uniform} permits a range of
vanishing bandwidths. We first show that consistency is preserved when
choosing among a fixed finite collection satisfying this condition.
We then derive the limiting effect of a fixed positive bandwidth.
These results explain two aspects of bandwidth sensitivity; they do not
give an optimal bandwidth selection rule.

\subsubsection{Consistency over a finite set of bandwidths}\label{sec:bandwidth-sensitivity}

Bandwidth changes the correlation estimate for a fixed fitted pair. The population
target remains the same. To examine this choice, specify a primary bandwidth and a small
finite set of alternatives, select penalties with the primary criterion,
and recompute its correlation estimate at each alternative. Repeating penalty selection under
each bandwidth examines a different question, since the fitted targets
can then change.

Theorem~\ref{thm:uniform} gives a useful guarantee for such comparisons.
Let $\mathcal C\subset(0,\infty)$ be fixed, finite and nonempty, and write
$\widehat Q_n^{(c)}$ for the estimate with $\eta_n=cn^{-1/5}$.
Under the theorem's assumptions,
\begin{equation}\label{eq:finite-bandwidth-family}
\max_{c\in\mathcal C}\sup_{\lambda\in K}
|\widehat Q_n^{(c)}(\lambda)-Q_n(\lambda)|\toP0.
\end{equation}
Each sequence satisfies \eqref{eq:bandwidth}, so a union bound over the
fixed finite set gives \eqref{eq:finite-bandwidth-family}. The same
argument applies to the covariance estimates. For any measurable choice
from this family, the uniform error in estimating $Q_n$ is bounded by
the left side of \eqref{eq:finite-bandwidth-family}, even if the choice
depends on both the data and the penalties. Corollary~\ref{cor:tuning}
therefore applies to an approximate maximizer of the resulting criterion.
This argument requires a fixed finite family of positive constants and
does not justify an unrestricted bandwidth search.
Zero bandwidth is excluded without a separation assumption.

This argument does not identify a bandwidth with small finite-sample
error. In particular, maximizing the estimate over the finite family is
asymptotically permitted, but can favor positive estimation error. The
range of estimates at a fixed fit describes sensitivity, not an error bound:
all estimates can share bias. Section~\ref{sec:bandwidth-crossed} illustrates
this distinction numerically. A useful rule for
finite-sample bandwidth choice remains a separate question.

\subsubsection{The effect of a fixed bandwidth}\label{sec:smoothing-bias}

Smoothing stabilizes the correction, but it can yield a positive estimate
even when the limiting squared population correlation is zero. We first
take the proportional limit at a fixed bandwidth and then let the bandwidth
decrease to zero. The next result shows how the effect of smoothing depends
on whether the limiting leading root lies at or above the noise edge.

Fix the penalties and let $s$, $\alpha_x$, $\alpha_y$, and $c$ be the
limits in Proposition~\ref{prop:performance}. Write
\[
 M_*=\begin{pmatrix}\alpha_x&c\\c&\alpha_y\end{pmatrix},\qquad
 V_*=\begin{pmatrix}
 1/2-\lambda_x\alpha_x&s/2\\
 s/2&1/2-\lambda_y\alpha_y
 \end{pmatrix}.
\]
For a complex spectral argument $z$, let
$U(z)=\operatorname{diag}(u_0(z),v_0(z))$ be the analytic
continuation of the bulk traces in \eqref{eq:performance-trace-motivation},
chosen to agree with their values above the noise edge. Appendix~\ref{app:performance}
specifies this branch. For $z$ at or above the edge, values on the real
axis are understood as limits from the upper half-plane.
Define the deterministic matrices
\begin{equation}\label{eq:fixed-bandwidth-limit}
\begin{aligned}
\mathcal G(z)&=-\{I_2+U(z)E_z\}^{-1}U(z),\qquad
 G_\eta^\infty=\operatorname{Re}\mathcal G(s+\mathrm i\eta),\\
 A_\eta^\infty&=(I_2+G_\eta^\infty E_s)^{-1},\qquad
 M_\eta^\infty=A_\eta^\infty V_*(A_\eta^\infty)^\top.
\end{aligned}
\end{equation}
Let $Q_\eta^\infty$ be the squared correlation of $M_\eta^\infty$.
These quantities are limits of the empirical estimates. The procedure does
not require them as inputs.
We also write $e$ for the noise edge and
$F_e=E_e\{I_2+U(e)E_e\}^{-1}$, where $E_t$ was defined in
Section~\ref{sec:estimator}.

\begin{proposition}[Fixed-bandwidth distortion]\label{prop:smoothing-bias}
Under Assumption~\ref{ass:spherical}, fix $\lambda_x,\lambda_y>0$.
For every sufficiently small fixed $\eta>0$, the inverses and variances
in \eqref{eq:fixed-bandwidth-limit} are well defined, and
\begin{equation}\label{eq:fixed-bandwidth-convergence}
 \widehat M_{\eta,n}\toP M_\eta^\infty,\qquad
 \widehat Q_{\eta,n}\toP Q_\eta^\infty
 \quad\text{as }n\to\infty.
\end{equation}
If the limiting fitted root is the bulk edge, $s=e$, put
$D_\alpha=\operatorname{diag}(\alpha_x,\alpha_y)$ and
$C_{\mathrm{edge}}=\operatorname{diag}(c_x,c_y)$, where $c_x,c_y>0$
are the edge coefficients in Lemma~\ref{lem:analytic-edge}.
Then, as $\eta\downarrow0$,
\begin{equation}\label{eq:edge-smoothing-bias}
\begin{aligned}
M_\eta^\infty
 &=D_\alpha-\sqrt{\eta/2}\,
   (C_{\mathrm{edge}}F_eD_\alpha
      +D_\alpha F_eC_{\mathrm{edge}})+O(\eta),\\
 Q_\eta^\infty
 &=\eta\,
 \frac{(F_e)_{12}^{\,2}(c_x\alpha_y+c_y\alpha_x)^2}
 {2\alpha_x\alpha_y}+O(\eta^{3/2}).
\end{aligned}
\end{equation}
The coefficient of $\eta$ is strictly positive, although
$Q_\infty=0$ at and below the threshold for separation at these penalties, including when
$\rho=0$. If instead $s>e$ is fixed, then
\begin{equation}\label{eq:separated-smoothing-bias}
 M_\eta^\infty=M_*+O(\eta^2),\qquad
 Q_\eta^\infty=Q_\infty+O(\eta^2).
\end{equation}
\end{proposition}

The square-root bulk edge leaves a real correction of order
$\sqrt\eta$ after smoothing. It creates a cross-covariance of that
order, and hence a squared correlation of order $\eta$. Away from the
edge the resolvent is analytic in the ordinary spectral coordinate,
and taking its real part removes the first-order term. The result
concerns the ordered limits in \eqref{eq:fixed-bandwidth-convergence}
followed by $\eta\downarrow0$; it supplies neither a bias rate for a
simultaneous sequence $\eta_n$ nor a bound uniform as a separated root
approaches the edge.

\subsubsection{Proof of Proposition~\ref{prop:smoothing-bias}}

\begin{proof}
At fixed $\eta>0$, the nonreal resolvent is bounded. Removing the two
signal columns changes its normalized weighted traces by
$O_P((n\eta)^{-1})$. The resolvent identity bounds the effect of
moving the evaluation point from $s_n+\mathrm i\eta$ to
$s+\mathrm i\eta$ by $O_P(1)|s_n-s|/\eta^2=o_P(1)$.
Bulk resolvent convergence therefore gives the trace limit in
\eqref{eq:fixed-bandwidth-limit}. In fact the
bulk sample-block identity gives
\[
 \mathcal G(z)=-E_z^{-1}+E_z^{-1}F(z)E_z^{-1}
             =-\{I_2+U(z)E_z\}^{-1}U(z),
 \qquad F(z)=(E_z^{-1}+U(z))^{-1}.
\]
The second expression avoids an apparent singularity at $z=1$.
Proposition~\ref{prop:performance} and the identity for the training moments give
$V_n\toP V_*$. Sample centering has the same limit, by the exact
reduction in \eqref{eq:centering-exact}--\eqref{eq:centering-correction}.

Positive penalties and bounded sample covariance norms give $s<1$.
At an edge, Lemma~\ref{lem:analytic-edge} gives $e<1$ and an invertible
$F_e$; at a separated root these properties follow from the exterior
resolvent. Thus the limiting correction at zero bandwidth exists and, by \eqref{eq:A-limit}, satisfies
\[
 A_0^\infty=F(s)^{-1}E_s=I_2+U(s)E_s.
\]
The covariance identity \eqref{eq:performance-covariance-identity} gives
$A_0^\infty V_*(A_0^\infty)^\top=M_*$, whose diagonal entries are
strictly positive. Continuity makes the inverses and variances well
defined for all sufficiently small $\eta$. Continuous mapping proves
\eqref{eq:fixed-bandwidth-convergence}.

Suppose $s=e$. The analytic signed-coordinate construction in
Lemma~\ref{lem:analytic-edge} extends to complex arguments near the
edge. With the square root positive on the exterior real axis,
\[
 U(z)=U_e-C_{\mathrm{edge}}\sqrt{z-e}+O(z-e).
\]
Analytic continuation identifies this branch with the bulk resolvent
in the upper half-plane. Since
$\operatorname{Re}\sqrt{\mathrm i\eta}=\sqrt{\eta/2}$, differentiating
$F^{-1}=E_z^{-1}+U(z)$ yields
\[
 G_\eta^\infty-G_0^\infty
 =E_e^{-1}F_eC_{\mathrm{edge}}F_eE_e^{-1}
   \sqrt{\eta/2}+O(\eta).
\]
All matrices in this leading coefficient are real.
Writing $\varepsilon=\sqrt{\eta/2}$ and using
$A_0^\infty=F_e^{-1}E_e$ gives
$A_0^\infty(G_\eta^\infty-G_0^\infty)E_e
=\varepsilon C_{\mathrm{edge}}F_e+O(\eta)$.
Factoring $I_2+G_\eta^\infty E_e$ by its value at zero bandwidth
and expanding the remaining inverse therefore gives
\[
 A_\eta^\infty
 =\{I_2-\varepsilon C_{\mathrm{edge}}F_e+O(\eta)\}A_0^\infty.
\]
At the edge $M_*=D_\alpha$, so multiplication proves the first line of
\eqref{eq:edge-smoothing-bias}. Its off-diagonal entry is
$-\varepsilon(F_e)_{12}(c_x\alpha_y+c_y\alpha_x)+O(\eta)$.
Squaring and dividing by the two diagonal entries proves the second
line. The coefficient is positive because $c_x,c_y,\alpha_x,\alpha_y>0$
and $(F_e)_{12}=-1/\mathcal D_e\ne0$.

Finally, at a fixed separated root $\mathcal G$ is analytic in a
neighborhood of $s$ and is real on the real axis. Its first-order
increment at $s+\mathrm i\eta$ is purely imaginary. Hence
$G_\eta^\infty=G_0^\infty+O(\eta^2)$, and inverse perturbation and the
positive limiting variances prove \eqref{eq:separated-smoothing-bias}.
\end{proof}
\subsection{Application of Theorem~\ref{thm:uniform} to a spectral estimator}\label{app:spectral-assessment}

We apply the uniform consistency result to the spectral estimator of
\citet{du2026optimal}. Its ridge representation gives data-dependent
penalties. We show that these penalties remain in a fixed compact set,
so Theorem~\ref{thm:uniform} estimates the population correlation of the
resulting fit.

\subsubsection{Ridge representation and correlation estimation}\label{sec:spectral-assessment}

\citet[Theorem~1.2]{du2026optimal} show that their spectral estimator
attains the weak recovery threshold.
Recall that $\gamma_{x,n}=p/n$ and $\gamma_{y,n}=q/n$, and put
$\kappa_n=(\gamma_{x,n}\gamma_{y,n})^{1/4}$.
Using the same centering convention as before, form
\[
 U=X/\sqrt p,\qquad V=Y/\sqrt q,\qquad
 W_n=\begin{pmatrix}-\kappa_nU^\top U&U^\top V\\
 V^\top U&-\kappa_nV^\top V\end{pmatrix}.
\]
Their procedure returns the two blocks of a leading unit eigenvector
$z_n$ of $W_n$. It requires no population signal parameter. Write
$L_n=\lambda_{\max}(W_n)$ and
$\Gamma_n=\operatorname{diag}(\gamma_{x,n}I_p,\gamma_{y,n}I_q)$.
Whenever $L_n>0$, define
\begin{equation}\label{eq:spectral-penalties}
 \widehat\lambda^{\mathrm{sp}}_{j,n}
 =\gamma_{j,n}L_n/\kappa_n,\qquad j\in\{x,y\}.
\end{equation}
There is an exact representation as ridge CCA with positive penalties:
\begin{equation}\label{eq:spectral-ridge-identity}
 L_nI-W_n=\Gamma_n^{-1/2}
 \{\kappa_n B_{\widehat\lambda^{\mathrm{sp}}_n}-C\}
 \Gamma_n^{-1/2}\succeq0.
\end{equation}
Consequently the leading ridge root is $\kappa_n$, and the blocks of
$\Gamma_n^{-1/2}z_n$ are maximizing coefficient directions. They differ
from the returned spectral blocks only by separate positive scales.
Let $Q_n^{\mathrm{sp}}$ denote their squared population score correlation.

\begin{corollary}[Correlation estimation for the spectral procedure]\label{cor:spectral-assessment}
Under Assumption~\ref{ass:spherical}, suppose
$\gamma_x\gamma_y<1$ and the bandwidth satisfies \eqref{eq:bandwidth}.
With probability tending to one, $L_n>0$ and
$\widehat\lambda_n^{\mathrm{sp}}$ belongs to a fixed compact subset of
$(0,\infty)^2$. For every leading unit eigenvector of $W_n$, including
at ties, applying the covariance correction to the corresponding ridge
pair normalized as in \eqref{eq:normalization} gives
\[
 \widehat Q_{\eta,n}(\widehat\lambda_n^{\mathrm{sp}})
 -Q_n^{\mathrm{sp}}\toP0.
\]
On the event $L_n\le0$, the estimate may be set to zero. This assertion
holds for every fixed $0\le\rho<1$, including independence and the
recovery threshold.
\end{corollary}

We prove the required compactness of the implied penalties below.

The spectral rule attains the recovery threshold established by
\citet{du2026optimal}. The corollary shows how to estimate the squared
population correlation of the resulting fit.
The ridge representation fixes the fitted root at $\kappa_n$,
whereas the oracle root converges to the population correlation $\rho$ above the
threshold. These different rules need not have the same population
performance. Theorem~\ref{thm:oracle} bounds the asymptotic expected
utility. It does not imply strict improvement in every setting or at
every sample size.

\subsubsection{Proof of Corollary~\ref{cor:spectral-assessment}}

To apply Theorem~\ref{thm:uniform} at the implied random penalties, we
first show that they remain in a fixed compact subset of the positive
quadrant. Uniform consistency then applies to the selected pair.

\begin{proof}
Identity \eqref{eq:spectral-ridge-identity} follows by block multiplication.
Its positive semidefiniteness and null vector identify the leading ridge
root. Neither eigenvector block can vanish when $L_n>0$, because each
diagonal block of $W_n$ is negative semidefinite.

For the lower bound on $L_n$, put
$\kappa=(\gamma_x\gamma_y)^{1/4}<1$ and
$L_0=(1-\kappa^2)/\kappa>0$. Rotate the population directions to the
first coordinates and remove those two columns. The remaining noise
blocks are independent Gaussian matrices for every fixed true $\rho$.
We show that the largest eigenvalue of this noise principal submatrix
converges to $L_0$, using the bulk analysis in Appendix~\ref{app:oracle}
at the auxiliary correlation $\kappa$.

Let $K_{0,n}(\kappa)$ be the matrix in \eqref{eq:oracle-bulk} with its
correlation parameter set to $\kappa$, and let $k_0$ be its limiting
operator. That analysis proves $k_0\succeq0$. Its block resolvents
satisfy $m_j(0-)=1/\gamma_j$: at a negative spectral argument $-t$,
the fixed-point equations keep the associated overlaps away from one,
and every limit as $t\downarrow0$ solves the equations at zero. At the
critical auxiliary correlation, their only nonnegative solution is the
zero-overlap solution. Moreover, zero belongs to the spectrum of $k_0$.
Otherwise its resolvent would be differentiable at zero, giving
$(I-J)m'=(m_x^2,m_y^2)^\top$. The stability matrix $J$ in
\eqref{eq:oracle-stability} has Perron root one at this solution.
Multiplication by its strictly positive left Perron vector gives a
contradiction.

To translate this conclusion to the noise edge, write
$W_{0,n}(\kappa)$ for the noise principal submatrix formed with the
fixed coefficient $\kappa$ in place of $\kappa_n$. With $D_n$ as in
\eqref{eq:oracle-bulk}, block multiplication gives the exact identity
\[
 L_0I-W_{0,n}(\kappa)
 =L_0D_n^{-1/2}K_{0,n}(\kappa)D_n^{-1/2}.
\]
Strong convergence and the uniform bounds on $D_n$ now imply that
the largest eigenvalue of $W_{0,n}(\kappa)$ converges to $L_0$.
Replacing $\kappa$ by $\kappa_n$ changes this matrix by $o_P(1)$ in
operator norm, since $\kappa_n\to\kappa$ and the Gaussian matrix norms
are bounded in probability. Interlacing therefore gives
$L_n\ge L_0-o_P(1)$. For the upper bound, use
\[
 L_n\le\|W_n\|
 \le\kappa_n\max\{\|U\|^2,\|V\|^2\}+\|U\|\|V\|.
\]
The Gaussian marginal norm limits give a fixed upper bound with
probability tending to one. Sample centering gives the same limits by
the residual-contrast argument. Hence the implied penalties belong to
a fixed compact set $K\subset(0,\infty)^2$ with probability tending to
one.

On that event, use the ridge pair corresponding to the chosen spectral
direction at $\widehat\lambda_n^{\mathrm{sp}}$ in both the estimate and
the target. The ridge representation then gives
\[
 \bigl|\widehat Q_{\eta,n}(\widehat\lambda_n^{\mathrm{sp}})
       -Q_n^{\mathrm{sp}}\bigr|
 \le\sup_{\lambda\in K}
       |\widehat Q_{\eta,n}(\lambda)-Q_n(\lambda)|.
\]
Theorem~\ref{thm:uniform} makes the right-hand side tend to zero in
probability, while the complementary event has probability tending to
zero. This proves the assertion without requiring independence between
the selected penalties and the correlation estimate.
\end{proof}

The ridge representation also gives the limiting penalty scale used in
Figure~\ref{fig:confirmation}(c). Write $\kappa=(\gamma_x\gamma_y)^{1/4}$
and set $t_n=L_n/\kappa_n$ when $L_n>0$, with $t_n=1$ otherwise.
With probability tending to one,
$t_n$ lies in a fixed compact interval in $(0,\infty)$ and the fitted
root at $(t_n\gamma_{x,n},t_n\gamma_{y,n})$ equals $\kappa_n$.
By the uniform root limit in Proposition~\ref{prop:performance} and
continuity, $s(t_n\gamma_x,t_n\gamma_y)-\kappa\toP0$.
Thus $s(t\gamma_x,t\gamma_y)=\kappa$ has a solution there. It is unique:
along this ray the derivative of $\log s$ with respect to $t$ is
$-\gamma_x\alpha_x-\gamma_y\alpha_y<0$ by Appendix~\ref{app:performance}.
It follows that $t_n$ converges in probability to this solution $t$.
The uniform limit for $Q_n$ in Proposition~\ref{prop:performance} then gives
$Q_n^{\mathrm{sp}}\toP Q_\infty(t\gamma_x,t\gamma_y)$.

\section{Additional experiments for Section~\ref{sec:numerics}}\label{app:section8}

Appendix~\ref{app:bandwidth-diagnostics} examines estimation after penalty
selection and bandwidth sensitivity on a broader penalty grid.
Appendix~\ref{app:additional-numerics} supplies further comparisons
supporting the simulations in the main text. These experiments
distinguish accuracy of the reported correlation from performance of
the selected fitted pair.

\subsection{Additional experiments on correlation estimation}\label{app:bandwidth-diagnostics}

This section examines correlation estimation and tuning on a broader penalty grid than the separated paths in Section~\ref{sec:numerics}. We study estimation after selection and the effect of the smoothing bandwidth, including settings without eigenvalue separation. The initial bandwidth study uses $\eta_n=.02n^{-1/5}$; Appendix~\ref{sec:confirmation} reports an independent evaluation of the smaller constant $.01$ used in the main experiments. Exact population covariances evaluate each fit, so the target has no additional noise from a simulated test set.

\subsubsection{Design and preprocessing}\label{sec:additional-design}

The initial bandwidth study uses $n\in\{160,320,640\}$ and 32 independent repetitions in each of seven settings. Four settings have $(\gamma_x,\gamma_y)=(.2,.6)$ and $\rho\in\{0,.5,(.12)^{1/4},.8\}$. These values correspond to independence, a weak signal, the recovery threshold in \eqref{eq:threshold} (the critical setting), and a strong signal, respectively. The other three settings use $\rho=.8$. In the balanced and wide settings the views are spherical, with ratios $(.4,.4)$ and $(1.2,.1)$, respectively. In the wide setting the first view has more variables than observations ($p>n$). In the anisotropic setting the ratios are $(.2,.6)$ and the marginal covariance matrices are diagonal with eigenvalues geometrically spaced from $.3$ to $3$ in the first view and in reverse order in the second. Dimensions are rounded to integers. We set
\[
\Sigma_{xy}=\rho\Sigma_{xx}^{1/2}u_\star v_\star^\top\Sigma_{yy}^{1/2},
\qquad u_\star=p^{-1/2}\mathbf 1_p,\quad v_\star=q^{-1/2}\mathbf 1_q.
\]
All data are sample centered; features are not sample standardized.

The penalty grid is the Cartesian product of seven geometrically spaced values from $.03$ to $3$. The baseline bandwidth is $\eta_n=.02n^{-1/5}$, with the constant chosen in exploratory experiments and fixed before this study. We also evaluate the prespecified alternative $.05n^{-1/5}$ and the unsmoothed correction. Neither bandwidth is selected using the evaluation targets. Sections~\ref{sec:calibration-diagnostic} and~\ref{sec:confirmation} examine a smaller constant in subsequent diagnostic and independent evaluation studies.

Positive bias persisted at $n=640$, especially when one view had more variables than observations. To examine whether it decreased with sample size, we added 32 repetitions at $n=1280$ in all seven settings, keeping the procedure and bandwidth unchanged. All runs are retained, including large errors and boundary selections.

\subsubsection{Squared training correlation and estimation error after selection}

\begin{figure}[tbp]
\centering
\includegraphics[width=.98\textwidth]{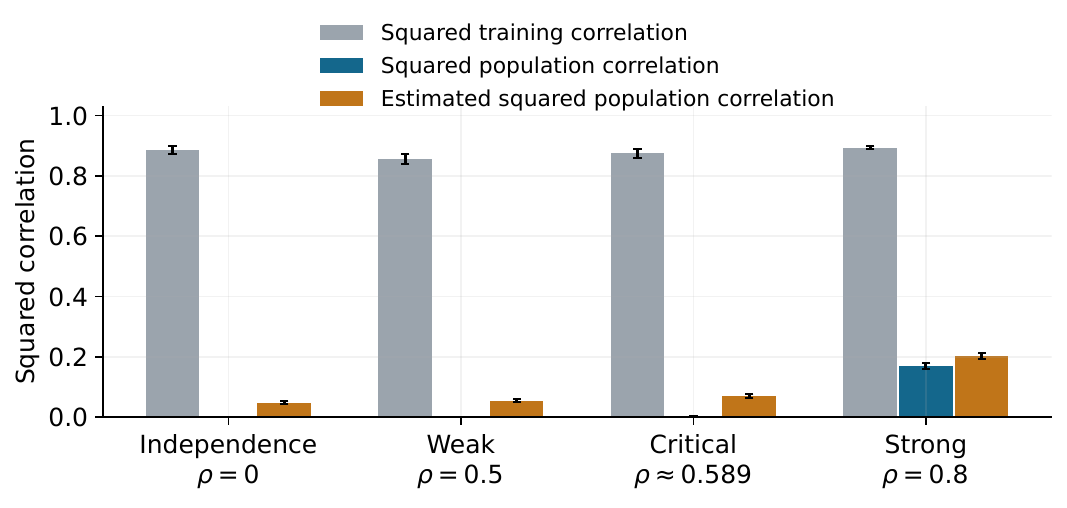}
\caption{Squared training correlation and squared population correlation for the pair selected by the smoothed correction, with $n=640$ and aspect ratios $(.2,.6)$. Bars show averages over 32 independent repetitions; error bars are Monte Carlo standard errors. The population target is calculated exactly from the generating covariance. The estimate still differs from $Q_n$ at this sample size, particularly for weak and critical signals.}
\label{fig:training}
\end{figure}

Figure~\ref{fig:training} compares three quantities for the same pair selected by the smoothed correction. The squared training correlation is much larger than its population counterpart, including under independence. The correction removes much of this optimism, but positive finite-sample bias remains.

Table~\ref{tab:fresh} reports the squared population correlation of the selected fit, absolute estimation error, and grid regret at $n=640$. Under independence every fit has $Q_n=0$, so regret is zero for any selection rule. With a weak signal the mean $Q_n$ of the selected fit is only $.0003$, yet the mean absolute estimation error is $.0545$.

\begin{table}[tp]
\caption{Estimation error and grid regret after penalty selection at $n=640$ with $\eta_n=.02n^{-1/5}$.}
\label{tab:fresh}
\centering
\small
\begin{tabular*}{\linewidth}{@{\extracolsep{\fill}}lccc@{}}
\toprule
Setting & $Q_n(\widehat\lambda_n)$ & Absolute estimation error & Grid regret\\
\midrule
Independence & $.0000$ $(.0000)$ & $.0476$ $(.0050)$ & $.0000$ $(.0000)$\\
Weak signal & $.0003$ $(.0001)$ & $.0545$ $(.0054)$ & $.0008$ $(.0002)$\\
Critical & $.0039$ $(.0010)$ & $.0662$ $(.0056)$ & $.0060$ $(.0011)$\\
Strong & $.1699$ $(.0086)$ & $.0478$ $(.0067)$ & $.0165$ $(.0029)$\\
Balanced views & $.1277$ $(.0097)$ & $.0678$ $(.0075)$ & $.0298$ $(.0049)$\\
Wide view ($p>n$) & $.0787$ $(.0079)$ & $.0832$ $(.0086)$ & $.0489$ $(.0070)$\\
Anisotropic & $.1080$ $(.0090)$ & $.0503$ $(.0056)$ & $.0231$ $(.0042)$\\
\bottomrule
\end{tabular*}
\par\raggedright\textit{Note.} We maximize the smoothed estimate over the 49-point grid. We evaluate $|\widehat Q_{\eta,n}-Q_n|$ at the selected penalties and measure regret relative to the largest $Q_n$ on the grid. Entries are means over 32 independent datasets per setting, with Monte Carlo standard errors in parentheses.\par
\end{table}

\begin{figure}[tbp]
\centering
\includegraphics[width=.99\textwidth]{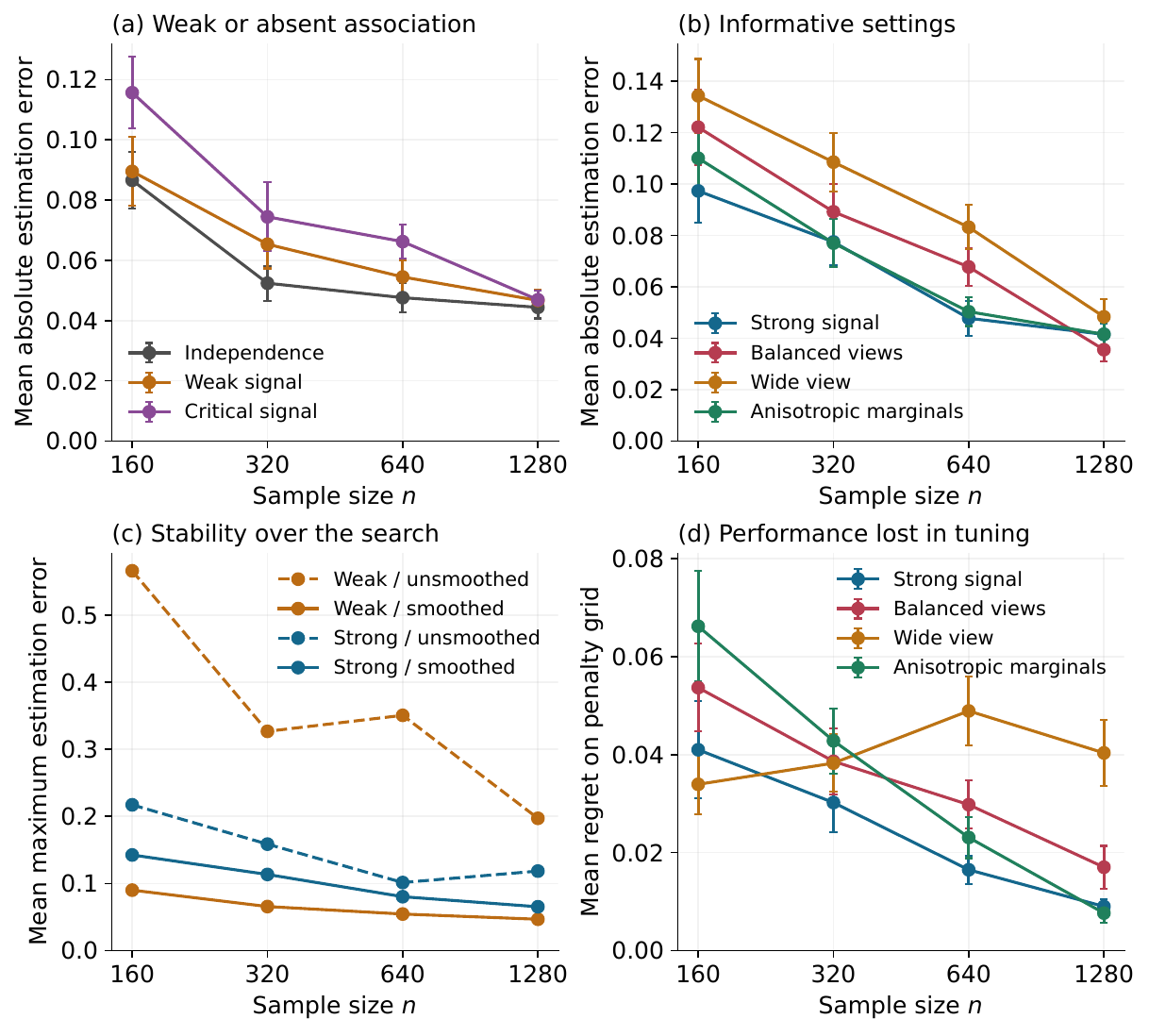}
\caption{Estimation after selecting the penalties. Panels (a) and (b) show the mean absolute difference between the estimate and the squared population correlation of the selected fit. Panel (c) compares the mean maximum error on the 49-point grid for the unsmoothed and smoothed corrections. Panel (d) shows the mean loss relative to the best population fit on that grid. The bandwidth is fixed at $.02n^{-1/5}$. Error bars, where shown, are Monte Carlo standard errors from 32 repetitions. The study at $n=1280$ was added after observing bias at the smaller sample sizes. All maxima are over the finite grid.}
\label{fig:selection}
\end{figure}

Figure~\ref{fig:selection} shows how estimation error and tuning regret vary with sample size. With weak or absent signal, maximizing the unsmoothed criterion can select large artificial peaks. In panel (c), smoothing reduces the maximum grid error under weak signal, although it need not improve the estimate at every fit. At $n=640$, mean absolute error and mean regret are $.0832$ and $.0489$ in the wide setting ($p>n$), compared with $.0478$ and $.0165$ in the strong-signal setting with $(\gamma_x,\gamma_y)=(.2,.6)$. These results support distinguishing correlation estimation error from tuning regret.

\begin{samepage}
The larger smoothing constant increases finite-sample bias in several settings. For example, at $n=640$ the mean absolute estimation error after selection under independence rises from $.0476$ to $.0954$, and in the wide setting from $.0832$ to $.1816$. The bandwidth constant therefore matters at these sample sizes, even though both choices satisfy the asymptotic conditions.
\par\end{samepage}

At $n=1280$, the wide setting has mean absolute error $.0483$, while its mean regret remains $.0403$. In the strong-signal setting these quantities are $.0415$ and $.0090$. Under independence the mean reported squared correlation is still $.0444$, although the true target is zero. The larger sample therefore improves several measures without eliminating the remaining estimation bias.

\subsubsection{Asymptotic smoothing bias}
\label{sec:smoothing-illustration}

\begin{figure}[!htbp]
\centering
\includegraphics[width=.98\textwidth]{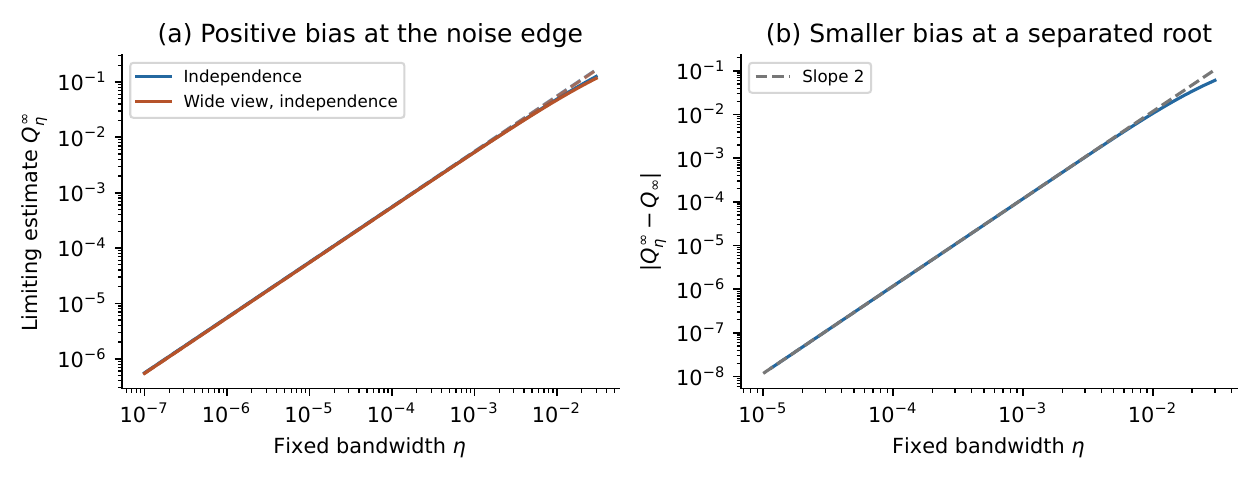}
\caption{The fixed-bandwidth limit in
Proposition~\ref{prop:smoothing-bias}, with penalties $(.2,.2)$.
Solid curves are obtained by continuing the scalar bulk equations to
$s+\mathrm i\eta$. Panel (a) uses independent views, with aspect ratios
$(.2,.6)$ in blue and $(1.2,.1)$ in orange; the two curves nearly
coincide. The squared population correlation is zero. Dashed curves are
the analytic leading terms proportional to $\eta$ in
\eqref{eq:edge-smoothing-bias}. Panel (b) uses $(.2,.6)$ and $\rho=.8$,
which gives a separated root. The dashed line is proportional to
$\eta^2$ and matches the solid curve at one point.
Both panels show deterministic limits as $n\to\infty$ at each fixed bandwidth.}
\label{fig:smoothing-limit}
\end{figure}

Figure~\ref{fig:smoothing-limit}(a) illustrates a source of positive
estimation bias that persists in the proportional limit when the
bandwidth is held fixed. Under independence with aspect ratios
$(.2,.6)$, the coefficient of $\eta$ is approximately $5.5536$.
For the numerical bandwidth
$\eta=.02\times 1280^{-1/5}\approx.004782$, the leading term is $.0266$
and the full fixed-bandwidth limit is $.0246$, although the target is
zero. Here $1280$ only specifies a bandwidth at which to evaluate the
deterministic curve; these values are not predictions of a finite-sample
mean. The bias diagnostics in
Section~\ref{sec:calibration-diagnostic} additionally involve sampling
variation and, for selected fits, optimization over penalties. Keeping
the penalties fixed and taking the limits in the stated order isolates
the effect of smoothing itself.

\subsubsection{A paired diagnostic of estimation error}\label{sec:calibration-diagnostic}

Positive bias can be present at fixed penalties and can increase when the same data are used for estimation and selection. We use a separate experiment to distinguish these effects. The experiment uses three spherical settings: independence and strong association at $(\gamma_x,\gamma_y)=(.2,.6)$, with $\rho=0$ and $.8$, respectively; and the wide setting $(\gamma_x,\gamma_y,\rho)=(1.2,.1,.8)$. For each setting and $n\in\{320,1280\}$, we generate 16 independent pairs of datasets. Thus there are 32 datasets per setting and sample size, and 192 datasets in total. The datasets are generated independently of the preceding experiments, with the design and all bandwidths specified in advance.

For each dataset, we retain the complete 49-point penalty surface and a separate fit at fixed penalties $(.2,.2)$. The same fitted directions are evaluated by the unsmoothed correction and by $\eta_n=cn^{-1/5}$ for $c\in\{.01,.02,.05\}$. Three evaluation policies are compared. The fixed policy always uses $(.2,.2)$. Under independent selection, a dataset is evaluated at the penalties selected by its independently generated partner. Under same-data selection, it is evaluated at its own maximizer. Both directions of every pair are used. Consequently the empirical distribution of selected penalty pairs is exactly the same under independent and same-data selection; their contrast measures the effect of coupling the selected penalties to the dataset being evaluated. This is an experimental control, not a proposed procedure requiring an additional dataset. We average the two observations in each pair before computing Monte Carlo standard errors across the 16 independent pairs.

\begin{figure}[tbp]
\centering
\includegraphics[width=.99\textwidth]{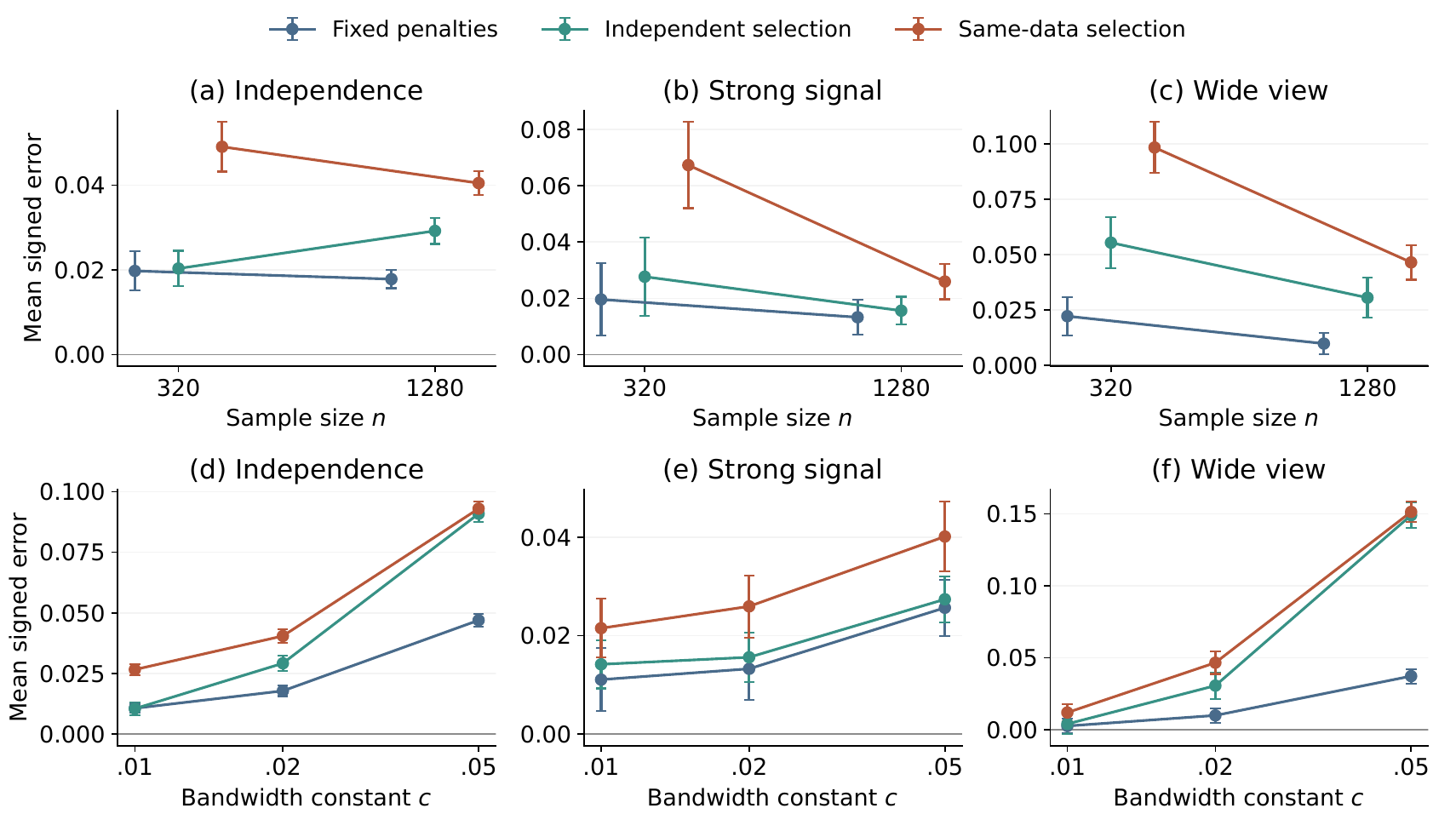}
\caption{Estimation error before and after penalty selection. We compare fixed penalties with penalties selected on an independent dataset or on the same dataset. Points show the mean signed error $\widehat Q_{\eta,n}-Q_n$. Panels (a)--(c) vary $n$ at $c=.02$. Panels (d)--(f) vary $c$ at $n=1280$. Error bars give one Monte Carlo standard error across 16 independent dataset pairs. Both selection rules have the same empirical penalty distribution. Changing $c$ can change the selected fit but leaves each candidate fit unchanged.}
\label{fig:calibration-selection}
\end{figure}

Figure~\ref{fig:calibration-selection}(a)--(c) and Table~\ref{tab:calibration-paired} show positive mean error in estimated squared correlation even at fixed penalties. For example, at $n=1280$ with $c=.02$, the mean signed error under independence is $.0178$ at fixed penalties and $.0292$ under independent selection. Coupling selection and estimation adds $.0113$, with paired standard error $.0027$. The corresponding increments are $.0103$ $(.0033)$ in the strong-signal setting and $.0160$ $(.0042)$ in the wide setting. Independent selection therefore reduces the mean signed error in these examples, while substantial pointwise error remains. The strong and wide differences in absolute error, $.0015$ $(.0023)$ and $.0059$ $(.0048)$, show no clear improvement.

\begin{table}[!htbp]
\caption{Mean signed error in estimated squared correlation at $n=1280$ with $\eta_n=.02n^{-1/5}$.}
\label{tab:calibration-paired}
\centering
\small
\begin{tabular*}{\linewidth}{@{\extracolsep{\fill}}lcccc@{}}
\toprule
Setting & \shortstack{Fixed\\penalties} & \shortstack{Independent\\selection} & \shortstack{Same-data\\selection} & \shortstack{Same-data minus\\independent selection}\\
\midrule
Independence & $.0178$ $(.0022)$ & $.0292$ $(.0031)$ & $.0405$ $(.0027)$ & $.0113$ $(.0027)$\\
Strong & $.0133$ $(.0063)$ & $.0156$ $(.0050)$ & $.0260$ $(.0063)$ & $.0103$ $(.0033)$\\
Wide view & $.0098$ $(.0050)$ & $.0306$ $(.0091)$ & $.0465$ $(.0078)$ & $.0160$ $(.0042)$\\
\bottomrule
\end{tabular*}
\par\raggedright\textit{Note.} Signed error is $\widehat Q_{\eta,n}-Q_n$. For each rule, we average the two errors in each pair of datasets. The last column compares the two selection rules within each pair. Parentheses give Monte Carlo standard errors over 16 independent pairs per setting.\par
\end{table}

\begin{figure}[tbp]
\centering
\includegraphics[width=.94\textwidth]{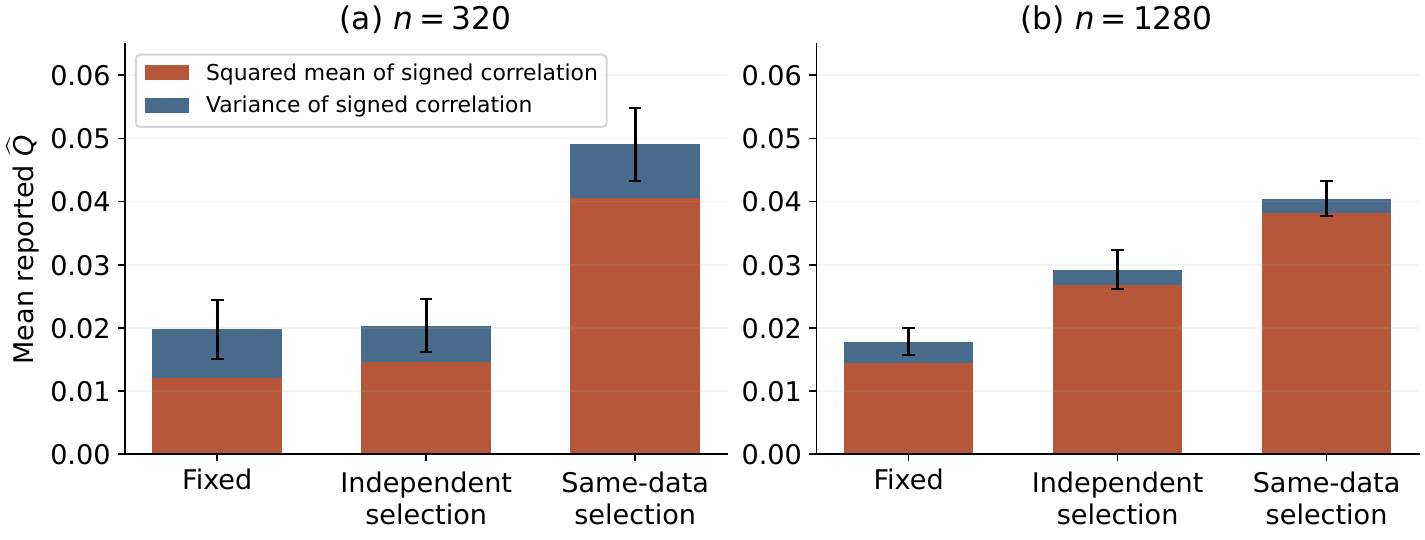}
\caption{Decomposition of the mean reported squared correlation under independence at (a) $n=320$ and (b) $n=1280$. Bars show the squared empirical mean and empirical variance of the signed corrected correlation at $\eta_n=.02n^{-1/5}$ on a common scale. Error bars give one Monte Carlo standard error for the total across independent pairs of datasets. The squared mean dominates at $n=1280$, even at fixed penalties.}
\label{fig:calibration-null}
\end{figure}

Under independence, the signed corrected correlation helps explain the
bias in the squared estimate. Following \eqref{eq:smoothed-estimator}, define
\[
\widehat r_\eta=
\begin{cases}
(\widehat M_\eta)_{12}/\sqrt{(\widehat M_\eta)_{11}(\widehat M_\eta)_{22}},
 & s_n>0,\ (\widehat M_\eta)_{11}>0,\ (\widehat M_\eta)_{22}>0,\\
0, & \text{otherwise}.
\end{cases}
\]
Then $\widehat r_\eta^2=\widehat Q_{\eta,n}$ on every dataset. With bars
denoting averages over the 32 evaluated datasets, this gives
\[
\overline{\widehat Q}_{\eta,n}
=\bigl(\overline{\widehat r}_\eta\bigr)^2
+\overline{\bigl(\widehat r_\eta-\overline{\widehat r}_\eta\bigr)^2}.
\]
At $n=1280$ and $c=.02$, fixed penalties give $.01781=.01436+.00345$, while same-data selection gives $.04047=.03823+.00224$. Thus the squared empirical mean of $\widehat r_\eta$ accounts for most of the mean reported squared correlation in these runs. We also see overestimation of the covariance. The mean error $\{(\widehat M_\eta)_{12}-(M_n)_{12}\}/\sqrt{(M_n)_{11}(M_n)_{22}}$ is $.1170$ at fixed penalties and $.1797$ after same-data selection. Figure~\ref{fig:calibration-null} shows the decomposition at (a) $n=320$ and (b) $n=1280$. The identity describes these simulations and does not isolate every source of bias.

Panels (d)--(f) of Figure~\ref{fig:calibration-selection} compare bandwidths on the same datasets. At fixed penalties and $n=1280$, increasing $c$ from $.01$ to $.02$ increases the mean signed error in estimated squared correlation by $.00719$ $(.00093)$ under independence, $.00220$ $(.00025)$ under strong association, and $.00735$ $(.00049)$ in the wide setting. Under independence at the same fixed penalties, the mean signed correlation $\widehat r_\eta$ increases from $.0669$ to $.1199$ to $.2131$ as $c$ increases through $.01,.02,.05$, while its empirical variance decreases from $.00615$ to $.00345$ to $.00155$. Smoothing therefore has a visible bias--variance tradeoff at these sample sizes. Without smoothing, the mean reported squared correlation after selection under independence is $.2621$ at $n=1280$.

These comparisons show bias at fixed penalties and additional optimism when estimation and selection use the same data. They also suggest examining $.01$ in an independent study. The three settings and 16 independent pairs per setting are sufficient to illustrate these effects, but do not establish a generally preferable bandwidth or its rate of convergence.

\subsubsection{Independent evaluation of a smaller bandwidth}\label{sec:confirmation}

The diagnostic experiments suggested one smaller constant, $c=.01$.
We fixed this candidate and the baseline $c=.02$ before generating
a separate evaluation study. The study uses 64 independent datasets
in each of five settings: independence, the recovery threshold, strong
association, unequal dimensions with $p>n$, and anisotropic marginals.
At each of $n=640$ and $1280$, this gives 320 datasets and hence 640 in
total. Section~\ref{sec:additional-design} defines these settings. We refer to the setting with $p>n$ as the wide setting.
The simulations are independent of the preliminary studies. All methods
use the same datasets and centering convention. The two tuning rules search
the same 49-point grid; fixed and spectral fits use their own penalties.
The critical and anisotropic settings extend the three diagnostic
examples. Neither the bandwidth nor the search grid is
changed after inspecting these results.

We compare the two selected fits, a fixed ridge fit, and the spectral
procedure of \citet{du2026optimal}. The latter is also evaluated using
the implied penalties in \eqref{eq:spectral-penalties}, at both
bandwidths. In the spherical settings, this is an application of
Corollary~\ref{cor:spectral-assessment}; the anisotropic comparison is
empirical. Population covariances are used only for evaluation.
Paired Monte Carlo standard errors use the 64 independent datasets in
each setting. The repetition count was fixed in advance using the
variability of paired differences in the preliminary experiments.

\begin{figure}[tbp]
\centering
\includegraphics[width=.99\textwidth]{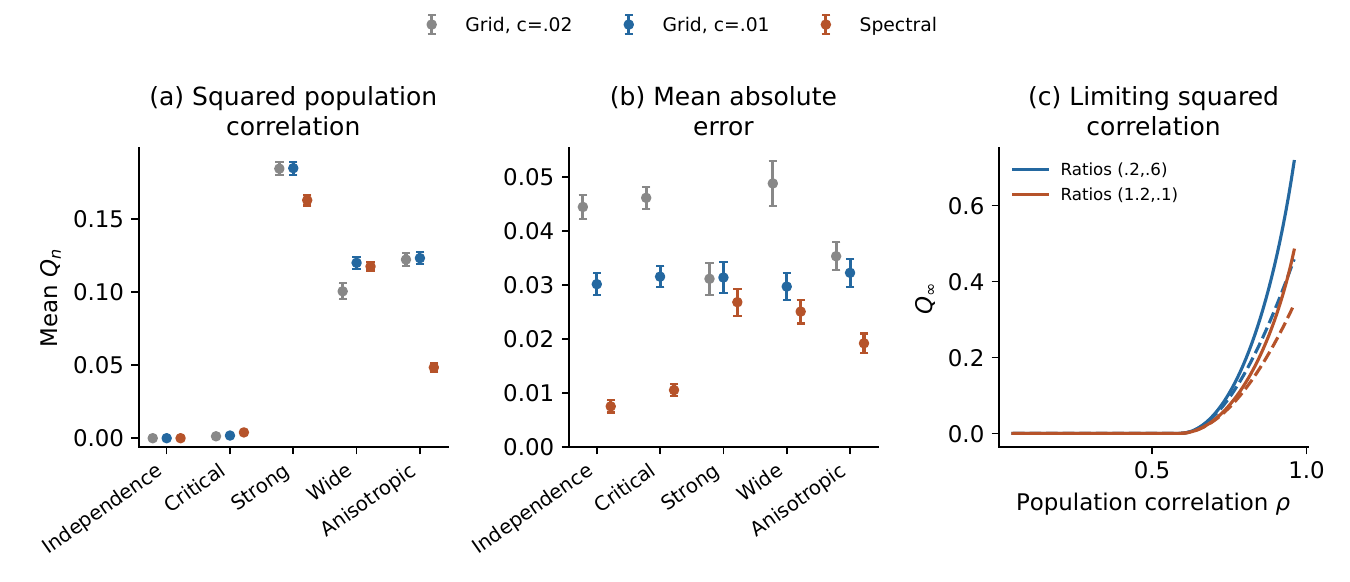}
\caption{Independent evaluation of bandwidth choice and comparison with the spectral rule.
Panels (a) and (b) show the mean squared population correlation and
mean absolute estimation error, respectively, over 64 new datasets
per setting at $n=1280$. Error bars show one Monte Carlo standard error. The spectral fit is
evaluated at its implied ridge penalties using $c=.01$.
Panel (c) shows the limiting squared population correlation for
the oracle ridge rule (solid) and the spectral rule (dashed).
For the dashed curve, put $\kappa=(\gamma_x\gamma_y)^{1/4}$.
The limit is zero for $\rho\le\kappa$. For $\rho>\kappa$, solve
$s(t\gamma_x,t\gamma_y)=\kappa$ for $t$ using the ridge representation
in \eqref{eq:spectral-ridge-identity}, then evaluate
$Q_\infty(t\gamma_x,t\gamma_y)$ from Proposition~\ref{prop:performance}. The oracle bound is asymptotic; it does not order individual
finite-sample fits.}
\label{fig:confirmation}
\end{figure}

Panels (a) and (b) of Figure~\ref{fig:confirmation} summarize the simulations. Panel (c) compares the limiting squared population correlations of oracle ridge and the spectral rule. Table~\ref{tab:confirmation} reports paired differences in squared population correlation and absolute estimation error at $n=1280$.

\begin{table}[!htbp]
\caption{Paired differences in squared population correlation and absolute estimation error at $n=1280$.}
\label{tab:confirmation}
\centering
\small
\begin{tabular*}{\linewidth}{@{\extracolsep{\fill}}lccc@{}}
\toprule
 & \multicolumn{2}{c}{$c=.01$ minus $c=.02$} & $c=.01$ minus spectral\\
\cmidrule(lr){2-3}\cmidrule(lr){4-4}
Setting & $\Delta Q_n$ & Change in absolute error & $\Delta Q_n$\\
\midrule
Independence & $.0000$ $(.0000)$ & $-.0143$ $(.0009)$ & $.0000$ $(.0000)$\\
Critical & $.0005$ $(.0003)$ & $-.0146$ $(.0009)$ & $-.0021$ $(.0006)$\\
Strong & $.0003$ $(.0002)$ & $.0002$ $(.0004)$ & $.0219$ $(.0022)$\\
Wide view & $.0195$ $(.0038)$ & $-.0191$ $(.0039)$ & $.0025$ $(.0025)$\\
Anisotropic & $.0010$ $(.0009)$ & $-.0031$ $(.0012)$ & $.0748$ $(.0036)$\\
\bottomrule
\end{tabular*}
\par\raggedright\textit{Note.} Positive $\Delta Q_n$ and negative changes in absolute estimation error favor the grid search with $c=.01$. Entries are means of paired differences over 64 independent datasets per setting, with Monte Carlo standard errors in parentheses.\par
\end{table}

\begin{samepage}
The clearest improvement is in the wide setting. At $n=1280$,
decreasing $c$ from $.02$~to~$.01$ increases the mean squared population correlation
from $.1005$ to $.1200$ and decreases mean absolute estimation error
from $.0489$ to $.0297$. The paired differences are $.0195$ $(.0038)$
and $-.0191$ $(.0039)$, respectively. Mean grid regret falls from
$.0349$ to $.0154$, and the fraction of boundary selections falls
from $57.8\%$ to $40.6\%$. At $n=640$, the difference in mean $Q_n$
is $.0205$ $(.0041)$ and the difference in mean absolute error is
$-.0333$ $(.0040)$.
\par\end{samepage}

The smaller bandwidth reduces mean absolute error at $n=1280$ by
$.0143$ $(.0009)$ under independence and $.0146$ $(.0009)$ at the
critical signal. In the strong signal setting the difference in mean
$Q_n$ is $.0003$ $(.0002)$, and the difference in mean absolute error
is $.0002$ $(.0004)$. The anisotropic example shows a modest reduction
in absolute error, $-.0031$ $(.0012)$, without a clear change in mean $Q_n$.
These results support the use of $c=.01$ in the examined settings.
They do not identify an optimal bandwidth or establish that one
constant is preferable for every covariance structure.

Estimation after selection remains imperfect. Under independence,
the mean reported value at $c=.01$ is $.0302$, despite a target of
zero. At the critical signal, mean reported and actual values are
$.0334$ and $.0018$. The selected penalties lie on the grid boundary in $75.0\%$
of datasets under independence and $78.1\%$ at the recovery threshold. A smaller bandwidth
therefore reduces the observed distortion without eliminating
finite-sample bias near the noise edge.

We compare the squared population correlations of the selected ridge
and spectral fits separately from their estimation errors. At $n=1280$,
the mean $Q_n$ for ridge with $c=.01$ exceeds that for the spectral fit
by $.0219$ $(.0022)$ in the strong spherical setting. In the wide setting
the difference of $.0025$ $(.0025)$ gives no clear ordering.
At criticality the spectral fit has a small advantage of
$.0021$ $(.0006)$, although both targets tend to zero. Applying our
correction to the spectral fit gives a mean absolute error of $.0075$ under
independence and errors of $.0105$, $.0268$, and $.0251$ in the critical,
strong, and wide settings, respectively. These errors are smaller than for the corresponding fits selected
on the grid, but they concern different fitted pairs and do
not isolate selection bias. In the anisotropic example, the spectral fit
has a lower mean squared population correlation than tuned ridge.
The spherical model guarantee for the spectral rule assumes identity
marginal covariances and does not cover this example.

The five-fold cross-validation and timing comparisons in
Appendix~\ref{app:additional-numerics} use a
smaller paired study and do not establish statistical equivalence.

\subsubsection{Bandwidth sensitivity of estimation and tuning}
\label{sec:bandwidth-crossed}

In a post hoc analysis of the independent evaluation study, we distinguish
sensitivity of the correlation estimate from changes in the selected fit.
Both bandwidths were evaluated at every grid candidate in all 640
datasets, so this comparison requires no additional data or fits.

Put $c_1=.01$ and $c_2=.02$, and let $\widehat\lambda_j$ maximize the
criterion with constant $c_j$ on the original grid. Recall from
Appendix~\ref{sec:bandwidth-sensitivity} that $\widehat Q_n^{(c_j)}$ denotes
the corresponding estimate. Define its signed error at a candidate by
$e_j(\lambda)=\widehat Q_n^{(c_j)}(\lambda)-Q_n(\lambda)$.
The change in their signed estimation errors satisfies the exact identity
\begin{equation}\label{eq:bandwidth-error-decomposition}
e_1(\widehat\lambda_1)-e_2(\widehat\lambda_2)
=\underbrace{e_1(\widehat\lambda_2)-e_2(\widehat\lambda_2)}_{\text{at fixed fit}}
+\underbrace{e_1(\widehat\lambda_1)-e_1(\widehat\lambda_2)}_{\text{from reselection}}.
\end{equation}
The first term holds the baseline selected fit fixed. The second changes
the selected fit while keeping the bandwidth at its smaller value.
Reversing this order gives different intermediate terms. This is an
arithmetic decomposition of signed errors. The comparison using an
independent dataset in Section~\ref{sec:calibration-diagnostic} separately examines
dependence between selection and estimation.

\begin{table}[!htbp]
\caption{Changes in signed estimation error and squared population correlation when $c$ decreases from $.02$ to $.01$ at $n=1280$.}
\label{tab:bandwidth-crossed}
\centering
\small
\begin{tabular*}{\linewidth}{@{\extracolsep{\fill}}lccc@{}}
\toprule
 & \multicolumn{2}{c}{Change in signed error} & \\
\cmidrule(lr){2-3}
Setting & At fixed fit & From reselection & $\Delta Q_n$\\
\midrule
Independence & $-.0165$ $(.0008)$ & $.0022$ $(.0005)$ & $.0000$ $(.0000)$\\
Critical & $-.0163$ $(.0009)$ & $.0017$ $(.0005)$ & $.0005$ $(.0003)$\\
Strong & $-.0019$ $(.0002)$ & $-.0003$ $(.0002)$ & $.0003$ $(.0002)$\\
Wide view & $-.0177$ $(.0023)$ & $-.0139$ $(.0030)$ & $.0195$ $(.0038)$\\
Anisotropic & $-.0047$ $(.0006)$ & $-.0009$ $(.0009)$ & $.0010$ $(.0009)$\\
\bottomrule
\end{tabular*}
\par\raggedright\textit{Note.} The two terms in \eqref{eq:bandwidth-error-decomposition} measure the effect of changing $c$ at the fit selected with $c=.02$ and then reselecting with $c=.01$. The last column gives $\Delta Q_n=Q_n(\widehat\lambda_1)-Q_n(\widehat\lambda_2)$. Entries are means over 64 independent datasets per setting, with paired Monte Carlo standard errors in parentheses.\par
\end{table}

Table~\ref{tab:bandwidth-crossed} shows that under independence and at the
critical signal, most of the reduction in signed error comes from changing
the estimate at the same fit. Reselecting the penalties partially offsets
this reduction. In the wide setting, both terms reduce mean signed error,
and the selected fit also has higher squared population correlation.
The two terms sum to the change in mean signed error, whereas
Table~\ref{tab:confirmation} reports the change in mean absolute error.
In the strong-signal setting, for example, both terms are negative, yet
mean absolute error changes by only $.0002$ with paired standard error $.0004$.

Sensitivity alone does not certify accuracy. For the fit selected with bandwidth constant $.01$
in the strong setting at $n=1280$, the mean absolute difference between
estimates is $.0019$, while the primary mean absolute error is $.0314$.
Nearly equal estimates can therefore share appreciable error. These
comparisons leave automatic bandwidth choice unresolved; the anisotropic
example is outside the consistency guarantee for the smoothed estimator in the spherical model.

\subsubsection{Scope of the numerical evidence}

The anisotropic experiment shows that the correction can be useful beyond the spherical model. Its theoretical justification would require verifying the uniform separation condition in Theorem~\ref{thm:general}, which has not been established for this grid. Across the experiments, the main difficulties are finite-sample bias near the recovery threshold, sensitivity to bandwidth, and larger errors when one view has more variables than observations.
\subsection{Additional numerical comparisons}\label{app:additional-numerics}

The following comparisons support the numerical results in
Section~\ref{sec:numerics}. We examine the two approximations in the
covariance correction, verify the formula for population performance from
Section~\ref{sec:performance}, and compare the selected fits with
validation and other fitted pairs. The data analysis has a separate
description in Appendix~\ref{app:section9}.

\subsubsection{A comparison of the two approximations}\label{sec:mechanism-details}

We use three one-pair Gaussian settings: $(\gamma_x,\gamma_y,\rho)$ equal
to $(.4,.4,.8)$, $(.1,1.2,.85)$, and $(.2,.6,0)$. In the first two,
penalties are fixed at $\lambda_j=\gamma_j(1-\rho^2)/\rho^2$ for this
diagnostic; the last uses $(\lambda_x,\lambda_y)=(.2,.6)$. The use of
population parameters specifies informative examples and is not a tuning
rule. We generate 24 independent datasets for each setting and each
$n\in\{80,160,320\}$, for 216 datasets in total. All data are sample
centered, with covariance divisor $n$ and trace divisor $n-1$.

To isolate the approximations, we put all deleted directions on the
scale $w_1^\top B_\lambda k_i=1$ used in
\eqref{eq:loo-correction}. We compute their scores using observations centered by the means of the
full sample. The resulting exact deletion calculation is a diagnostic:
its scale depends on the full fit, so it is not an independent
leave-one-out estimate of $Q_n$. The formulas below also give a comparison using directions normalized
from retained observations alone.

For the calculations in Section~\ref{sec:mechanism}, write $\bar x,\bar y$ for the sample means
and $\nu=n-1$. Set
\[
 U_i=\nu^{-1/2}\operatorname{diag}(x_i-\bar x,y_i-\bar y),
 \qquad r_i=\sqrt\nu\,U_i^\top w_1,
 \qquad G_i(t)=U_i^\top R(t)U_i.
\]
Here the rectangular block diagonal matrix $U_i$ has two columns,
$r_i$ is the pair of centered scores from the full fit, and $R(t)$ is the
reduced spectral inverse defined in Section~\ref{sec:loo-identity}.
Deleting observation $i$ and recomputing the means gives exactly
$C_i=C-U_iJU_i^\top$ and $B_i=B_\lambda-U_iU_i^\top$ when the covariance
divisor remains $n$. We compute the leading root $t_i$ and a corresponding
eigenvector $w_{-i}$ by a generalized eigendecomposition, normalizing it
so that $w_{-i}^\top B_iw_{-i}=1$ as in Appendix~\ref{app:separated}.
If $t_i$ differs from every full-sample root $d_k$ with $k\ge2$ and
$I_2+G_i(t_i)E_{t_i}$ is invertible, then $w_1^\top B_\lambda w_{-i}\ne0$.
In this case put $k_i=w_{-i}/(w_1^\top B_\lambda w_{-i})$.
Where the indicated inverses exist, the three score pairs are
\begin{equation}\label{eq:mechanism-stages}
\begin{aligned}
r_i^{\mathrm{del}}
 &=\sqrt\nu\,U_i^\top k_i
   =\{I_2+G_i(t_i)E_{t_i}\}^{-1}r_i,\\
 r_i^{\mathrm{row}}
 &=\{I_2+G_i(s_n)E_{s_n}\}^{-1}r_i,\\
 r_i^{\mathrm{trace}}
 &=(I_2+G_0E_{s_n})^{-1}r_i,
 \qquad G_0=\frac1n\sum_{i=1}^nG_i(s_n).
\end{aligned}
\end{equation}
We also evaluate the first-order expression
$r_i^{\mathrm{first}}=\{I_2-G_i(s_n)E_{s_n}\}r_i$.
For each of the four corrections, we average the outer products of the
score pairs over the $n$ observations and compute the corresponding
squared correlation. Write $Q^{\mathrm{del}}$ for the result with exact
deletion and $Q^{\mathrm{trace}}$ for the result with the trace correction.
At a tied leading root or a singular trace correction, we set
$r_i^{\mathrm{trace}}=0$ for every $i$.
As in Step~3 of Section~\ref{sec:estimation-procedure}, we set
$Q^{\mathrm{trace}}=0$ if the leading root or either estimated variance is zero.
Thus the average outer product for the trace correction equals $\widehat M_0$ and $Q^{\mathrm{trace}}=\widehat Q_{0,n}$ on every dataset.

To score the omitted observation, we subtract the mean of the retained observations.
This multiplies the scores in \eqref{eq:mechanism-stages} by $n/(n-1)$
without changing the squared correlations. We omit this factor throughout
to keep the covariances on the scale of $\widehat M_0$ and $M_n$.
We also compute ordinary
leave-one-out (LOO) scores after separately normalizing the two deleted
coefficient blocks to Euclidean norm one. That normalization uses
retained data alone. For the resulting omitted score pairs $(u_i,v_i)$,
we compute $(\sum_i u_iv_i)^2/\{(\sum_i u_i^2)(\sum_i v_i^2)\}$.
This quantity is invariant under simultaneous sign changes of both scores
in any row. It can differ from
$Q^{\mathrm{del}}$ at finite sample sizes because the scales vary with
the omitted observation.

All repetitions, including those with small gaps, are retained.

\begin{table}[t]
\caption{Comparison of squared correlation estimates at fixed penalties and $n=320$.}
\label{tab:mechanism}
\centering
\small
\begin{tabular*}{\linewidth}{@{\extracolsep{\fill}}lccc@{}}
\toprule
Quantity or estimator & Equal dimensions & Unequal dimensions & Independence\\
\midrule
Population target $Q_n$ & $.1440$ $(.0132)$ & $.2172$ $(.0079)$ & $.0000$ $(.0000)$\\
Exact deletion & $.1971$ $(.0278)$ & $.1809$ $(.0177)$ & $.0420$ $(.0136)$\\
First-order correction & $.5344$ $(.0225)$ & $.7284$ $(.0099)$ & $.1557$ $(.0170)$\\
Full-root correction & $.2257$ $(.0356)$ & $.1799$ $(.0179)$ & $.0721$ $(.0402)$\\
Trace correction & $.1675$ $(.0186)$ & $.1857$ $(.0179)$ & $.0200$ $(.0047)$\\
Ordinary leave-one-out & $.1671$ $(.0186)$ & $.1815$ $(.0177)$ & $.0217$ $(.0047)$\\
\bottomrule
\end{tabular*}
\par\raggedright\textit{Note.} Entries are means over 24 independent datasets per setting, with Monte Carlo standard errors in parentheses. Exact deletion and the full-root correction use the common scale in \eqref{eq:mechanism-stages}. Ordinary leave-one-out normalizes each coefficient block from the deleted fit to unit Euclidean norm.\par
\end{table}

The means in Table~\ref{tab:mechanism} do not reveal every instability.
At $n=320$ in the example with equal dimensions, the median absolute changes from
root replacement and trace averaging are $.0006$ and $.0051$; their
means are $.0297$ and $.0652$. In one repetition, the gap in the full sample is
$.0025$. The largest change in the leading root after deleting one observation is nearly twice that gap.
The squared correlations for exact deletion, the full-root correction and trace
averaging are $.7074$, $.7979$ and $.0145$, respectively, for a population
target of $.1458$. Ordinary LOO with each coefficient block normalized to
unit Euclidean norm gives $.0173$. This illustrates the role of normalization and stability:
even an exact deletion calculation can differ substantially from the
population target.

Under independence at $n=320$, the largest absolute difference between
the full-root row correction and trace averaging is $.9030$. All
computed quantities remain finite. Across the study, the smallest singular value
of $I_2+G_i(s_n)E_{s_n}$ was as low as $5.0\times10^{-4}$,
compared with a minimum of $.2242$ for $I_2+G_0E_{s_n}$.
Inverting the individual matrices can therefore amplify the
error from replacing the deleted root by $s_n$.

\subsubsection{Numerical verification of the performance limit}\label{sec:performance-check}

As a finite-sample check, we generated 16 independent Gaussian datasets for each of four configurations at each sample size, $n=320$ and $n=960$. Table~\ref{tab:performance-check} gives the results at $n=960$. These checks use the known zero means. All replicates are retained, and the exact population covariance is used to evaluate the fitted directions. The comparison includes both informative fits and a fit whose limiting performance is zero.

\begin{table}[!htb]
\caption{Comparison of the limiting squared population correlation in Proposition~\ref{prop:performance} with the empirical mean of $Q_n$ at $n=960$.}
\label{tab:performance-check}
\centering
\small
\begin{tabular*}{\linewidth}{@{\extracolsep{\fill}}lccccc@{}}
\toprule
Configuration & $(\gamma_x,\gamma_y)$ & $\rho$ & $(\lambda_x,\lambda_y)$ & $Q_\infty$ & Mean $Q_n$\\
\midrule
Oracle & $(.35,.35)$ & $.8$ & $(.196875,.196875)$ & $.2041$ & $.2076$ $(.0084)$\\
Near oracle & $(.12,.8)$ & $.8$ & $(.0675,.45)$ & $.2018$ & $.1995$ $(.0107)$\\
Mistuned & $(.12,.8)$ & $.8$ & $(.015,2)$ & $.1734$ & $.1822$ $(.0068)$\\
Weak signal & $(.2,.6)$ & $.5$ & $(.15,.45)$ & $0$ & $.000814$ $(.000399)$\\
\bottomrule
\end{tabular*}
\par\raggedright\textit{Note.} The table gives the nominal aspect ratios. We round dimensions to integers and evaluate $Q_\infty$ at the resulting ratios $p/n$ and $q/n$. The near-oracle penalties use the nominal ratios. Means are over 16 independent datasets per setting, with Monte Carlo standard errors in parentheses.\par
\end{table}

\subsubsection{Comparisons with validation and other fitted pairs}

We compare five-fold cross-validation with the smoothed correction at $\eta_n=.02n^{-1/5}$. We use the first 12 repetitions at $n=320$ in each of the strong, balanced, and anisotropic settings from Appendix~\ref{sec:additional-design}. Folds use a deterministic assignment. At each penalty pair we average the squared score correlations across the five validation folds. We refit using all observations at the selected penalties. Marginal decompositions are cached for both methods. The validation criterion concerns fits trained on fewer observations and is distinct from the target of the full fit.

\begin{figure}[!htbp]
\centering
\includegraphics[width=.99\textwidth]{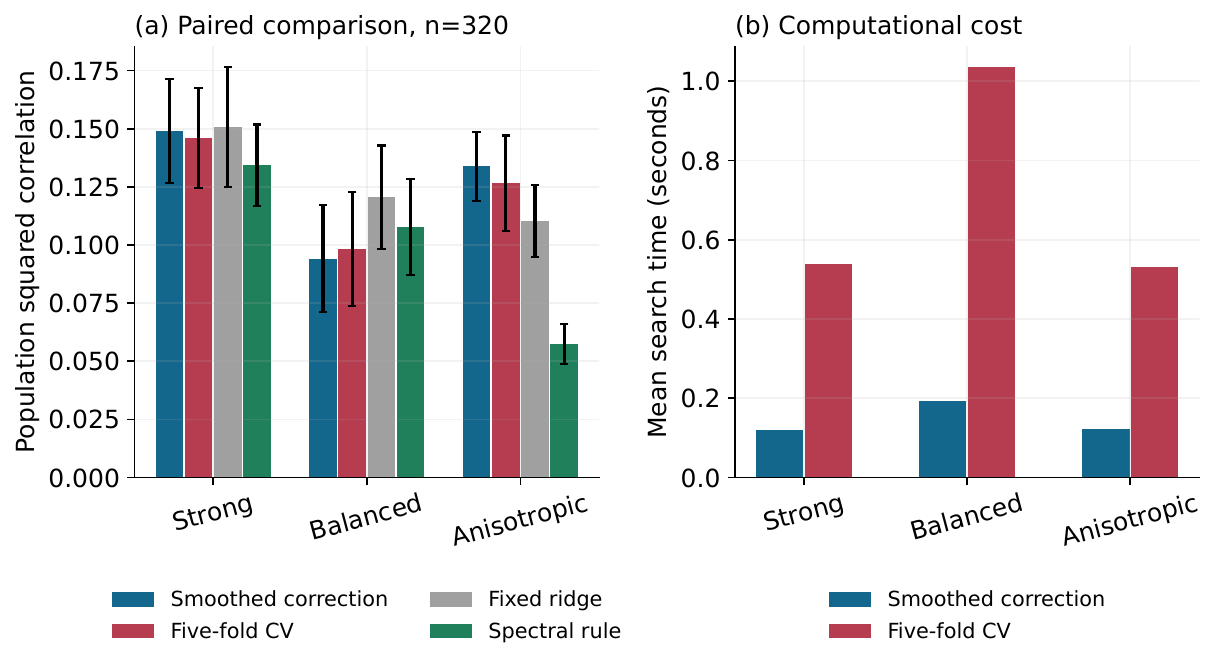}
\caption{A paired comparison on the same 12 datasets per setting at $n=320$. Panel (a) shows mean squared population correlation after fitting on all observations, with Monte Carlo standard errors. The smoothed rule uses $\eta_n=.02n^{-1/5}$. Panel (b) shows mean grid search times. Both methods reuse marginal decompositions. The time for the correction includes both bandwidths ($c=.02,.05$ in $\eta_n=cn^{-1/5}$), the unsmoothed estimate, and the population targets. Timings depend on the implementation and machine.}
\label{fig:comparison}
\end{figure}

We include fixed penalties $(.2,.2)$ and the parameter-free spectral rule of \citet{du2026optimal}. Here we evaluate its population performance; Section~\ref{sec:confirmation} also estimates its squared population correlation using our correction. The guarantee for the spherical model does not cover the anisotropic setting. Figure~\ref{fig:comparison} compares squared population correlations in (a) and grid search times in (b).

In these comparisons, the mean squared population correlations attained by tuning with the smoothed correction and with five-fold cross-validation are close relative to their Monte Carlo uncertainty. The proposed search takes about $.12$--$.19$ seconds per dataset, compared with $.53$--$1.04$ seconds for validation. Fixed ridge is competitive in the balanced setting, showing that tuning need not improve every finite-sample example. We do not infer general statistical superiority from these comparisons.

An additional paired comparison uses all 32 repetitions at $n=640$ in the strong, balanced, and wide spherical settings. The spectral method achieves mean $Q_n$ values $.152$, $.127$, and $.108$, respectively, compared with $.170$, $.128$, and $.079$ for the smoothed correction with $c=.02$. The differences between the spectral rule and the smoothed correction are $-.017$ $(.004)$, $-.001$ $(.006)$, and $.029$ $(.007)$, with paired Monte Carlo standard errors in parentheses. In particular, the spectral rule performs better in the setting with $p>n$ and needs no penalty search. Attaining the optimal recovery threshold, maximizing limiting squared population correlation, and achieving good tuning performance at finite sample sizes are distinct goals.

\section{Additional details for Section~\ref{sec:real-data}}\label{app:section9}

For the handwritten digit data in Section~\ref{sec:real-data}, we describe how we constructed the training and external evaluation samples and compared the methods.

\subsection{Data preparation and evaluation procedure}\label{sec:mfeat-details}

The original files contain 2,000 aligned instances, with 200 per digit.
Six redundant pairs have identical feature vectors in all six views;
we retain their first occurrences before splitting. Within each digit $d=0,\ldots,9$, we permute the retained rows in their original order
and reserve the first 100 for external evaluation. For each repetition
$r=0,\ldots,29$, we permute the remaining rows of each digit in their split
order and take the first 16, 32, or 64. This gives nested training subsets.
We use NumPy's PCG64 generator with a fresh \texttt{SeedSequence} for each
permutation. The input sequence starts with $(20260927,1111)$ and ends
with $(0,d)$ for the external split or $(1,r,d)$ for the training subsets.
For validation we permute the fold labels $(i+d)\bmod 5$, $0\le i<n/10$,
within each digit using the suffix $(2,n,r,d)$. All columns are retained.
A training standard deviation at most $10^{-12}$ is replaced by one after
centering. This rule was never needed in the full training samples or in
the validation folds.
The split, training subsets, preprocessing, penalties and bandwidth
are fixed before fitting. Labels balance the training subsets,
validation folds and external bootstrap samples; the scores are not
centered separately within digit classes.

The primary penalty grid has seven geometrically spaced values from
$.03$ to $3$ in each view. Five-fold cross-validation averages the squared
correlations in the five validation folds. Each correlation has sampling
error and evaluates a fit trained on fewer observations. We use the
1,000 held-out images to evaluate the fit trained on the full subset.

The six feature files share a common row order \citep{duin1998multiple}.
The original images are unavailable for independent matching. All six duplicate
pairs agree in every view and have the same digit label. We removed duplicates
before splitting the data or fitting any model.

Training standard deviations use divisor $n$, or the fold's training
size within validation. Covariances use the fitting sample size as divisor,
and spectral traces use one less.
The fixed $(.2,.2)$ fit is evaluated separately because it is not a
point of the 49-point grid. We refit on the
entire training sample using the penalties selected by cross-validation.

Each validation fold contains 32, 64 or 128 images for training subsets of
size 160, 320 or 640, respectively. We balance the folds by digit as closely
as possible and record both signed correlations and their squares.
Averaging the squared correlations respects the target's invariance
to a score's sign, but includes a positive noise contribution near zero.
Thus a discrepancy between validation and external evaluation need not
be due solely to the smaller training size.

Table~\ref{tab:mfeat} summarizes all 90 training subsets. At $n=640$, the smoothed criterion selects a grid boundary point in all 30 subsets and five-fold cross-validation does so in 28.

\begin{table}[!htb]
\caption{Smoothed estimates and held-out squared correlations for the handwritten digit data.}
\label{tab:mfeat}
\centering
\small
\begin{tabular*}{\linewidth}{@{\extracolsep{\fill}}rlcccc@{}}
\toprule
$n$ & Method & $\widehat Q_{\eta,n}$ & $r_{\mathrm{ext}}^2$ & \shortstack{Absolute\\discrepancy} & \shortstack{Boundary\\selections}\\
\midrule
160 & Smoothed criterion & $.8286$ & $.7983$ & $.0358$ & 6/30\\
 & Unsmoothed criterion & $.8284$ & $.8007$ & $.0354$ & 4/30\\
 & Five-fold cross-validation & $.8224$ & $.8012$ & $.0329$ & 4/30\\
 & Fixed $(.2,.2)$ & $.8159$ & $.8088$ & $.0262$ & --\\
 & Squared training correlation & $.8054$ & $.7869$ & $.0448$ & 30/30\\
\midrule
320 & Smoothed criterion & $.8753$ & $.8634$ & $.0150$ & 19/30\\
 & Unsmoothed criterion & $.8753$ & $.8634$ & $.0150$ & 19/30\\
 & Five-fold cross-validation & $.8706$ & $.8602$ & $.0142$ & 4/30\\
 & Fixed $(.2,.2)$ & $.8636$ & $.8572$ & $.0118$ & --\\
 & Squared training correlation & $.8732$ & $.8630$ & $.0145$ & 30/30\\
\midrule
640 & Smoothed criterion & $.8993$ & $.8953$ & $.0067$ & 30/30\\
 & Unsmoothed criterion & $.8993$ & $.8953$ & $.0067$ & 30/30\\
 & Five-fold cross-validation & $.8984$ & $.8950$ & $.0064$ & 28/30\\
 & Fixed $(.2,.2)$ & $.8799$ & $.8798$ & $.0052$ & --\\
 & Squared training correlation & $.8993$ & $.8953$ & $.0067$ & 30/30\\
\bottomrule
\end{tabular*}
\par\raggedright\textit{Note.} We report means of $\widehat Q_{\eta,n}$, $r_{\mathrm{ext}}^2$, and $|\widehat Q_{\eta,n}-r_{\mathrm{ext}}^2|$ over 30 overlapping training subsets at each $n$. We compute the smoothed estimate for every fit, regardless of how the penalties were chosen. The common held-out sample provides a noisy reference. The last column counts selections at either endpoint of either penalty coordinate. The fixed pair lies off the grid.\par
\end{table}

For uncertainty in the external reference, we use 999 paired bootstrap
samples within digit strata, holding the fitted directions and selected
penalties fixed \citep{efron1979bootstrap}. Each bootstrap sample draws
100 paired instances with replacement from each digit, preserving the
balanced mixture. Common resampling weights are used across fits and
methods. We take the $2.5$th and $97.5$th percentiles of the signed
correlation and transform that interval to squared correlation; its
lower endpoint is zero when the signed interval contains zero.
These are pointwise conditional intervals for the external correlation,
not confidence intervals for our estimation error or simultaneous bands
over penalties. They use an independence assumption for distinct
instances within strata and cannot account for undocumented writer
grouping.

The 30 training repetitions use the same training and evaluation
pools. We therefore summarize their distribution by means, medians and
$10$th--$90$th percentiles, without dividing their standard deviation
by $\sqrt{30}$ to form inferential error bars. The displayed penalty
paths always use repetition zero, specified before fitting. No path,
subset or bandwidth is chosen for its external performance.

\begin{figure}[!htb]
\centering
\includegraphics[width=.99\textwidth]{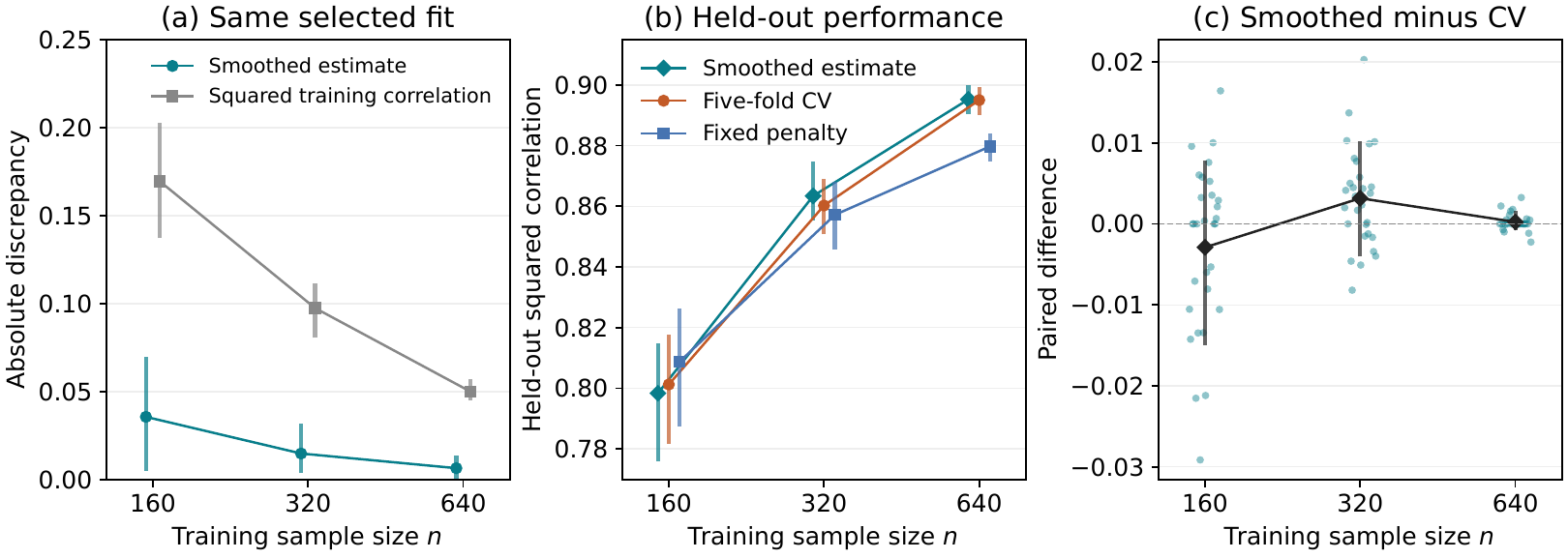}
\caption{Estimation and selection across 30 overlapping training subsets.
Panel (a) compares the smoothed estimate and the squared training correlation
for the fit selected by the smoothed rule. We plot the absolute difference
between each and the held-out squared correlation. Panel (b) shows held-out
squared correlations for the smoothed rule, five-fold cross-validation,
and fixed penalties $(.2,.2)$. Panel (c) shows the difference between the
first two rules for each subset. Lines join means. Vertical intervals
span the $10$th to $90$th percentiles across subsets. These descriptive
intervals do not measure uncertainty in the means. All fits share the same 1,000
held-out images.}
\label{fig:mfeat-summary}
\end{figure}

The improvement in estimation accuracy is not confined to the selected fits.
Averaging absolute external discrepancy over all 49 candidates and
all 30 subsets gives $.0314$, $.0143$ and $.0077$ for the smoothed
criterion at the three training sizes. The corresponding training
discrepancies are $.1720$, $.0886$ and $.0442$. The unsmoothed
criterion gives $.0316$, $.0143$ and $.0077$; smoothing has little
effect on these averages. These calculations concern agreement with
an external reference and do not identify a population error.


\begin{thebibliography}{39}
\providecommand{\natexlab}[1]{#1}
\providecommand{\url}[1]{\texttt{#1}}
\expandafter\ifx\csname urlstyle\endcsname\relax
  \providecommand{\doi}[1]{doi: #1}\else
  \providecommand{\doi}{doi: \begingroup \urlstyle{rm}\Url}\fi

\bibitem[Bach and Jordan(2005)]{bach2005probabilistic}
Francis~R. Bach and Michael~I. Jordan.
\newblock A probabilistic interpretation of canonical correlation analysis.
\newblock Technical Report 688, Department of Statistics, University of
  California, Berkeley, 2005.
\newblock URL \url{https://www.stat.berkeley.edu/~jordan/688.pdf}.

\bibitem[Bao et~al.(2019)Bao, Hu, Pan, and Zhou]{bao2019canonical}
Zhigang Bao, Jiang Hu, Guangming Pan, and Wang Zhou.
\newblock Canonical correlation coefficients of high-dimensional {Gaussian}
  vectors: {Finite} rank case.
\newblock \emph{Ann. Stat.}, 47\penalty0 (1):\penalty0 612--640, 2019.
\newblock URL \url{https://doi.org/10.1214/18-AOS1704}.

\bibitem[Bellec et~al.(2025)Bellec, Du, Koriyama, Patil, and
  Tan]{bellec2025corrected}
Pierre~C. Bellec, Jin-Hong Du, Takuya Koriyama, Pratik Patil, and Kai Tan.
\newblock Corrected generalized cross-validation for finite ensembles of
  penalized estimators.
\newblock \emph{J. R. Stat. Soc. Ser. B Stat. Methodol.}, 87\penalty0
  (2):\penalty0 289--318, 2025.
\newblock URL \url{https://doi.org/10.1093/jrsssb/qkae092}.

\bibitem[Breiman and Friedman(1997)]{breiman1997predicting}
Leo Breiman and Jerome~H. Friedman.
\newblock Predicting multivariate responses in multiple linear regression.
\newblock \emph{J. R. Stat. Soc. Ser. B Stat. Methodol.}, 59\penalty0
  (1):\penalty0 3--54, 1997.
\newblock URL \url{https://doi.org/10.1111/1467-9868.00054}.

\bibitem[Bykhovskaya and Gorin(2025)]{bykhovskaya2025high}
Anna Bykhovskaya and Vadim Gorin.
\newblock High-dimensional canonical correlation analysis.
\newblock \href{https://arxiv.org/abs/2306.16393v3}{arXiv:2306.16393v3}, 2025.
\newblock URL \url{https://doi.org/10.48550/arXiv.2306.16393}.

\bibitem[Cruz-Cano and Lee(2014)]{cruzcano2014fast}
Raul Cruz-Cano and Mei-Ling~Ting Lee.
\newblock Fast regularized canonical correlation analysis.
\newblock \emph{Comput. Stat. Data Anal.}, 70:\penalty0 88--100, 2014.
\newblock URL \url{https://doi.org/10.1016/j.csda.2013.09.020}.

\bibitem[Dang et~al.(2026)Dang, Patil, and Rinaldo]{dang2026optimal}
Hien Dang, Pratik Patil, and Alessandro Rinaldo.
\newblock Optimal unconstrained self-distillation in ridge regression: {Strict}
  improvements, precise asymptotics, and one-shot tuning.
\newblock In \emph{Proceedings of the International Conference on Machine
  Learning}, 2026.
\newblock URL \url{https://proceedings.mlr.press/v306/dang26b.html}.

\bibitem[De~Bie and De~Moor(2003)]{debie2003regularization}
Tijl De~Bie and Bart De~Moor.
\newblock On the regularization of canonical correlation analysis.
\newblock In \emph{Proceedings of the International Conference on Independent
  Component Analysis and Blind Source Separation}, 2003.
\newblock URL \url{https://ftp.esat.kuleuven.be/stadius/debie/ica2003.pdf}.

\bibitem[Du et~al.(2026)Du, Hu, and Lepsveridze]{du2026optimal}
Hang Du, Henry Hu, and Saba Lepsveridze.
\newblock Optimal spectral algorithms for correlated two-view models in high
  dimensions.
\newblock \href{https://arxiv.org/abs/2605.19364v1}{arXiv:2605.19364v1}, 2026.
\newblock URL \url{https://doi.org/10.48550/arXiv.2605.19364}.

\bibitem[Du et~al.(2023)Du, Patil, and Kuchibhotla]{du2023subsample}
Jin-Hong Du, Pratik Patil, and Arun~Kumar Kuchibhotla.
\newblock Subsample ridge ensembles: {Equivalences} and generalized
  cross-validation.
\newblock In \emph{Proceedings of the International Conference on Machine
  Learning}, 2023.
\newblock URL \url{https://proceedings.mlr.press/v202/du23d.html}.

\bibitem[Duin(1998)]{duin1998multiple}
Robert Duin.
\newblock {Multiple Features}.
\newblock UCI Machine Learning Repository, 1998.
\newblock URL \url{https://doi.org/10.24432/C5HC70}.

\bibitem[Efron(1979)]{efron1979bootstrap}
Bradley Efron.
\newblock Bootstrap methods: {Another} look at the jackknife.
\newblock \emph{Ann. Stat.}, 7\penalty0 (1):\penalty0 1--26, 1979.
\newblock URL \url{https://doi.org/10.1214/aos/1176344552}.

\bibitem[Fan and Johnstone(2022)]{fan2022tracy}
Zhou Fan and Iain~M. Johnstone.
\newblock {Tracy--Widom} at each edge of real covariance and {MANOVA}
  estimators.
\newblock \emph{Ann. Appl. Probab.}, 32\penalty0 (4):\penalty0 2967--3003,
  2022.
\newblock URL \url{https://doi.org/10.1214/21-AAP1754}.

\bibitem[Fan et~al.(2021)Fan, Sun, and Wang]{fan2021principal}
Zhou Fan, Yi~Sun, and Zhichao Wang.
\newblock Principal components in linear mixed models with general bulk.
\newblock \emph{Ann. Stat.}, 49\penalty0 (3):\penalty0 1489--1513, 2021.
\newblock URL \url{https://doi.org/10.1214/20-AOS2010}.

\bibitem[Gao et~al.(2015)Gao, Ma, Ren, and Zhou]{gao2015minimax}
Chao Gao, Zongming Ma, Zhao Ren, and Harrison~H. Zhou.
\newblock Minimax estimation in sparse canonical correlation analysis.
\newblock \emph{Ann. Stat.}, 43\penalty0 (5):\penalty0 2168--2197, 2015.
\newblock URL \url{https://doi.org/10.1214/15-AOS1332}.

\bibitem[Gao et~al.(2017)Gao, Ma, and Zhou]{gao2017sparse}
Chao Gao, Zongming Ma, and Harrison~H. Zhou.
\newblock Sparse {CCA}: {Adaptive} estimation and computational barriers.
\newblock \emph{Ann. Stat.}, 45\penalty0 (5):\penalty0 2074--2101, 2017.
\newblock URL \url{https://doi.org/10.1214/16-AOS1519}.

\bibitem[Golub et~al.(1979)Golub, Heath, and Wahba]{golub1979generalized}
Gene~H. Golub, Michael Heath, and Grace Wahba.
\newblock Generalized cross-validation as a method for choosing a good ridge
  parameter.
\newblock \emph{Technometrics}, 21\penalty0 (2):\penalty0 215--223, 1979.
\newblock URL \url{https://doi.org/10.1080/00401706.1979.10489751}.

\bibitem[Gonz{\'a}lez et~al.(2008)Gonz{\'a}lez, D{\'e}jean, Martin, and
  Baccini]{gonzalez2008cca}
Ignacio Gonz{\'a}lez, S{\'e}bastien D{\'e}jean, Pascal G.~P. Martin, and Alain
  Baccini.
\newblock {CCA}: {An} {R} package to extend canonical correlation analysis.
\newblock \emph{J. Stat. Softw.}, 23\penalty0 (12):\penalty0 1--14, 2008.
\newblock URL \url{https://doi.org/10.18637/jss.v023.i12}.

\bibitem[Hager(1989)]{hager1989updating}
William~W. Hager.
\newblock Updating the inverse of a matrix.
\newblock \emph{SIAM Rev.}, 31\penalty0 (2):\penalty0 221--239, 1989.
\newblock URL \url{https://doi.org/10.1137/1031049}.

\bibitem[Hansen(2008)]{hansen2008regularization}
Per~Christian Hansen.
\newblock {Regularization Tools}: {A} {Matlab} package for analysis and
  solution of discrete ill-posed problems.
\newblock Technical manual, version 4.1, Technical University of Denmark, 2008.
\newblock URL \url{https://www.imm.dtu.dk/~pcha/Regutools/RTv4manual.pdf}.

\bibitem[Helton et~al.(2007)Helton, Rashidi~Far, and
  Speicher]{helton2007operator}
J.~William Helton, Reza Rashidi~Far, and Roland Speicher.
\newblock Operator-valued semicircular elements: {Solving} a quadratic matrix
  equation with positivity constraints.
\newblock \emph{Int. Math. Res. Not.}, 2007\penalty0 (22):\penalty0 rnm086,
  2007.
\newblock URL \url{https://doi.org/10.1093/imrn/rnm086}.

\bibitem[Hotelling(1936)]{hotelling1936relations}
Harold Hotelling.
\newblock Relations between two sets of variates.
\newblock \emph{Biometrika}, 28\penalty0 (3--4):\penalty0 321--377, 1936.
\newblock URL \url{https://doi.org/10.1093/biomet/28.3-4.321}.

\bibitem[Lehmann and Casella(1998)]{lehmann1998theory}
Erich~L. Lehmann and George Casella.
\newblock \emph{Theory of Point Estimation}.
\newblock Springer, second edition, 1998.
\newblock URL \url{https://link.springer.com/book/10.1007/b98854}.

\bibitem[Leurgans et~al.(1993)Leurgans, Moyeed, and
  Silverman]{leurgans1993canonical}
S.~E. Leurgans, R.~A. Moyeed, and B.~W. Silverman.
\newblock Canonical correlation analysis when the data are curves.
\newblock \emph{J. R. Stat. Soc. Ser. B Methodol.}, 55\penalty0 (3):\penalty0
  725--740, 1993.
\newblock URL \url{https://doi.org/10.1111/j.2517-6161.1993.tb01936.x}.

\bibitem[Li(2026)]{li2026adaptable}
Haoran Li.
\newblock Adaptable regularized {CCA} tests for independence of
  high-dimensional random vectors.
\newblock \href{https://arxiv.org/abs/2607.10500v1}{arXiv:2607.10500v1}, 2026.
\newblock URL \url{https://doi.org/10.48550/arXiv.2607.10500}.

\bibitem[Patil and LeJeune(2024)]{patil2024asymptotically}
Pratik Patil and Daniel LeJeune.
\newblock Asymptotically free sketched ridge ensembles: {Risks},
  cross-validation, and tuning.
\newblock In \emph{Proceedings of the International Conference on Learning
  Representations}, 2024.
\newblock URL
  \url{https://proceedings.iclr.cc/paper_files/paper/2024/hash/e96a15fbe8accca7087c93bcc0474f0a-Abstract-Conference.html}.

\bibitem[Patil et~al.(2021)Patil, Wei, Rinaldo, and
  Tibshirani]{patil2021uniform}
Pratik Patil, Yuting Wei, Alessandro Rinaldo, and Ryan~J. Tibshirani.
\newblock Uniform consistency of cross-validation estimators for
  high-dimensional ridge regression.
\newblock In \emph{Proceedings of the International Conference on Artificial
  Intelligence and Statistics}, 2021.
\newblock URL \url{https://proceedings.mlr.press/v130/patil21a.html}.

\bibitem[Patil et~al.(2022)Patil, Rinaldo, and Tibshirani]{patil2022estimating}
Pratik Patil, Alessandro Rinaldo, and Ryan~J. Tibshirani.
\newblock Estimating functionals of the out-of-sample error distribution in
  high-dimensional ridge regression.
\newblock In \emph{Proceedings of the International Conference on Artificial
  Intelligence and Statistics}, 2022.
\newblock URL \url{https://proceedings.mlr.press/v151/patil22a.html}.

\bibitem[Patil et~al.(2024)Patil, Wu, and Tibshirani]{patil2024failures}
Pratik Patil, Yuchen Wu, and Ryan~J. Tibshirani.
\newblock Failures and successes of cross-validation for early-stopped gradient
  descent.
\newblock In \emph{Proceedings of the International Conference on Artificial
  Intelligence and Statistics}, 2024.
\newblock URL \url{https://proceedings.mlr.press/v238/patil24a.html}.

\bibitem[Pu et~al.(2026)Pu, Zhang, and Hu]{pu2026asymptotic}
Zhangni Pu, Xiaozhuo Zhang, and Jiang Hu.
\newblock Asymptotic theory for sample canonical direction alignment in
  high-dimensional spiked {CCA}.
\newblock \href{https://arxiv.org/abs/2606.09153v2}{arXiv:2606.09153v2}, 2026.
\newblock URL \url{https://doi.org/10.48550/arXiv.2606.09153}.

\bibitem[Reinsel(1999)]{reinsel1999multivariate}
Gregory~C. Reinsel.
\newblock On multivariate linear regression shrinkage and reduced-rank
  procedures.
\newblock \emph{J. Stat. Plan. Inference}, 81\penalty0 (2):\penalty0 311--321,
  1999.
\newblock URL \url{https://doi.org/10.1016/S0378-3758(99)00016-6}.

\bibitem[Rudelson and Vershynin(2013)]{rudelson2013hanson}
Mark Rudelson and Roman Vershynin.
\newblock {Hanson--Wright} inequality and sub-gaussian concentration.
\newblock \emph{Electron. Commun. Probab.}, 18\penalty0 (82):\penalty0 1--9,
  2013.
\newblock URL \url{https://doi.org/10.1214/ECP.v18-2865}.

\bibitem[Seijo and Sen(2011)]{seijo2011nonparametric}
Emilio Seijo and Bodhisattva Sen.
\newblock Nonparametric least squares estimation of a multivariate convex
  regression function.
\newblock \emph{Ann. Stat.}, 39\penalty0 (3):\penalty0 1633--1657, 2011.
\newblock URL \url{https://doi.org/10.1214/10-AOS852}.

\bibitem[Tuzhilina et~al.(2023)Tuzhilina, Tozzi, and
  Hastie]{tuzhilina2023canonical}
Elena Tuzhilina, Leonardo Tozzi, and Trevor Hastie.
\newblock Canonical correlation analysis in high dimensions with structured
  regularization.
\newblock \emph{Stat. Model.}, 23\penalty0 (3):\penalty0 203--227, 2023.
\newblock URL \url{https://doi.org/10.1177/1471082X211041033}.

\bibitem[Vershynin(2026)]{vershynin2026high}
Roman Vershynin.
\newblock \emph{High-Dimensional Probability: An Introduction with Applications
  in Data Science}.
\newblock Cambridge University Press, second edition, 2026.
\newblock URL
  \url{https://webapps.math.uci.edu/~rvershyn/papers/HDP-book/HDP-2.pdf}.

\bibitem[Vinod(1976)]{vinod1976canonical}
Hrishikesh~D. Vinod.
\newblock Canonical ridge and econometrics of joint production.
\newblock \emph{J. Econom.}, 4\penalty0 (2):\penalty0 147--166, 1976.
\newblock URL \url{https://doi.org/10.1016/0304-4076(76)90010-5}.

\bibitem[Wells et~al.(2025)Wells, Thurimella, and
  Bacallado]{wells2025regularised}
Lennie Wells, Kumar Thurimella, and Sergio Bacallado.
\newblock Regularised canonical correlation analysis: {Graphical} lasso,
  biplots and beyond.
\newblock \href{https://arxiv.org/abs/2403.02979v2}{arXiv:2403.02979v2}, 2025.
\newblock URL \url{https://doi.org/10.48550/arXiv.2403.02979}.

\bibitem[Yang and Pan(2015)]{yang2015independence}
Yanrong Yang and Guangming Pan.
\newblock Independence test for high dimensional data based on regularized
  canonical correlation coefficients.
\newblock \emph{Ann. Stat.}, 43\penalty0 (2):\penalty0 467--500, 2015.
\newblock URL \url{https://doi.org/10.1214/14-AOS1284}.

\bibitem[Yu et~al.(2015)Yu, Wang, and Samworth]{yu2015useful}
Yi~Yu, Tengyao Wang, and Richard~J. Samworth.
\newblock A useful variant of the {Davis--Kahan} theorem for statisticians.
\newblock \emph{Biometrika}, 102\penalty0 (2):\penalty0 315--323, 2015.
\newblock URL \url{https://doi.org/10.1093/biomet/asv008}.

\end{thebibliography}
\end{document}